\documentclass[11pt,a4paper]{article}
\usepackage[margin=25mm]{geometry}
\usepackage{amsmath,amssymb,amsthm,esint}
\usepackage{microtype}
\usepackage{xcolor}
\usepackage[colorlinks,linkcolor=black,citecolor=black,urlcolor=blue,bookmarksnumbered]{hyperref}

\hypersetup{
pdftitle={Universal estimates and sharp gradient comparison for subcritical p-Laplace equations on manifolds},
pdfauthor={Yongheng Han, Linlin Sun, Youde Wang, Liqin Zhang}
}

\numberwithin{equation}{section}
\newtheorem{theorem}{Theorem}[section]
\newtheorem{proposition}[theorem]{Proposition}
\newtheorem{lemma}[theorem]{Lemma}
\newtheorem{corollary}[theorem]{Corollary}
\theoremstyle{definition}
\newtheorem{example}[theorem]{Example}
\theoremstyle{remark}

\allowdisplaybreaks[1]

\title{Universal estimates and sharp gradient comparison\\
    for subcritical $p$-Laplace equations on manifolds}
\author{Yongheng Han \and Linlin Sun \and Youde Wang \and Liqin Zhang}
\date{}

\begin{document}
    \maketitle

\begin{abstract}
We use De Giorgi--Nash--Moser iteration to estimate
$|\nabla\log u|$ and $f(x,u)/u^{p-1}$ for positive solutions of
$-\Delta_p u=f(x,u)>0$, $p>1$, under a smallness condition on
the Kato integral of the negative part of the Ricci curvature.
For finite sums of powers with a
common subcritical upper exponent, the local estimate is uniform
in the number and size of the coefficients if their logarithms
have a common Lipschitz bound.

On a complete $n$-manifold with $\operatorname{Ric}\ge-(n-1)g$,
we consider autonomous reactions satisfying
$sf_0(s)\le\Lambda\int_0^s f_0(t)\,\mathrm dt<\infty$ with
$\Lambda$ below the Sobolev exponent. Whenever a positive entire
solution exists, a single solution on hyperbolic space attains
the largest possible gradient at every admissible height.
A variational formula determines whether this solution is radial
or depends on a Busemann function. We characterize equality and
give conditions under which a spatial term preserves the comparison.

For sums of subcritical powers of degrees at least $p-1$, we
prove stability under perturbations of the equation and the
Ricci bound, with an optimal linear change in the curvature
parameter. Fix such a reaction and let the perturbations tend
to zero. If the value of the solution at the base point tends to
a finite positive height and its gradient norm tends to the sharp
bound at that height, every pointed measured Gromov--Hausdorff
limit is a hyperbolic cone or an exponential warped product. If
$\operatorname{Ric}\ge-(n-1)g$ and the isometry group acts
cocompactly, we obtain a uniform improvement of the comparison
unless the manifold is isometric to hyperbolic space.
    \end{abstract}



    \setcounter{tocdepth}{1}
    \hypersetup{bookmarksdepth=2}
    \begingroup
    \small
    \tableofcontents
    \endgroup
    \clearpage

    \section{Introduction}

    We study positive solutions of
    \begin{equation}\label{main}
        -\Delta_p u=f(x,u),\qquad
        \Delta_p u=\operatorname{div}(|\nabla u|^{p-2}\nabla u)
    \end{equation}
on a complete connected Riemannian manifold $(M^n,g)$ without
boundary, where $n\ge2$ and $1<p<\infty$. Given $s>0$,
how large can $|\nabla u(x)|$ be at a point where $u(x)=s$?
For an autonomous equation under a lower Ricci bound, we give
the best possible answer at every height. We then ask how the
bound changes when we perturb the equation or the metric, and
what near equality at one point implies about the manifold.

This question grew out of the work of Youde Wang and his
collaborators on gradient estimates and Liouville theorems
\cite{HeWangWei,HSW,WangZhangGradient2026,SWZ}. For $p=2$ the
second author obtained a local estimate uniform over convex
combinations of powers with exponents in a fixed compact subinterval
of $(1,p^*-1)$ and a sharp comparison with a radial solution on
hyperbolic space \cite[Theorems~1.2 and~3.2]{SunComparison}.
Under the assumptions of that comparison theorem, there is a
largest central value for which the radial solution stays positive.

Without the growth assumption at infinity, all central values
may be admissible. As the central value tends to infinity,
the radial speed at each fixed height tends to the
\emph{smallest} speed among the decreasing Busemann profiles.
The sharp comparison requires the \emph{largest} speed. We obtain
both from the same variational problem on opposite half-lines.

Even for a sum of two powers, the largest admissible central value
can jump as the curvature varies. In Theorem~\ref{stability}
we keep the reference reaction fixed and change the curvature
parameter of the model space. A change proportional to the sum
of the Kato bound on the Ricci deficit and the local Lorentz
norm of the error along the solution suffices. We determine the
optimal order for each error separately.

    Throughout, $f$ is positive and continuous on $\Omega\times(0,\infty)$
    for an open set $\Omega\subset M$. A positive weak solution belongs
    to $W^{1,p}_{\rm loc}(\Omega)$, is positive almost everywhere and
    satisfies \eqref{main} in distributions with $f(\cdot,u)$ locally
    integrable. A solution is entire if $\Omega=M$. Testing with
    one excludes positive entire solutions on compact manifolds.
    We take the continuous representatives given by Lemma~\ref{lem:flux}
    whenever its growth hypothesis holds.
    Write
    \[
    d=p-1,\qquad \alpha=d/p,\qquad h=n-1,\qquad
    p^*=\begin{cases}np/(n-p),&p<n,\\ \infty,&p\ge n.\end{cases}
    \]

    \subsection*{Universal estimates}
    \addcontentsline{toc}{subsection}{Universal estimates}

For the local estimate we assume that, for some $q<p^*-1$,
    \begin{equation}\label{eq:simple}
        s^{-q}f(x,s)\ \text{is nonincreasing in }s .
    \end{equation}
In the space variable we assume that, for some $L\ge0$,
    \begin{equation}\label{eq:logspace}
        |\log f(x,s)-\log f(y,s)|\le L\,\operatorname{dist}(x,y)
        \qquad(x,y\in\Omega,\ s>0).
    \end{equation}
    For example we can take
    \[
    f(x,s)=\sum_{i=1}^m a_i(x)s^{q_i},\qquad q_i\le q,
    \]
if each $a_i>0$ has $L$-Lipschitz logarithm. We allow negative
$q_i$. The bound is independent of the number of terms and of
the size of the coefficients.

Put 
$$\rho_\kappa=(-\lambda_{\min}\operatorname{Ric}-h\kappa)_+$$
for $\kappa\ge0$ and $\rho=\rho_0$. For $Q\ge0$ define
    \[
    k_T^\Omega(Q)=\sup_{x\in\Omega}\int_0^T P_t^\Omega Q(x)\,\mathrm dt,
    \qquad k_T^\Omega=k_T^\Omega(\rho),\qquad
    k_T(Q)=k_T^M(Q),\qquad k_T=k_T^M .
    \]
Here $P_t^\Omega$ is the Dirichlet heat semigroup. We allow $T=\infty$ by monotone convergence and set $T^{-1/2}=0$ then.

\begin{theorem}[Universal estimates]\label{local}
Under \eqref{eq:simple} and \eqref{eq:logspace} on $B_{2R}(o)$, if $k_T^{B_{2R}(o)}\le\epsilon(n,p,q)$, every positive weak solution of \eqref{main} satisfies
        \begin{equation}\label{localest}
            \sup_{B_R(o)}
            \left(|\nabla\log u|+\left(\frac{f(x,u)}{u^d}\right)^{1/p}\right)
            \le C(n,p,q)(R^{-1}+T^{-1/2}+L).
        \end{equation}

For an entire solution we may replace both assumptions on $f$ by the existence of a continuous $f_0>0$ on $(0,\infty)$ with
        \begin{equation}\label{eq:common}
            f_0(s)\le f(x,s)\le \Lambda F_0(s)/s,\qquad
            F_0(s)=\int_0^s f_0(t)\,\mathrm dt<\infty,\quad \Lambda<p^*.
        \end{equation}
If $k_T\le\epsilon(n,p,\Lambda)$, then
        \begin{equation}\label{entireest}
            \sup_M\left(|\nabla\log u|+
            \left(\frac{F_0(u)}{u^p}\right)^{1/p}\right)
            \le C(n,p,\Lambda)T^{-1/2} .
        \end{equation}
In particular $k_\infty\le\epsilon$ rules out positive entire solutions under \eqref{eq:common}.
\end{theorem}

Under $\operatorname{Ric}\ge-h\kappa g$ we have $k_T^\Omega\le h\kappa T$, so we may replace $T^{-1/2}$ in both bounds by $\sqrt\kappa$. For $p<n$ the upper exponent in \eqref{eq:simple} is sharp, already for the critical power on $\mathbb R^n$.

The proof of \eqref{localest} uses the integral inequality \eqref{eq:increment}, which follows from \eqref{eq:simple}.

For $f(x,s)=f_0(s)$ we take the reaction itself as the lower bound in \eqref{eq:common}. The condition becomes
    \begin{equation}\label{upper}
        s f_0(s)\le\Lambda F_0(s),\qquad
        F_0(s)<\infty,\quad 0<\Lambda<p^* .
    \end{equation}

\eqref{upper} alone does not imply the local estimate \eqref{localest}. Example~\ref{ex:localfail} gives a fixed smooth reaction for which it fails on a Euclidean ball.

\subsection*{Sharp comparison and rigidity}\addcontentsline{toc}{subsection}{Sharp comparison and rigidity}

We normalize the Ricci bound to $\operatorname{Ric}\ge-hg$. For $\operatorname{Ric}\ge-h\kappa g$, $\kappa>0$, we replace $g$ by $\kappa g$ and $f$ by $\kappa^{-p/2}f$. Lengths are multiplied by $\sqrt\kappa$ and gradient norms by $1/\sqrt\kappa$.

Fix a positive continuous $f_0$ satisfying \eqref{upper}. We allow a nonnegative term depending on position,
\begin{equation}\label{eq:ref}
f(x,s)=f_0(s)+b(x,s),\qquad b\ge0.
\end{equation}
If $b\not\equiv0$ we assume
\begin{equation}\label{eq:b}
\begin{gathered}
f_0\ \text{is nondecreasing},\qquad b(x,\cdot)\ \text{is nonincreasing},\\
b(x,s)\le e^{\sqrt3\,\operatorname{dist}(x,y)}b(y,s)\qquad(x,y\in M,\ s>0).
\end{gathered}
\end{equation}
There is no restriction on the size of $b$. For instance, we may add $a(x)u^{-\beta}$ to $u^q$ if $\beta\ge0$, $0<q<p^*-1$ and $\log a$ is $\sqrt3$-Lipschitz. For the sums in \eqref{eq:mix} we can also allow increasing terms such as $a(x)u^{p-1}$ under \eqref{eq:powerb} below.

We compare with solutions of $-\Delta_p U=f_0(U)$ on hyperbolic space of curvature $-1$. Let $U(r;B)$ be the radial solution with $U(0;B)=B$ and $U'(0;B)=0$. We call $B$ admissible if this solution stays positive. In a Busemann coordinate $t$, with $|\nabla t|=1$ and $\Delta t=h$, the equation for a decreasing solution becomes
\begin{equation}\label{eq:profile-intro}
((-U')^d)'+H(-U')^d=f_0(U),\qquad H=h.
\end{equation}
In the radial equation $H=h\coth r$. Write 
$$W(s)=-U'(U^{-1}(s))$$ 
for the speed at height $s$. The choice of model is determined by the quotient
\begin{equation}\label{eq:threshold}
H_{f_0}^p=\sup_{0\ne v\in\operatorname{Lip}_c(\mathbb R),\ v\ge0}\frac{\int_{\mathbb R}pF_0(v)e^t\,\mathrm dt}
{\int_{\mathbb R}|v'|^pe^t\,\mathrm dt}.
\end{equation}
Restricting the supremum to $v\le B$ defines $H_{f_0}(B)^p$.

\begin{theorem}[Sharp comparison and rigidity]\label{comparison}
Suppose $\operatorname{Ric}\ge-hg$ and assume \eqref{upper}, \eqref{eq:ref} and, when $b\not\equiv0$, \eqref{eq:b}.
\begin{enumerate}
\item If $H_{f_0}>h$ and no $B$ is admissible, there is no positive entire solution. Otherwise, when $H_{f_0}>h$, there is a largest admissible height $A$. We take $U$ to be the radial solution with
$U(0)=A$.

\item If $H_{f_0}\le h$, all $B$ are admissible and we set $A=\infty$. Take the decreasing Busemann profile $U$ of range $(0,\infty)$ with largest speed at every height. It exists and is unique up to translation.
\end{enumerate}
Every positive entire solution of \eqref{main} takes values in the range of the selected model and satisfies
\begin{equation}\label{eq:sharp}
|\nabla u|\le W(u).
\end{equation}
If a model exists, equality at one point in \eqref{eq:sharp}, including a point with $u=A<\infty$, holds precisely when $b\equiv0$ and $(M,u)$ is one of the following pairs, up to isometry. In case (1) we obtain hyperbolic space with the radial solution $U$. In case (2) we obtain
\[
(\mathbb R\times N,\mathrm dt^2+e^{2t}g_N),\qquad u=U(t+c),
\]
where $N$ is complete, connected and without boundary, $\operatorname{Ric}_N\ge0$.
\end{theorem}

For $b=0$ we require no monotonicity of $f_0$, and the model attains the bound at every height. For $b\not\equiv0$ the bound is strict. In case (2) we can replace $\sqrt3$ in \eqref{eq:b} by $2$. Example~\ref{ex:radial-constant} rules out $2$ in case (1) even for arbitrarily small spatial terms.
It leaves the optimal constant in this case undetermined. Under additional assumptions on $f_0$, Theorem~\ref{stability} extends the comparison and rigidity to \eqref{eq:powerb}.

The distinction between the models is visible for $f_0(s)=\lambda s^d$, $0<\lambda\le(h/p)^p$. Let $a_\lambda$ denote the larger nonnegative root of
\begin{equation}\label{eq:roots}
(h-dy)y^d=\lambda,\qquad 0\le\lambda\le(h/p)^p,
\end{equation}
with $a_0=h/d$ and $a_{(h/p)^p}=h/p$. Then $W(s)/s=a_\lambda$. This is the sharp bound of Sung and Jiaping Wang \cite[Theorem~1.1]{SungWang}, with the root in $[h/p,h/d]$ as in their Example~1.3. The logarithmic slope of the radial solution at fixed height $s$ tends to the smaller root as $B\to\infty$. The two roots coincide when $\lambda=(h/p)^p$.

For which spatial reactions does the $p$-harmonic bound $h/d$ continue to hold? By Theorem~\ref{thm:harmonic}, $|\nabla\log u|\le h/d$ on every complete $M$ with
$\operatorname{Ric}\ge-hg$ for the whole class
\eqref{eq:simple}, \eqref{eq:logspace} with prescribed $q,L$
if and only if
\[
L+\frac{n-1}{p-1}q\le n+1 .
\]

\subsection*{Stability of the comparison}\addcontentsline{toc}{subsection}{Stability of the comparison}

We measure the effect of perturbing the reaction and the Ricci
bound by changing a single parameter. For each $\sigma>0$ we use
the same $f_0$ on the space
    form of curvature $-\sigma^2$. Write $A_\sigma$ for the supremum
    of admissible heights, with value zero for the empty set.
    If $A_\sigma>0$,
    let $U_\sigma$ be the profile selected by Theorem~\ref{comparison}
    and $W_\sigma$ its speed. At $\sigma=1$ we also write
    $A,U,W$ for $A_1,U_1,W_1$.

    We normalize the Lorentz norm on a ball $B$ by its volume
    \[
    \|g\|_{L^{n,1}(B)}=\int_0^\infty
    \left(\frac{|\{x\in B:|g(x)|>s\}|}{|B|}\right)^{1/n}\,\mathrm ds .
    \]
    We measure the error along the solution by
    \[
    E=\frac{f(\cdot,u)-f_0(u)-b(\cdot,u)}{u^d}.
    \]
    Fix a small time $t_0>0$ and put
    \begin{equation}\label{eq:stability-data}
        k=k_{t_0}(\rho_1),\qquad
        \varepsilon=\sup_{o\in M}\|E\|_{L^{n,1}(B_{\sqrt{t_0}}(o))}.
    \end{equation}

For sums of powers we can allow $b$ to increase with $s$.
For continuous $b\ge0$ put
    \[
    \beta_p=\begin{cases}
        1,& 1<p\le2,\\
        2(2\sqrt d-1)/(d+2\sqrt d-1),&p>2 .
    \end{cases}
    \]
    The additional condition on $b$ is
    \begin{equation}\label{eq:powerb}
        \begin{gathered}
            b(x,se^{\xi t})\le e^{\mathcal B(\xi)t} b(y,s)
            \quad(\xi\ge0,\ t\ge\operatorname{dist}(x,y),\ s>0),\\
            \mathcal B(\xi)=\max\left\{\sqrt3,\ d\xi+\beta_p,\
            \frac{n+1}{n+1-\beta_p}\,d\xi\right\}.
        \end{gathered}
    \end{equation}
    For $C^1$ functions \eqref{eq:powerb} says that
    $|\nabla_x b|+\xi s b_s\le\mathcal B(\xi)b$ for all $\xi\ge0$.

    \begin{theorem}[Uniform stability]\label{stability}
        Let $d\le Q<p^*-1$. Suppose
        \begin{equation}\label{eq:window}
            s^{-d} f_0(s)\ \text{is nondecreasing},\qquad
            s^{-Q} f_0(s)\ \text{is nonincreasing}.
        \end{equation}
        Take $b=0$ or $b$ as in \eqref{eq:b}. If $\log f_0(e^v)$ is
        convex in $v$, we may also take $b$ as in \eqref{eq:powerb}.
        There are $C,\delta>0$ depending only on $n,p,Q$ such that
        for every positive entire solution of \eqref{main} with
        $k+\varepsilon\le\delta$, we have $A_\sigma>0$ and
        \begin{equation}\label{eq:stable}
            u\le A_\sigma,\qquad |\nabla u|\le W_\sigma(u),\qquad
            \sigma=1+C(k+\varepsilon).
        \end{equation}
        Here $t_0$ is chosen in terms of $n,p,Q$. For each fixed $f_0$
        as $\sigma\downarrow1$ we have $A_\sigma\downarrow A_1$
        and $W_\sigma(s)\downarrow W_1(s)$ for every $0<s\le A_1$.
When $k=\varepsilon=0$, equality is characterized as in
Theorem~\ref{comparison} for the equation with source $f_0+b$.
Indeed $\varepsilon=0$ determines $f$ only on the graph of $u$.
    \end{theorem}

    For a fixed reaction satisfying \eqref{upper}, the same comparison
    holds if $H_{f_0}(B)<h<H_{f_0}$ for some $B>0$, with $b=0$ or
    under \eqref{eq:b}. In this case the constants in \eqref{eq:stable}
    may depend on $f_0$ and an upper bound for $\inf_M u$
    (Theorem~\ref{thm:unified}). When $b=0$, no monotonicity of $f_0$
    is needed.

    The constants in Theorem~\ref{stability} are uniform over all mixtures
    \begin{equation}\label{eq:mix}
        f_0(s)=\sum_{i=1}^m a_i s^{q_i},
        \qquad a_i>0,\qquad p-1\le q_i\le Q.
    \end{equation}
    The exponents above $p-1$ may approach $p-1$. Since
    $\log f_0(e^v)$ is convex by H\"older's inequality, we may add $b(x,s)=a(x)s^{p-1}$
    with $\log a$ Lipschitz of constant $\beta_p$, with no bound
    on the size of $a$. We give the test for other powers in
    Section~\ref{sec:response}.

For a fixed sum \eqref{eq:mix} with
$\lim_{s\downarrow0}f_0(s)/s^d\le(h/p)^p$, the obstruction
\eqref{eq:obstruction} limits the spatial variation of the
coefficient of a single additional power.

    If we replace the coefficients in \eqref{eq:mix} by $a_i(x)$
    with $|a_i(x)-a_i|\le\eta a_i$ and take $b=0$, then
    $\varepsilon\le C(n,p,Q)\eta$ for small $\eta$ and $k$.

To see the role of the lower exponent, suppose $f(x,s)\ge a s^q$
with $a>0$ and $q<p-1$. For small $k$, Lemma~\ref{lem:overlap}
would give $\inf_M u=0$ and
$\int_0^s a z^q\,\mathrm dz\le Cs^p$ along a sequence $s\downarrow0$.
This is impossible, including when $q\le-1$, in which case the
integral diverges. At the end of Section~\ref{sec:response} we
examine what happens under a small signed error along the solution.

    For each fixed $f_0$ satisfying \eqref{eq:window} with $A_1>0$,
    the linear order of $\sigma-1$ in \eqref{eq:stable} is optimal
    for each error separately. The second Lorentz index $1$ is
    optimal even for a fixed sum with $q_i>p-1$.

    For a fixed sum with $0<A_1<\infty$ we determine the rate of
    convergence from the right. When the pole increases by $\delta$,
    the speed increases by order $\delta$ at each fixed interior
    height and by order $\delta^{1/p}$ at the old pole. The change
    in the pole itself can be singular. On $\mathbb H^3$, for
    $p=2$, even a sum of two strictly subcritical powers can give
    \[
    0<A_{1-}<A_1,\qquad A_{1+\tau}-A_1\asymp\sqrt\tau,\qquad
    W_{1+\tau}(A_1)\asymp\tau^{1/4} .
    \]
    Here $A_{1-}$ denotes the left limit. At a fixed interior
    height this jump rules out an additive error in \eqref{eq:sharp}
    tending to zero with $k+\varepsilon$ uniformly over the
    coefficients of these two fixed powers. See
    Propositions~\ref{prop:pole-rate} and~\ref{prop:jump}.

    \subsection*{Almost rigidity and strict comparison}
    \addcontentsline{toc}{subsection}{Almost rigidity and strict comparison}

We next fix $f_0$ and let the two errors tend to zero. The distinction
between a finite pole and a Busemann profile persists in the limit,
even when the volumes of the unit balls tend to zero.

    \begin{theorem}[Almost rigidity]\label{thm:near}
        Fix $f_0$ as in \eqref{eq:window}. Let $u_j$ be positive entire
        solutions as in Theorem~\ref{stability} on $(M_j,g_j)$, with
        $k_j+\varepsilon_j\to0$. Suppose that for some $s\in(0,\infty)$
        with $s\le A$ there are points $o_j$ such that
        \begin{equation}\label{eq:onepoint}
            u_j(o_j)\longrightarrow s,\qquad
            |\nabla u_j|(o_j)\longrightarrow W(s).
        \end{equation}
        Normalize the measures by $|B_1(o_j)|$. The spaces with these
        base points, measures and functions are precompact for pointed
        measured Gromov--Hausdorff convergence with locally uniform
        convergence of functions. Every limit has the following form.
        \begin{enumerate}
            \item If $A<\infty$, the limit is a hyperbolic cone
            \[
            [0,\infty)\times_{\sinh t}Y,\qquad
            (\sinh t)^h\,\mathrm dt\,\mathrm d\nu,\qquad u=U(t),
            \]
            with $\{0\}\times Y$ identified to a point. The base point is
            at distance $U^{-1}(s)$ from the vertex. The metric space
            $Y$ is compact and $\operatorname{diam}Y\le\pi$.
            \item If $A=\infty$, normalize $U(0)=s$. The limit is
            \[
            \mathbb R\times_{e^t}Y,\qquad
            e^{ht}\,\mathrm dt\,\mathrm d\nu,\qquad u=U(t),
            \]
            where $Y$ is proper and the base point has coordinate zero.
        \end{enumerate}
        Here $\nu$ is a locally finite measure of full support on $Y$.
        For points $(t,x),(v,y)$ in the two spaces the distance $\ell$
        is given respectively by
        \begin{equation}\label{eq:warplaw}
            \cosh \ell=
            \begin{cases}
                \cosh t\cosh v-\sinh t\sinh v\cos d_Y(x,y),\\
                \cosh(t-v)+\tfrac12e^{t+v}d_Y(x,y)^2 .
            \end{cases}
        \end{equation}
    \end{theorem}

    For instance, let $f_0$ be any sum \eqref{eq:mix} with
    $q_i>p-1$ for all $i$. Then $0<A<\infty$. If $u_j(o_j)\to A$,
    the gradient condition is automatic by Theorem~\ref{stability}.
    In particular for every $R>0$,
    \begin{equation}\label{eq:nearvol}
        \frac{|B_R(o_j)|}{|B_1(o_j)|}\longrightarrow
        \frac{\int_0^R\sinh^h t\,\mathrm dt}{\int_0^1\sinh^h t\,\mathrm dt},
        \qquad
        \sup_{B_R(o_j)}|u_j-U(\operatorname{dist}(o_j,\cdot))|
        \longrightarrow0 .
    \end{equation}
Even if the unit balls have a uniform positive lower volume bound,
the link of the cone need not be the unit sphere
(Example~\ref{ex:link}).

    On a fixed manifold we can also allow $f_0$ to vary.
    Suppose that $\operatorname{Ric}\ge-hg$ and the isometry group
    of $M$ acts cocompactly. If $M$ is not isometric to $\mathbb H^n$,
    then for each $d\le Q<p^*-1$ there are $\delta>0$ and
    $0<\sigma<1$, depending only on $M,p,Q$, such that the solutions
    in Theorem~\ref{stability} satisfy
    \begin{equation}\label{eq:fixed}
        k+\varepsilon\le\delta
        \quad\Longrightarrow\quad
        u\le A_\sigma,\qquad |\nabla u|\le W_\sigma(u).
    \end{equation}
    We regard the conclusion as nonexistence when $A_\sigma=0$.
    We prove this assertion in Corollary~\ref{thm:gap}.

    \subsection*{Previous work}
    \addcontentsline{toc}{subsection}{Previous work}

Cheng and Yau \cite{ChengYau} proved the local logarithmic
gradient estimate for positive harmonic functions. For
$p$-harmonic functions Kotschwar and Ni \cite{KotschwarNi}
obtained a local estimate under a sectional curvature bound.
Xiaodong Wang and Lei Zhang \cite{WangZhang} used Moser iteration
to obtain the estimate under a Ricci bound.

For a power with positive constant coefficient and $p=2$, see Peng, Youde Wang and Wei \cite{PengWangWei} and Youde Wang and Wei \cite{WangWeiSemilinear}. For general $p$, He, Youde Wang and Wei \cite[Corollary~1.2 of the preprint]{HeWangWei} proved a Cheng--Yau
estimate for $q<(n+3)(p-1)/(n-1)$ in dimension $n\ge3$. He, Hu and Youde Wang \cite{HeHuWang} treated a gradient term, and He, Ma and Youde Wang \cite{HeMaWang} treated two powers. For a positive autonomous reaction $f\in C([0,\infty))\cap C^1((0,\infty))$, He, Sun and Youde Wang \cite[Theorem~2.4]{HSW} proved the estimate under $sf'(s)\le q f(s)$ in the same range of $q$.

The third and fourth named authors asked whether $(n+3)(p-1)/(n-1)$ is the optimal upper exponent for a Cheng--Yau estimate
\cite[p.~397]{WangZhangGradient2026}. In the same paper they went beyond this exponent in Euclidean space, in particular for $p\ge n\ge3$, $q>0$, $q\ne p$ \cite[Corollary~1.7 and p.~402]{WangZhangGradient2026}. For $p=2$, Lu obtained the estimates for a single power in the
full subcritical range \cite[Theorem~1.2 of the preprint]{LuLocal}, also on $\mathrm{RCD}^*$ spaces \cite[Theorem~1.1 of the preprint]{LuRCD}.
Sun \cite[Theorem~1.2 and Propositions~2.9--2.10]{SunComparison} treated mixtures given by finite positive measures with support in a fixed compact subinterval of $(1,p^*-1)$.

For general $p$, Sun, Youde Wang and Liqin Zhang \cite[Theorems~1.6 and~7.1]{SWZ} obtained the Cheng--Yau estimate for subcritical powers and gave an extension to positive $C^1$ autonomous reactions satisfying \eqref{eq:simple}, under a lower Ricci bound. For $1<p<n$ and $p-1<q<p^*-1$ they estimate
the reaction before estimating the logarithmic gradient. We follow this order in Theorem~\ref{local}. We allow continuous reactions depending on $x$ and replace the pointwise curvature bound by a Kato bound. The use of an auxiliary dimension $N$ gives the same choice of exponents for all $p>1$.

Qi S.~Zhang \cite[Assumption~C and Main Theorem, p.~381]{ZhangCY}
proved a Cheng--Yau estimate for positive harmonic functions under
integral bounds on the negative part of the Ricci curvature and
local analytic hypotheses. For integral curvature conditions in
nonlinear equations see Jie Wang and Youde Wang
\cite{JieWangYoudeWang} for a semilinear equation with variable
coefficients and \cite{CiraoloFarinaPolvara,WangWeiZhang} for powers.

In Euclidean space the subcritical Liouville theorem goes back to Gidas and Spruck \cite{GidasSpruck} for $p=2$ and Serrin and Zou \cite{SerrinZou} for general $p$. For universal estimates by rescaling and for reactions without scale invariance see \cite{PQS,SoupletNonScaling,QuittnerSouplet}. On manifolds with nonnegative Ricci curvature He, Sun and Youde Wang \cite[Theorems~2.1 and~2.7--2.9]{HSW} proved nonexistence for all subcritical powers and obtained Liouville theorems for more general reactions. For the critical equation see Sun and Youde Wang \cite{SW}. He, Sun and Youde Wang
\cite{HSWcritical} proved rigidity for the critical power for all $1<p<n$. For a subharmonic coefficient see \cite{HSWW}.

Gradient comparison has been studied by Borb\'ely
\cite{BorbelyEigen,BorbelyGradient} for eigenfunctions and harmonic
functions, and by Naber and Valtorta \cite{NaberValtorta} for the
Neumann $p$-Laplacian. See also Andrews and Xiong \cite{AndrewsXiong}
for comparison by two-point functions and Espinar, Gonz\'alez-Ib\'a\~nez
and Mar\'in \cite{EGMComparison} for semilinear Dirichlet problems.

We explain why the model in Sun \cite[Theorem~3.2]{SunComparison}
is always radial. In the notation of that paper, Lemma~2.5 gives
$sf/F\le 2(1-\mu)/\mu<p^*$, where $\mu>(n-2)/(2(n-1))$.
Since $f(0)=f'(0)=0$ and $F^{-1/2}$ is integrable at infinity,
\eqref{eq:critbounds} and \eqref{eq:localquotient} give
$H_f(0+)=0$ and $H_f=\infty$. Thus only case~(1) of
Theorem~\ref{comparison} occurs.

For radial solutions on hyperbolic space see \cite{BGGV}. For finite-energy solutions with a power and a spectral term see Mancini and Sandeep \cite{ManciniSandeep} and Ganguly and Sandeep \cite{GangulySandeep} for uniqueness and nondegeneracy in the semilinear case. For $1<p<n$, Dutta and Sandeep \cite[Theorem~1.1 of the preprint]{DuttaSandeep} proved radial symmetry and $-U'/U\to a_\lambda$ for the reaction $\lambda u^{p-1}+u^{r-1}$ with $0\le\lambda<(h/p)^p$ and $p<r\le p^*$, assuming also $r>2$ if $n=2$. Our comparison does not require finite energy.

For $p=2$, \eqref{eq:profile-intro} is a traveling wave equation. Related variational problems arise in the study of laminar flames \cite{Rosen}, the speed of fronts with a cutoff \cite{BenguriaDepassierLoss} and the selection of wave speeds \cite{LuciaMuratovNovaga}. Here the decreasing profile on the line has range $(0,\infty)$.

Hu, Xu and Yu \cite{HuXuYu} studied stability of the sharp gradient estimate for harmonic functions on surfaces of nonnegative curvature. For the function obtained from a power of the Green function, Colding \cite{Colding} proved a sharp gradient bound under nonnegative Ricci curvature. Honda and Peng \cite[Theorems~1.7 and~4.3 of the preprint]{HondaPeng} obtained almost rigidity on nonparabolic $\mathrm{RCD}(0,N)$ spaces under volume growth and density assumptions. They require near equality at one point in a prescribed annulus.

In Theorem~\ref{thm:near} we allow the volumes of the unit balls at the base points to tend to zero. We use the segment estimates of Cheeger and Colding \cite{CheegerColding} after a conformal change of metric. For convergence under Kato bounds we also refer to \cite{CMTLimits}.

\subsection*{Outline of the proofs}
\addcontentsline{toc}{subsection}{Outline of the proofs}

To prove Theorem~\ref{local} we first estimate the reaction and
then $|\nabla\log u|$ by iteration. The main difficulty in the
first step is that in \eqref{eq:bracket} the function $f(x,u)$
need not equal $F'(u)$. We test the divergence identity
\eqref{eq:flux} and the equation for $u$ with different powers of
$|\nabla u|^p+pF(u)/d$. Adding the two inequalities gives
\eqref{eq:weighted} without differentiating $f$. We choose
\[
\max(n,p)<N<np,\qquad \chi=\frac N{N-p},\qquad
\Lambda<p\chi,\qquad \beta=\frac{N-p}{N-1}.
\]
Since $N>n$, the tangential trace estimate leaves a strictly
positive quadratic term. After normalizing the local infimum
to one, we use the weighted estimate and the Sobolev inequality
to bound $F(u)$ in $L^{\beta\chi}$. The inequality
$\beta\chi=N/(N-1)>1$ then gives an $L^\nu$ bound for the potential
on $\{u>1\}$ with $\nu>N/p$ by \eqref{eq:potential-height}.
Positive powers of $\max\{u,1\}$ give the upper bound for $u$.
At low heights we apply the weak Harnack inequality with its
source term to a constant minus $(s-u)_+$. This controls the
measure of the set where the reaction is large. For an entire
solution we first bound $F_0$ at the local infimum by summing
its increments between medians on overlapping balls.

For the logarithmic gradient we use the higher power in the energy
inequality to estimate the initial integral, as in
\cite[Section~2.3 and Lemma~4.5]{SWZ}. Absorbing the Ricci deficit
anew at every step would impose a smallness condition depending
on the exponent. We instead divide $1+|\nabla\log u|^a$ by a
bounded positive function obtained from the Dirichlet resolvent.
The curvature terms then cancel before we start the iteration.

For the stability estimate the error along the solution belongs
to $L^{n,1}$ locally. We solve a linear Dirichlet problem on
$8U_j$ with data restricted to $U_j$, where the balls $U_j$
have successively halved radii. Two consecutive solutions
differ by a solution of the homogeneous equation on $U_{j+1}$.
We apply the mean value inequality to this difference and sum
over $j$. For the divergence term we need an exponent below $n$.
In dimension two we obtain it by higher integrability for the
adjoint equation. We use \eqref{eq:grad-log} on $\{|\nabla u|>1\}$,
where the coefficient of the quadratic error vanishes for $n=2$.

The first question in Theorem~\ref{comparison} is which solution on hyperbolic space gives the largest gradient. For a positive decreasing profile on the whole line with constant damping $H>0$, the speed as a function of height satisfies
    \[
    \alpha\Phi'=H\Phi^\alpha-f_0,\qquad
    \Phi=W^p,\qquad \Phi(0)=0.
    \]
The condition at zero need not determine $\Phi$. Prescribing the height at time zero, we take the infimum of the action with density $e^{Ht}(|v'|^p/p-F_0(v))$ on each half-line. When $H\ge H_{f_0}$, equality in Young's inequality gives the largest speed from the forward problem and the smallest from the backward problem. When $H_{f_0}\le h$, sending the central value of a radial solution to infinity selects the smaller speed at $H=h$. This explains why the limit can miss the sharp bound. When $H_{f_0}>h$, we restrict the tests to bounded heights and use $h\coth r\to h$ to rule out arbitrarily large admissible central values.

Theorems~\ref{comparison} and~\ref{stability} follow from a single comparison with the model of curvature $-\sigma^2$, $\sigma>1$ (Theorem~\ref{thm:unified}). For a trial speed $W$ we set
    \[
    P=|\nabla\log u|^p-\left(\frac{W(u)}u\right)^p .
    \]
In Lemma~\ref{lem:diff} the derivative of the error occurs only
inside a divergence. At contact the model contributes
$G'+G^2/h=h\sigma^2$ for both $G=h\sigma$ and
$G=h\sigma\coth(\sigma r)$. We use the excess $h(\sigma^2-1)$
to continue the comparison in the model parameter. We follow
Andrews and Xiong \cite{AndrewsXiong} and, for the radial
profiles, Sun \cite[Theorem~3.2]{SunComparison}.

After a linear correction for the two errors, Lemma~\ref{lem:decay}
excludes contact in the strict case, even when $P$ does not attain
its supremum. At equality the weak Harnack estimate
\eqref{eq:absorption-powers} controls both the mean deficit and the
mass of its source. Equality therefore propagates from one point
at a regular height.
There $z=U^{-1}(u)$ satisfies $|\nabla z|=1$ and $\Delta z=G(z)$,
so Bochner's formula determines the metric. At the pole both
gradients vanish. Comparison of the minima of $u$ on concentric
balls with $U$ gives contact on small spheres and reduces the
problem to the regular case.

    For Theorem~\ref{thm:harmonic} the differential inequality
    contains a nonnegative square which can vanish at a point.
If the supremum of the slope exceeds the larger root, we use
the weak Harnack inequality near points approaching the supremum
to estimate this square and the remainder in the transport inequality.
Where the slope is close to its supremum, the normalized spatial
term is then close in $L^2$ to a positive constant. Testing its
directional derivative against a suitable cutoff gives a positive
lower bound for the pairing, incompatible with the upper bound
obtained by integration by parts. To prove necessity we vary the coefficient of $(\cosh r)^{-L}u^q$ in a radial equation. For $\lambda=0$ the threshold $L+(q-d)h/d=2$ comes from the decay of $\coth r-1$ at infinity.

For a fixed reaction satisfying \eqref{upper} and $\lim_{B\downarrow0}H_{f_0}(B)\le h$, an upper bound at one point
suffices for comparison at each fixed $1<\sigma\le2$ if the errors
are small enough. Under \eqref{eq:window} we need no such bound. Away from the pole, a curvature change of order $k+\varepsilon$ then suffices. Near a trial pole of height $B$ the error can concentrate on a ball whose radius is comparable to the model radius. Integrating the flux through small spheres gives a lower bound of order $\sigma-1$ on that radius. We can therefore subtract a small multiple of $(\sigma-1)(\log(B/u))^{1/p}$ from the $p$-th power of the model logarithmic slope near $B$. The first and second derivatives of this correction together give the positive term in \eqref{eq:singular-gain}. To see why the curvature is the appropriate parameter, consider the least $\sigma$ for which $B$ is admissible. Even for two powers this function of $B$ can have a strict local minimum. A whole interval of large central values disappears as $\sigma$ decreases past the minimum in Proposition~\ref{prop:jump}.

For Theorem~\ref{thm:near} we set $z_j=U_j^{-1}(u_j)$, where $U_j$ is the comparison profile in Theorem~\ref{stability}. At a regular height we propagate the smallness of $1-|\nabla z_j|^p$ by a weak Harnack inequality. At the pole we estimate volume ratios by the flux through spheres. In the radial case we use the distance $r_j$ from an approximate pole in the conformal metric of \eqref{eq:ricone}. The two cases lead to the same linear equation. On fixed balls we approximate $\cosh r_j$ or $e^{z_j}$ by solutions of
    \[
    \Delta q_j=nq_j,\qquad
    \int_{B_R(o_j)}
    |\widetilde\nabla^2q_j-q_j\widetilde g_j|^2\,
    \mathrm d\widetilde\mu_j\longrightarrow0 .
    \]
Bochner's formula and the Kato bound give the integral estimate.
Using the segment argument of Cheeger and Colding
\cite{CheegerColding} in the conformal metric, we recover the
distance formulas \eqref{eq:warplaw}. One or two reference points
suffice to identify each vertical line. The identities for all
finite lists determine the measure.

For \eqref{eq:fixed} we argue by contradiction. If the improvement
fails as $\sigma\uparrow1$, Proposition~\ref{prop:long} provides
functions on balls of increasing radius. By cocompactness we may move their centers into a fixed compact set. A subsequential limit satisfies $|\nabla z|=1$ and $\Delta z=h$. The resulting warped product is isometric to $\mathbb H^n$.

\subsection*{Organization of the paper}
\addcontentsline{toc}{subsection}{Organization of the paper}

Section~\ref{sec:estimates} contains the local estimates and the proof
of Theorem~\ref{local}. In Section~\ref{sec:exact} we select the two
profiles and prove Theorems~\ref{comparison} and~\ref{stability}.
Section~\ref{sec:response} treats the sharp logarithmic bound and
the dependence of the profiles on curvature, including the jump for
two powers. In Section~\ref{sec:almost} we prove Theorem~\ref{thm:near}
and Corollary~\ref{thm:gap} and describe the possible suprema
of solutions at a jump.

\section{Universal estimates}\label{sec:estimates}

In the proof of Theorem~\ref{local} we shall first estimate
$f(x,u)/u^d$. We can then regard this quotient as a coefficient
in the equation for $\log u$. There is one difficulty in applying
Moser iteration to $|\nabla\log u|$. If we use \eqref{form} at
each step, the required upper bound for $k_T^\Omega$ tends to zero
as the exponent tends to infinity. We shall use the resolvent
estimate \eqref{eq:heat} to deal with this term before the iteration.

\subsection{Local inequalities and a divergence identity}

We write $aB$ for the ball concentric with $B=B_r(o)$ of
radius $ar$, and put $w_B=\fint_B w$,
$\|w\|_{q,B}=(\fint_B|w|^q)^{1/q}$ for $q>0$.
The supremum and infimum of a weak solution are understood in
the essential sense until we have proved its continuity.
We call $B$ an interior ball if the fixed dilates used below
are relatively compact in $\Omega$ and their radii do not exceed
$\sqrt T$. It suffices to consider $T<\infty$, since we may
increase $T$ to infinity. We assume $k_T^\Omega\le1/2$ and
specify below where a smaller bound is needed.

For $0<s\le r$, $1\le q<\infty$, $N\ge n$ and $1<m<N$ we have
    \begin{align}
        |B_r|/|B_s|&\le C(r/s)^n,\label{eq:vol}\\
        \|w-w_B\|_{q,B_r}&\le C_q r\|\nabla w\|_{q,B_{2r}},\label{eq:pi}\\
        \|w\|_{Nm/(N-m),B_r}
        &\le C_{m,N}(r\|\nabla w\|_{m,B_r}+\|w\|_{m,B_r})
        \quad(w\in W^{1,m}_0(B)).\label{eq:sob}
    \end{align}
The constants and required dilations depend only on $n$ and the displayed exponents. We also use two consequences for nonnegative $Q$. For $\psi\in W^{1,2}_0(\Omega)$ and $\mathcal L=\operatorname{div}(\mathbf A\nabla\,\cdot\,)$ with measurable symmetric $\kappa_0 I\le \mathbf A\le \kappa_1 I$, $\kappa_0>0$, we have
    \begin{align}
        \int_\Omega Q\psi^2
        &\le C k_T^\Omega(Q)
        \int_\Omega(|\nabla\psi|^2+T^{-1}\psi^2),\label{form}\\
        \|(\lambda-\mathcal L)^{-1}Q\|_{\infty,B}
        &\le C k_T^\Omega(Q),\qquad \lambda r^2\ \text{fixed and sufficiently large}.
        \label{eq:heat}
    \end{align}
The resolvent is Dirichlet on $B$. Here $\lambda r^2$ and $C$ may also depend on the ellipticity bounds.

To prove \eqref{eq:vol}, we use \eqref{eq:ray-kato} with $\kappa=0$. The conformal metric and the weighted measure there are uniformly equivalent to the original ones. Since $J_\varphi(t,\xi)\le C(t/s)^hJ_\varphi(s,\xi)$ for $0<s\le t$ in the range under consideration, polar integration gives the
exponent $h+1=n$.

For \eqref{eq:pi} we follow the proof of the segment inequality of Cheeger and Colding \cite[Theorem~2.11]{CheegerColding}. Join $x,y\in B$ by a minimizing $\widetilde g$-geodesic. It has length at most $Cr$ and lies in a fixed dilate $\lambda B$. For fixed $x$ we integrate $|\widetilde\nabla w|^q$ along the second half of each segment and then integrate in $y$. In polar coordinates about $x$ the endpoint density at $t$ is at most $C$ times the density at $s\in[t/2,t]$. Reversing the integrals gives the bound $Cr\int_{\lambda B}|\nabla w|^q$. Exchange $x,y$ for the first
half. H\"older's inequality on each segment and averaging over the
endpoints give \eqref{eq:pi} with $\lambda B$ in place of $2B$.
To reduce the dilation, cover $B$ by balls of radius $r/(10\lambda)$ and join their centers to $o$ by chains of such balls along
minimizing geodesics, with consecutive centers at most
$r/(20\lambda)$ apart. Doubling bounds the number of balls needed
and the ratio of their volumes to the volume of each overlap. Comparing the means on successive overlaps gives \eqref{eq:pi}, since every $\lambda$-dilate lies in $2B$.

For $y\in B$ and $0<s\le2r$, the relative ball $B_s(y)\cap B$ contains a ball of radius $s/4$ along a minimizing segment from $y$ to $o$. Its volume is therefore comparable to $|B_s(y)|$. Extend $w\in C_c^\infty(B)$ by zero. Subtracting the mean on the full ball gives \eqref{eq:pi} with $q=1$ on relative balls. By \eqref{eq:vol} the relative volumes have lower growth bound $c(s/r)^N$ for every $N\ge n$. We apply the strong estimate in
\cite[Theorem~5.1(1)]{HajlaszKoskela} on $B$ with restricted distance and measure, with Poincar\'e exponent $1$, gradient exponent $m$ and dimension $N$. Approximation gives \eqref{eq:sob}.

For a Dirichlet heat semigroup $P_t$ and $Q\ge0$ we have
\[
 \int_{j/\lambda}^{(j+1)/\lambda} e^{-\lambda t}P_tQ\,\mathrm dt
 =e^{-j}P_{j/\lambda}\left(\int_0^{1/\lambda} e^{-\lambda t}P_tQ\,\mathrm dt\right).
\]
Summing over $j\ge0$ and using $L^\infty$-contractivity, we
bound the resolvent norm by $(1-e^{-1})^{-1}$ times the norm
of the integral over $[0,1/\lambda]$. To prove \eqref{form},
take $Q$ bounded with compact support, $\psi\in C_c^\infty(\Omega)$
and $Y=(T^{-1}-\Delta_\Omega)^{-1}Q$. Testing the equation for
$Y$ with $\psi^2/(Y+\delta)$ and completing the square, we get
\[
 \int_\Omega\frac{Q\psi^2}{Y+\delta}
 \le\int_\Omega (|\nabla\psi|^2+T^{-1}\psi^2).
\]
Use $\|Y\|_\infty\le k_T^\Omega(Q)/(1-e^{-1})$ and let
$\delta\downarrow0$. Approximation in $\psi$ and monotone
convergence in $Q$ give the assertion. See also
\cite[Lemma~2.22]{CarronKato} and \cite[Theorem~3.1]{StollmannVoigt}.

For \eqref{eq:heat} let $p^D_{\mathcal L}$ denote the Dirichlet
heat kernel on $D$. We use the Riemannian form as reference in
\cite[Theorem~5.6(i)--(ii)]{LierlSaloffCoste}. We take $r_a=2r$
for the upper bound on $B$ and $r_a=4r$ for the lower bound on
$2B$, with interior parameter $1/2$. For a sufficiently large
fixed $b$ this gives
    \[
    p^B_{\mathcal L}(t,x,y)\le C p^{2B}_\Delta(bt,x,y)
    \le C p^\Omega_\Delta(bt,x,y)
    \quad (x,y\in B,\ 0<t\le r^2/b).
    \]
Indeed the volumes of the $\sqrt t$-balls at $x$ and $y$ differ by
a factor at most $C(1+\operatorname{dist}(x,y)/\sqrt t)^n$. Choosing
$b$ large leaves enough Gaussian decay to absorb this factor.
With $\lambda=b/r^2$ the first time interval contributes at most
$C k_T^\Omega(Q)$ since $b/\lambda=r^2\le T$. Summing as above
proves \eqref{eq:heat}.

    For $\mathcal L_m=\Delta_p$ with $m=p$ or $\mathcal L_m=\mathcal L$
    with $m=2$, the mean value and weak Harnack estimates we use are
    \begin{align}
        \mathcal L_m z\ge-P z^{m-1}
        &\ \Longrightarrow\
        \sup_{B_t} z\le C_q\left(\frac r{s-t}\right)^{N/q}
        \|z\|_{q,B_s},\qquad r/2\le t<s\le r,\label{eq:kmean}\\
        \mathcal L_m z\le0\ \text{on }B_{6r}
        &\ \Longrightarrow\
        \|z\|_{m-1,B_{2r}}\le C\inf_{B_{3r}}z .\label{wh}
    \end{align}
In \eqref{eq:kmean}, $z$ is a nonnegative weak subsolution on
$B_r$, $q>0$, $N\ge n$, $N>m$ and
$r^m\|P\|_{\nu,B_r}\le C_1$ for some $\nu>N/m$.
We may replace $P$ by $P_+$. For a linear operator with $m=2$
we may add $\mathbf b\cdot\nabla z$ or
$\operatorname{div}(\mathbf b z)$ on the left, provided
$r\|\mathbf b\|_\infty\le C_1$. Here $C_q$ may also depend
on $C_1,m,N,\nu$ and the ellipticity constants.

For supersolutions we also need estimates of $|\nabla v|^{m-1}$
and the measure on the right hand side. We follow the iteration
in Sun, Wang and Zhang \cite[Theorem~2.5]{SWZ}.
Let $d_m=m-1$ and suppose $v\ge0$ in $W^{1,m}_{\rm loc}(B_{6s})$
satisfies
    \[
    \mathcal L_m v+\mathbf b\cdot\nabla v\le Vv^{d_m}-\mu,\qquad
    s^m\|V\|_{n,B_{6s}}+s\|\mathbf b\|_\infty\le C_0 ,
    \]
where $V\ge0$, $\mu$ is a nonnegative Radon measure and $\mathbf b=0$ for $\Delta_p$. Then
\begin{equation}\label{eq:absorption-powers}
        \fint_{B_{2s}}\big(v^{d_m}+s^{d_m}|\nabla v|^{d_m}\big)
        +\frac{s^m\mu(B_s)}{|B_s|}
        \le C\big(\inf_{B_{3s}}v\big)^{d_m}.
\end{equation}

\begin{proof}[Proof of \eqref{eq:kmean} and \eqref{eq:absorption-powers}]
\emph{Positive powers.} We use Moser's iteration
\cite{MoserHarnack} in the form developed for quasilinear
equations by Serrin \cite[Theorems~1--2]{SerrinLocal} and
Trudinger \cite{TrudingerLocal}.
        Set $\chi=N/(N-m)$. For \eqref{eq:kmean} let $r/2\le t<s<r$,
        $j\ge m$, $D>0$ and
        \[
        z_D=\min(z,D),\qquad W=z z_D^{j/m-1},\qquad H=z z_D^{j-m}.
        \]
Let $\eta$ be a cutoff in $B_s$ equal to one on $B_t$, with $0\le\eta\le1$ and $|\nabla\eta|\le2/(s-t)$. We use $\eta^m H$ as a test function. For fixed $D$, $z^{m-1}H\le D^{j-m}z^m$, and the right hand side is integrable against $P$ on compact subsets since $z\in L^{m\chi}_{\rm loc}$
and $1/\nu+1/\chi\le1$. We can therefore pass to the limit from bounded truncations of $H$. Put $X=\eta z_D^{j/m-1}|\nabla z|$. Since
\[
H'\ge z_D^{j-m},\qquad z^{m-1}H=W^m,\qquad \eta|\nabla W|\le (j/m)X,
\]
the principal term controls $\int X^m$. When $m=2$, either drift term is bounded by $\int|\mathbf b|\eta W(jX+2W|\nabla\eta|)$. By Young's inequality,
        \[
        \int|\nabla(\eta W)|^m
        \le C j^{2m}\int\big((|\nabla\eta|^m+r^{-m}\eta^m)W^m
        +P(\eta W)^m\big).
        \]
        Write $\theta=N/(m\nu)<1$, $U=\|\eta W\|_{m\chi,B_s}^m$ and
        $V=\|W\|_{m,B_s}^m$. By \eqref{eq:sob} and interpolation,
        \[
        U\le C j^{2m}\left[\left(\frac r{s-t}\right)^m V
        +U^\theta V^{1-\theta}\right]
        \le \frac12U+Cj^{2m/(1-\theta)}\left(\frac r{s-t}\right)^m V .
        \]
        Letting $D\to\infty$, we obtain
        \[
        \|z\|_{\chi j,B_t}
        \le\left[Cj^{2m/(1-\theta)}\left(\frac r{s-t}\right)^m\right]^{1/j}
        \|z\|_{j,B_s}.
        \]
For $q\ge m$ put $j_i=q\chi^i$, $s_i=t+2^{-i}(s-t)$ and $\gamma=2m/(1-\theta)$. After $k$ steps we have
\[
\|z\|_{j_k,B_{s_k}}
\le \prod_{i=0}^{k-1}\left[Cj_i^\gamma 2^{m(i+1)}
 \left(\frac r{s-t}\right)^m\right]^{1/j_i}\|z\|_{q,B_s}.
\]
Since $\sum_i m/j_i=N/q$ and $\sum_i(1+i)/j_i<\infty$, we obtain \eqref{eq:kmean} as $k\to\infty$. For $0<q<m$ let $a_i=s-2^{-i}(s-t)$ and $M_i=\sup_{B_{a_i}} z$. The estimate with exponent $m$ and interpolation imply
\begin{align*}
 M_i&\le C\left(\frac{2^{i+1}r}{s-t}\right)^{N/m}
 M_{i+1}^{1-q/m}\|z\|_{q,B_s}^{q/m}\\
 &\le \delta M_{i+1}+C_\delta 2^{iN/q}
 \left(\frac r{s-t}\right)^{N/q}\|z\|_{q,B_s}.
\end{align*}
We choose $\delta<2^{-N/q}$ and sum with weights $\delta^i$. For $s<r$ the first estimate on a larger ball bounds all $M_i$. This proves
\eqref{eq:kmean}, also for $s=r$ by passage to the limit.

\emph{Weak Harnack inequality.}
We prove \eqref{eq:absorption-powers} for $s=1$. Dropping the nonpositive term $-\mu$ for the moment, we put $w=v+\delta$, $\delta>0$. Choose $\max(n,m)<N<nm$ and put $\chi=N/(N-m)$, $\tau=N/(mn)$. For $a<d_m$ and $0\le\phi\in\operatorname{Lip}_c(B_6)$ let
\[
I_a=\int\phi^m w^{a-m}|\nabla v|^m,\quad J_a=\int(|\nabla\phi|^m+\phi^m)w^a,\quad g=\phi w^{a/m}
\]
with volume normalized on $B_6$. The test $\phi^m w^{a-d_m}$, ellipticity and \eqref{eq:sob} imply
        \begin{align*}
            c(d_m-a) I_a
            &\le C I_a^{1-1/m} J_a^{1/m}+\int Vg^m\\
            &\le C I_a^{1-1/m} J_a^{1/m}
            +C(J_a+|a|^m I_a)^\tau J_a^{1-\tau}.
        \end{align*}
Here the first term includes the drift. For the last term we used
$1-1/n=\tau/\chi+1-\tau$. Young's inequality gives $I_a\le C_aJ_a$,
where $C_a$ grows at most polynomially as $a\to-\infty$.
For $a=0$, a cutoff on $B_{4b}(y)$ gives
\[
 b^m\fint_{B_{2b}(y)}|\nabla\log w|^m\le C
 \qquad (y\in B_{9/2},\ 0<b\le1/4).
\]
Thus \eqref{eq:pi} bounds the mean oscillation on $B_b(y)$. The local John--Nirenberg inequality \cite[Theorem~2.2]{Buckley} gives 
$$\fint_D\exp(\xi|\log w-(\log w)_D|)\le C$$ 
for some $\xi>0$ on balls of radius $1/16$ centered in $B_4$. A bounded number of these balls cover $B_4$. Along a chain to the center with steps of length at most $1/32$, the means on consecutive balls differ by at most $C$ by doubling. Hence 
$$\|w\|_{\xi,B_4}\|w^{-1}\|_{\xi,B_4}\le C.$$

For $2\le t<b\le4$ and $0\ne a<d_m$, \eqref{eq:sob} for $g$ with a cutoff between $B_t$ and $B_b$ yields
        \[
        \|w^{\operatorname{sgn}a}\|_{\chi|a|,B_t}
        \le\left[\frac{C(1+|a|^m C_a)}{(b-t)^m}\right]^{1/|a|}
        \|w^{\operatorname{sgn}a}\|_{|a|,B_b}.
        \]
For $a_i=-\xi\chi^i$ we use the radii $3+2^{-i}$. Then
\[
\|w^{-1}\|_{\infty,B_3}\le\|w^{-1}\|_{\xi,B_4}
\prod_{i=0}^\infty [C2^{m(i+1)}(1+|a_i|^m C_{a_i})]^{1/|a_i|}
\le C\|w^{-1}\|_{\xi,B_4}.
\]
The product converges by the polynomial bound on $C_{a_i}$.
The estimate for $\log w$ now implies $\|w\|_{\xi,B_4}\le C\inf_{B_3}w$.
For $0<q<d_m\chi$ choose $l\ge1$ with $q\chi^{-l}\le\xi$. We use
$a_i=q\chi^{i-l}$, $0\le i<l$, on $l$ equal steps from $4$ to $5/2$.
Since $a_{l-1}<d_m$, we obtain $\|w\|_{q,B_{5/2}}\le C_q\inf_{B_3}w$.
For $q=d_m$, this proves \eqref{wh} as $\delta\downarrow0$.

Take $a=d_m-\eta$ with $0<\eta<\min(d_m,\chi-1)$ and cut off $B_2$ in $B_{5/2}$. By H\"older and the bound for $I_a$,
        \[
        \fint_{B_2}|\nabla v|^{d_m}
        \le C\left(\fint_{B_{5/2}}w^a\right)^{d_m/m}
        \left(\fint_{B_{5/2}}w^{d_m(1+\eta)}\right)^{1/m}
        \le C(\inf_{B_3}w)^{d_m}.
        \]
Let $\delta\downarrow0$ and test the original inequality with
a cutoff in $B_2$ equal to one on $B_1$ and with bounded gradient.
The preceding estimate controls the terms involving $\nabla v$.
For $\int_{B_2}Vv^{d_m}$ we use H\"older's inequality with
$q=d_m n/(n-1)<d_m\chi$, since $N<nm$. This bounds $\mu(B_1)$.
Rescaling, we obtain \eqref{eq:absorption-powers}.
\end{proof}

For the two-dimensional argument in Section~\ref{sec:response}
we shall need the following consequence of \eqref{eq:vol} and
\eqref{eq:pi}. For measurable $S\subset B$, $v\in W^{1,1}(4B)$
and $\mu=\mathrm{vol}_g/|B|$, we have
\begin{equation}\label{eq:smallset}
\int_S|v|\,\mathrm d\mu\le C\mu(S)^{1/n}\int_{4B}(|v|+r|\nabla v|)\,\mathrm d\mu .
\end{equation}
Indeed, at almost every $x\in S$ telescope averages on $B_s(x)$ for $s=2^{-j}r$, $j\ge0$. The initial average is bounded by
$C\int_{2B}|v|\, \mathrm d\mu$. The difference at scale $s$ is at most $Cs\fint_{B_{2s}(x)}|\nabla v|$. Its integral over $S$ is  therefore bounded by
\[
    Cs\min\{1,\mu(S)(r/s)^n\}\int_{4B}|\nabla v|\,\mathrm d\mu
\]
by Fubini, doubling and $\mu(B_s(x))\ge c(s/r)^n$. Summing on either side of $s=r\mu(S)^{1/n}$ leads to \eqref{eq:smallset}.

We shall use the following integral form of Picone's inequality
(see Allegretto and Huang \cite{AHpicone}). If
$-\Delta_p u\ge L\ge0$ and $u>0$, we test with $\zeta^p(u+\delta)^{-d}$, where $\zeta\ge0$ is Lipschitz
with compact support. Writing $X=\zeta|\nabla\log(u+\delta)|$,
we obtain
\[
 d\int X^p+\int L\zeta^p(u+\delta)^{-d}
 \le p\int X^d|\nabla\zeta|
 \le d\int X^p+\int|\nabla\zeta|^p .
\]
Letting $\delta\downarrow0$, we get
\begin{equation}\label{eq:picone}
\int\zeta^p L/u^d\le\int|\nabla\zeta|^p.
\end{equation}
Here and below we use bounded, compactly supported Sobolev test functions when the vector field in the divergence belongs to the dual Lebesgue space and the source is locally integrable. By a partition of unity and convolution we may approximate such a test in the Sobolev norm and almost everywhere, preserving nonnegativity, a uniform bound and a common compact support.

For autonomous equations He, Sun and Youde Wang \cite[Lemmas~3.1--3.2]{HSW} give a Bochner formula and an $L^2_{\rm loc}$ estimate for the covariant derivative of $|\nabla u|^{p-2}\nabla u$. To integrate by parts across $\{\nabla u=0\}$, we adapt the cutoff in their proof of \cite[Lemma~2.5]{HSWcritical}. For related estimates in Euclidean space see \cite[Theorem~2.1]{CianchiMazya} and
\cite[Theorems~1.1--1.2]{MiaoPengZhou}.

\begin{lemma}\label{lem:flux}
A positive weak solution of \eqref{main} is locally bounded away from zero. It is locally bounded above if, on each relatively compact
open set, $f(x,u)\le C(1+u^{\Lambda-1})+P u^d$ almost everywhere on $\{u\ge1\}$, with $\Lambda<p^*$ and $P\in L^n_{\rm loc}$. Every locally bounded positive solution has a $C^{1,\gamma}_{\rm loc}$ representative for some local $\gamma>0$ and has no interior local minimum. For such a solution,
$\mathbf J=|\nabla u|^{p-2}\nabla u$ belongs to $W^{1,2}_{\rm loc}$, and $\nabla\mathbf J=0$ almost everywhere on $\{\nabla u=0\}$. This set has measure zero. For any $X\in W^{1,2}_{\rm loc}(TM)$ we have, in distributions,
\begin{equation}\label{eq:flux}
\operatorname{div}\big(\nabla_X X-(\operatorname{div} X)X\big)=\operatorname{tr}((\nabla X)^2)-(\operatorname{div} X)^2+\operatorname{Ric}(X,X).
\end{equation}
\end{lemma}

\begin{proof}
Since $\rho$ is bounded on compact subcharts, \eqref{wh} on small balls gives a positive local lower bound. For $p<n$ and $\Lambda>p$ put $\nu=\min\{n,p^*/(\Lambda-p)\}$. Otherwise take $\nu=n$. In both cases $\nu>n/p$ and $f(x,u)/u^d\in L^\nu_{\rm loc}$, by
Sobolev embedding and the growth bound on $\{u\ge1\}$. Choose $\max(n,p)<N<p\nu$ in \eqref{eq:kmean}. This gives local boundedness.

For locally bounded $u$ the right hand side is locally bounded.
In coordinates the vector field
$\mathcal A(x,\xi)=\sqrt{\det g}\,|\xi|_g^{p-2}g^{-1}\xi$
has $|D_x\mathcal A|\le C|\xi|^{p-1}$. For $\xi\ne0$,
$D_\xi\mathcal A$ is bounded above and below as a quadratic
form by positive multiples of $|\xi|^{p-2}I$, since in metric
orthonormal coordinates the radial and tangential factors are
$p-1$ and $1$. The source in coordinates has bounded density,
hence mass $O(r^n)$ on balls of radius $r$. Thus local
$C^{1,\delta}$ regularity for some $\delta>0$ follows from
\cite[Theorem~1.1]{AraujoZhang} for $p\ge2$ and
\cite[Corollary~1.7]{DongZhu} for $1<p<2$.
For the classical regularity theory see Tolksdorf \cite{Tolksdorf}.
At a local minimum $a$, \eqref{wh} applied to $u-a$ would give
$u=a$ nearby, contrary to $f(x,a)>0$.

For a smooth vector field $X$, the second derivatives in
\eqref{eq:flux} give $X^j[\nabla_i,\nabla_j]X^i=\operatorname{Ric}(X,X)$.
The identity follows for $X\in W^{1,2}_{\rm loc}$ by approximation,
since the products on both sides of the weak identity converge
in $L^1_{\rm loc}$.

It remains to prove that we can take $X=\mathbf J$. Write
$t=|\mathbf J|$. On a coordinate box compactly contained in
$\{t>0\}$ let $\delta_s$ denote a coordinate difference quotient.
With $\zeta$ smooth of compact support, we take
$-\delta_{-s}w$ as a test function, where $w=\zeta^2\delta_s u$.
Integrating by parts in the difference quotient gives
\[
\int(\mathbf A_s D\delta_s u+b_s)\cdot Dw =-\int\sqrt{\det g}\,f(x,u)\delta_{-s}w,\qquad
\mathbf A_s D\delta_s u+b_s=\delta_s[\mathcal A(x,Du)].
\]
The matrix $\mathbf A_s$ is the average of $D_\xi\mathcal A$
at the translated point along the segment between the two
gradients. The term $b_s$ is the difference quotient in $x$
with $Du(x)$ fixed. For small $|s|$ all these segments lie in
a fixed compact annulus by continuity of $Du$. Hence
$\mathbf A_s$ is uniformly elliptic and $\mathbf A_s,b_s,\delta_s u$
are bounded. Since $f(x,u)$ is bounded on the box and
$\|\delta_{-s}w\|_2\le\|Dw\|_2$, we obtain
\[
 c\|\zeta D\delta_s u\|_2^2\le C(1+\|\zeta D\delta_s u\|_2).
\]
This proves $u\in W^{2,2}_{\rm loc}(\{t>0\})$ by weak compactness. In particular no difference quotient of the source was used.

Throughout the paper we use the normalized linearization
        \[
        \mathbf A_e=I+(p-2)e\otimes e,\qquad |e|=1 .
        \]
For $e=\mathbf J/t$, differentiation gives
(cf.\ \cite[(3.1)]{HSW} and \cite[(2.14)]{SW})
        \[
        \nabla \mathbf J=|\nabla u|^{p-2}\mathbf A_e\nabla^2u,
        \qquad \nabla_{\mathbf J}\mathbf J=t\mathbf A_e\nabla t/d .
        \]
In the frame $e_1=e$ let $a_1=d$, $a_2=\cdots=a_n=1$.
The identity above and the symmetry of the Hessian give
\[
 \operatorname{tr}((\nabla\mathbf J)^2)
 =|\nabla u|^{2p-4}\sum_{i,j}a_i a_j u_{ij}^2
 \ge \min\{d,d^{-1}\}|\nabla\mathbf J|^2 .
\]
Test \eqref{eq:flux} for $\mathbf J$ with $\eta^2\chi(t)$, $\eta$ smooth of compact support, $\chi(t)=(1-\delta/t)_+^2$ extended by zero.
The test is supported off $\{t=0\}$, $0\le t\chi'\le2\sqrt\chi$, and
        \[
        -\chi'\nabla t\cdot(\nabla_{\mathbf J}\mathbf J+f(x,u)\mathbf J)
        \le t\chi'(-c(p)|\nabla t|^2+f(x,u)|\nabla t|)\le C_p f(x,u)^2 .
        \]
In the term containing $\nabla\eta$ we use
$$|\nabla_{\mathbf J}\mathbf J+f(x,u)\mathbf J|
\le t(|\nabla\mathbf J|+f(x,u)).$$ 
Young's inequality allows us to absorb half the trace term. We obtain
        \[
        \int_{t>0}\eta^2\chi|\nabla \mathbf J|^2
        \le C_p\int\big[\eta^2 f(x,u)^2+(|\nabla\eta|^2+\rho\eta^2)t^2\big].
        \]
Each $\chi \mathbf J$ vanishes near the critical set, and $|\nabla(\chi \mathbf J)|\le3\sqrt\chi|\nabla \mathbf J|$ off it.
Thus these fields are locally bounded in $W^{1,2}$ and converge to $\mathbf J$ locally in $L^2$. By weak compactness $\mathbf J\in W^{1,2}_{\rm loc}$. Its derivative vanishes almost everywhere on $\{t=0\}$ since each truncated derivative does. Now $\operatorname{div}\mathbf J=-f(x,u)<0$ almost everywhere excludes a critical set of positive measure.
\end{proof}

\subsection{Bounds for the solution and the reaction}

In Theorem~\ref{local} we can replace \eqref{eq:simple} by
    \begin{equation}\label{eq:increment}
        s f(x,s)\le\Lambda\int_t^s f(x,z)\,\mathrm dz+\Lambda_0 t f(x,t)
        \qquad(0<t\le s),\qquad \Lambda_0\ge1,\quad0<\Lambda<p^* .
    \end{equation}
Then $\epsilon$ depends on $n,p,\Lambda$ and $C$ also on $\Lambda_0$.

To see that \eqref{eq:simple} implies \eqref{eq:increment}, take $\Lambda=\max\{1,q+1\}$, $\Lambda_0=1$, and integrate 
$$f(x,z)\ge(z/s)^{\Lambda-1} f(x,s)$$ 
for $t\le z\le s$. Writing $F(x,s)=\int_0^s f(x,t)\,\mathrm dt$, we can also use
\begin{equation}\label{both}
 0<\ell\le s f(x,s)/F(x,s)\le\Lambda<p^*
\end{equation}
with $F$ finite. This gives \eqref{eq:increment} for $\Lambda_0=\Lambda/\ell$, and we may include $(F(x,u)/u^p)^{1/p}$ in \eqref{localest}. For example, 
$$f(x,s)=a(x)s^d(1+\delta\sin(\omega\log s))$$
satisfies \eqref{both} uniformly in $\omega$ for small $\delta>0$, whereas $s f_s/f=d+\omega\delta$ when $\omega\log s\in2\pi\mathbb Z$.

Dilate to unit scale. Assume that $u$ is a positive weak solution on a fixed large dilate of $B_1$, that this dilate is at an interior scale and that $T\ge1$. We will use the supersolution inequality on the larger ball and the following bounds on $B_1$ alone. Let $F\ge0$ be locally Lipschitz on $(0,\infty)$ and suppose
\begin{equation}\label{eq:bracket}
\begin{gathered}
            0\le sF'(s)\le\Lambda F(s)\quad\text{a.e. in }s,\qquad 0<\Lambda<p^*,\\
            F'(u)-P u^d\le f(x,u)\le \Lambda F(u)/u+P u^d,\qquad
            P\ge0,\quad \|P\|_{L^{n,1}(B_1)}\le D.
\end{gathered}
\end{equation}
The upper bound and $F(s)\le F(1)s^\Lambda$ for $s\ge1$ give local boundedness by Lemma~\ref{lem:flux}. The lower bound is then unambiguous, since the preimage of a null set of heights is null by coarea and Lemma~\ref{lem:flux}. For the next two lemmas we replace $F(s)$ by $F(s)+s^p$, $P$ by
$P+p$, $\Lambda$ by $\max(\Lambda,p)$ and $D$ by $D+p$. We keep the same letters. Both inequalities in \eqref{eq:bracket} are preserved and
\[
 F(s)\ge s^p,\qquad P\ge1,\qquad \Lambda\ge p .
\]

Choose $N>\max\{n,p\}$ so close to $\max\{n,p\}$ that
$N<np$ and $\Lambda<p\chi$, where $\chi=N/(N-p)$. We put
\begin{equation}\label{eq:weights}
 \beta=\frac{N-p}{N-1},\qquad m=\frac p\beta=1+d\chi,\qquad
 \gamma=p(1+\beta).
\end{equation}
We shall use both $\beta\chi=N/(N-1)>1$ and
$\gamma-2=2d-p(1-\beta)=d(2N-p-2)/(N-1)>0$.

To explain the choice of weight, suppose first that $u$ is
smooth and $-\Delta u=f(u)$, with $F'=f\in C^1$.
In Bochner's formula the term $-f'(u)|\nabla u|^2$
cancels with $f'(u)|\nabla u|^2$ in $\Delta F(u)$. Thus
\[
 \Delta\big(|\nabla u|^2/2+F(u)\big)
 =|\nabla^2u|^2+\operatorname{Ric}(\nabla u,\nabla u)-f(u)^2 .
\]
For a weighted estimate using this calculation see Sun
\cite[Lemma~2.2]{SunComparison}. Under \eqref{eq:bracket},
$f(x,u)$ may differ from $F'(u)$. We put
\[
 \mathcal E=|\nabla u|^p+\frac pd F(u)
\]
and use the two bounds in \eqref{eq:bracket} separately.

\begin{lemma}\label{lem:weighted}
For $k_T^\Omega\le\epsilon(n,p,\Lambda)$ and $0\le\zeta\le1$ Lipschitz with compact support in $B_1$,
\begin{equation}\label{eq:weighted}
\int\zeta^\gamma \mathcal E^\beta |\nabla\log u|^p \le C\int(|\nabla\zeta|^\gamma+\zeta^\gamma) F(u)^\beta.
\end{equation}
Here and in the next lemma $C$ may depend on $n,p,\Lambda,D$.
\end{lemma}

\begin{proof}
Let $\mathbf J=|\nabla u|^{p-2}\nabla u$. We first compute the
terms in \eqref{eq:flux} for $\mathbf J$. On $\{|\nabla u|>0\}$
put $e=\nabla u/|\nabla u|$ and
\[
 y=\frac{|\nabla u|^p}{\mathcal E},\qquad
 z=\frac{u f(x,u)}{d\mathcal E},\qquad
 \delta=\frac{u(f(x,u)-F'(u))}{d\mathcal E},\qquad
 \ell=\frac{Pu^p}{\mathcal E}.
\]
It follows from \eqref{eq:bracket} that
\begin{equation}\label{eq:smallerr}
 0\le z\le\chi(1-y)+\ell/d,\qquad -\ell/d\le\delta\le z.
\end{equation}
Since $\operatorname{div}\mathbf J=-f(x,u)$, we have
\[
 \begin{split}
 p\big(\nabla_{\mathbf J}\mathbf J-(\operatorname{div}\mathbf J)\mathbf J\big)
 &=\frac{\mathcal E|\mathbf J|}{u}\mathbf A_e X,\qquad
 X=\frac{pu}{d\mathcal E}\nabla|\mathbf J|+pz e,\\
 \frac{u\nabla\mathcal E}{\mathcal E}
 &=|\nabla u|(X-p\delta e).
 \end{split}
\]
Here we used $\nabla_{\mathbf J}\mathbf J=|\mathbf J|\mathbf A_e\nabla|\mathbf J|/d$. By Lemma~\ref{lem:flux} these formulas hold almost everywhere,
$X\in L^2_{\rm loc}$ and $\mathcal E\in W^{1,2}_{\rm loc}$.

Write $X=X_e e+X^\perp$. In an orthonormal frame with first vector $e$, the first diagonal entry of $pu\nabla\mathbf J/\mathcal E$ is $d(X_e-pz)$ and the sum of the others is $-dX_e$. The two off-diagonal blocks are $dX^\perp$ and $X^\perp$, up to transposition. Applying the trace inequality to the
tangential block as in the proof of \cite[(4.3)]{HSW} (see also \cite[(4.8)]{SW}), we obtain
\begin{align*}
 &\frac{pu^2}{\mathcal E^2}\big(\operatorname{tr}((\nabla\mathbf J)^2) -(\operatorname{div}\mathbf J)^2\big)\\
 &\qquad\ge\frac{nd^2}{(n-1)p}X_e^2+\frac{2d}p|X^\perp|^2-2d^2zX_e\\
 &\qquad\ge\left(1-\frac1m\right)|X|_{\mathbf A_e}^2+ c_0|X|^2-2d^2zX_e .
\end{align*}
Here $|X|_{\mathbf A_e}^2=dX_e^2+|X^\perp|^2$ and $c_0>0$, since $1-1/m=Nd/(p(N-1))$ and $N>n\ge2$.

For $0\le\eta\in\operatorname{Lip}_c(B_1)$ we test \eqref{eq:flux}
with $p\eta^2u^{2-p}\mathcal E^{\beta-1}$ and the equation
$-\operatorname{div}\mathbf J=f(x,u)$ with
$dm\eta^2u^{1-p}\mathcal E^\beta$. Both tests are admissible by
bounded Sobolev approximation, since $u$ and $\mathcal E$ are
locally bounded above and away from zero. Put
\[
 \mathcal M=u^{-p}\mathcal E^{1+\beta},\qquad
 Z=u^{1-p/2}\mathcal E^{(\beta-1)/2}|\mathbf J|.
\]
On adding the two identities, the terms containing $\nabla\eta$
combine to give
\begin{equation}\label{eq:weight-test}
 \int\eta^2\mathcal M\mathcal Q
 \le p\int\rho\eta^2Z^2
 -2\int\eta\sqrt{\mathcal M} Z
       \langle\mathbf A_e(X-me),\nabla\eta\rangle .
\end{equation}
In fact the derivatives of the two weights and the source in
the second identity contribute, after division by $\eta^2\mathcal M$,
\[
 y\langle\mathbf A_eX,(2-p)e+(\beta-1)(X-p\delta e)\rangle
 +dm\{d(y+z)-\beta y(X_e-p\delta)\}.
\]
Adding the last line of the trace estimate and using $m\beta=p$
and $m-1=d\chi$, we have, with $a=y+\chi(1-y)$ and $b=y+z$,
\[
 \mathcal Q=c_0|X|^2+\frac{da}{m}|X|_{\mathbf A_e}^2
 -2d^2bX_e+md^2b+pd\,y\delta\big((1-\beta)X_e+p\big).
\]
We claim that
\begin{equation}\label{eq:Qpos}
 \mathcal Q\ge c_1(|X|^2+y+z)-C\ell^2,\qquad c_1>0 .
\end{equation}
Indeed, the coefficient of $X_e$ is nonpositive by
$\delta\le z$ and $p(1-\beta)<2d$. Hence we may replace $X_e$
by $|X_e|$ in taking a lower bound. By \eqref{eq:smallerr},
$b\le a+\ell/d$, whence $b\le\sqrt{ab}+\ell/d$. It follows that
\[
 \mathcal Q\ge c_0|X|^2+
 \frac{d^2}{m}\big(\sqrt a\,|X_e|-m\sqrt b\big)^2
 -C\ell(|X|+y).
\]
Since $a\le\chi$ and $y^2\le b$, the first two terms control
$|X|^2+b$. Young's inequality proves \eqref{eq:Qpos}.

We next estimate the Ricci term in \eqref{eq:weight-test}.
By Lemma~\ref{lem:flux}, $Z\in W^{1,2}_{\rm loc}$ and
\[
 \frac{\nabla Z}{\sqrt{\mathcal M}}
 =\frac dp(X-pz e)+\frac y2\big((2-p)e+(\beta-1)(X-p\delta e)\big).
\]
By \eqref{eq:smallerr}, $z^2+\delta^2\le C(z+\ell^2)$.
Applying \eqref{form} to $\eta Z$ and using $T\ge1$, we get
\[
 \int\rho\eta^2 Z^2
 \le Ck_T^\Omega\int\big\{\eta^2\mathcal M(|X|^2+y+z+\ell^2)
                +(\eta^2+|\nabla\eta|^2)Z^2\big\}.
\]
Choose $k_T^\Omega$ small in terms of $n,p,\Lambda$ and use
\eqref{eq:Qpos}. With $t=|\nabla\log u|$ and
$j=1+|\nabla\eta|/\eta$ on $\{\eta>0\}$, Young's inequality
for the term involving $X$ in \eqref{eq:weight-test} gives
\[
 \int\eta^2\mathcal E^\beta t^p
 \le C\int_{\{\eta>0\}}\eta^2
 \big(j^2Z^2+j\mathcal E^\beta t^d+u^{p\beta}P^2\big).
\]
Here $\mathcal M y=\mathcal E^\beta t^p$,
$\sqrt{\mathcal M}Z=\mathcal E^\beta t^d$ and
$\mathcal M\ell^2\le u^{p\beta}P^2$.

Since $0<\beta<1$, we have
\[
 Z^2=u^p\mathcal E^{\beta-1}t^{2d}\le u^{p\beta}t^{\gamma-2},
 \qquad
 \mathcal E^\beta t^d\le u^{p\beta}t^{\gamma-1}
           +(p/d)^\beta F(u)^\beta t^d.
\]
Thus Young's inequality with $\gamma>2$ bounds
$j^2Z^2+j\mathcal E^\beta t^d$ by
$\varepsilon\mathcal E^\beta t^p+C_\varepsilon j^\gamma F(u)^\beta$,
since $j\ge1$ and $F(u)\ge u^p$. Taking $\varepsilon$ small and
$\eta=\zeta^{\gamma/2}$ leaves only
$\int P^2\zeta^\gamma u^{p\beta}$ to estimate on the right.

Put $v=\zeta u^{p\beta/\gamma}$ and use normalized norms on $B_1$.
For $n>2$, H\"older's inequality and \eqref{eq:sob} for
$v^{\gamma/2}$ give
\[
 \fint_{B_1} P^2 v^\gamma
 \le C D^2\big(\|v\|_\gamma^\gamma+
          \|\nabla v\|_\gamma^2\|v\|_\gamma^{\gamma-2}\big).
\]
For $n=2$ the left hand side is at most $D^2\|v\|_\infty^\gamma$.
Extend $v$ by zero and telescope its averages on balls of radii
$2^{-i}r_0$ about each Lebesgue point in $B_1$. For $0<r_0<1/2$,
\eqref{eq:vol} and \eqref{eq:pi} give
\[
 \|v\|_\infty\le C r_0^{-2/\gamma}\|v\|_\gamma+
 C\sum_{i\ge0}(2^{-i}r_0)^{1-2/\gamma}\|\nabla v\|_\gamma .
\]
Since $\gamma>2$, Young's inequality in the first case and a small
$r_0$ in the second give, for every $\varepsilon>0$,
\[
 \fint_{B_1}P^2v^\gamma\le
 \varepsilon\|\nabla v\|_\gamma^\gamma+C_\varepsilon\|v\|_\gamma^\gamma .
\]
Now, there holds true 
$$|\nabla v|^\gamma\le C u^{p\beta}|\nabla\zeta|^\gamma+
C\zeta^\gamma\mathcal E^\beta t^p.$$ 
Taking $\varepsilon$ small proves \eqref{eq:weighted}.
\end{proof}

To apply the iteration to $\max\{u,1\}$, we need a bound for $f(x,u)/u^d$ on $\{u>1\}$ in some $L^\nu$ with $\nu>N/p$.
\begin{lemma}\label{lem:level}
Under the hypotheses of Lemma~\ref{lem:weighted}, take $\inf_{B_1}u\le1$ and $F(1)\le D+1$. Then
\[
\sup_{B_{1/8}}(u+F(u))\le C .
\]
\end{lemma}

\begin{proof}
We normalize the volume of $B_1$ to one. By \eqref{wh} and doubling, $\int u^d\le C$. Set
        \[
        Y=F(u)^\beta,\qquad a=\frac{d}{p\chi\beta}\in(0,1).
        \]
Since $F(s)\le (D+1)\max(1,s^{p\chi})$, we have $\int Y^a\le C$. Moreover, by \eqref{eq:bracket},
        \[
        |\nabla Y^{1/p}|^p\le C\mathcal E^\beta|\nabla\log u|^p .
        \]
Choose $\omega\in(0,1)$ by $1=(1-\omega)/\chi+\omega/a$. For a cutoff function $0\le\xi\le1$ equal to one on $B_{3/4}$ and supported in $B_1$ with $|\nabla\xi|\le8$, set $\eta=\xi^{1/\omega}$. By \eqref{eq:sob} for $\eta^{\gamma/p}Y^{1/p}$, \eqref{eq:weighted} and H\"older's inequality,
        \[
        A:=\|\eta^\gamma Y\|_\chi
        \le C\int(\eta^\gamma+|\nabla\eta|^\gamma)Y
        \le C\int\eta^{\gamma(1-\omega)}Y
        \le CA^{1-\omega}\left(\int Y^a\right)^{\omega/a}.
        \]
As $A$ is finite by local boundedness, it follows that
\[
\int_{B_{3/4}}F(u)^{\beta\chi}\le C.
\]

On $\{u>1\}$ the growth bound implies $F(u)^{1/\chi}\le C u^p$. Thus
\begin{equation}\label{eq:potential-height}
\mathbf1_{\{u>1\}}\frac{F(u)}{u^p}\le C F(u)^{p/N}, \qquad \nu:=\min\{n,\beta\chi N/p\}>N/p ,
\end{equation}
since $\beta\chi=N/(N-1)$ and $N<np$. Consequently $V=\mathbf1_{\{u>1\}}f(x,u)/u^d$ satisfies $\|V\|_{\nu,B_{3/4}}\le C$ by \eqref{eq:bracket}.
Let $w=\max(u,1)$. For $\phi\ge0$ we test the equation for $u$ with
$\phi\min\{1,(u-1)_+/\delta\}$. The derivative of the truncation
contributes a nonnegative integral on the left. As $\delta\downarrow0$
we obtain $\Delta_p w\ge-Vw^d$.

We can now use the positive power iteration \eqref{eq:kmean}
with $m=p$, $q=d$ and $r=3/4$. It gives
\[
 \sup_{B_{3/8}} w\le C\|w\|_{d,B_{3/4}}\le C
\]
by the first estimate of the proof. The growth bound for $F$
finishes the proof.
    \end{proof}

We shall use the following lemma for $(s-u)_+$ and for the
positive part of the gradient excess. In both applications
we need a lower bound for the source only on $\{w>0\}$.
    
\begin{lemma}\label{lem:decay}
Write $\mathcal L=\mathcal L_m$ as in \eqref{eq:kmean} on an interior ball $B=B_r$. Take $r\|\mathbf b\|_\infty\le C_0$ in the linear case and $\mathbf b=0$ for $\Delta_p$. Suppose $0\le w\le M_0$ belongs to $W^{1,m}_{\rm loc}(B)$ and, weakly,
        \[
        \mathcal L w+\mathbf b\cdot\nabla w\ge \ell\mathbf1_{\{w>0\}}-P,
        \qquad \ell>0,\quad P\ge0 .
        \]
For $1/2\le\theta<1$ we have
        \[
        \ell r^m\ge C_\theta M_0^{m-1}\quad\Longrightarrow\quad
        \sup_{\theta B}w\le C_\theta(r^m\|P\|_{n,B})^{1/(m-1)}.
        \]
The constants depend on $n,m,\theta,C_0$ and the ball and operator bounds.
\end{lemma}

\begin{proof}
Put $d_m=m-1$ and suppose $w\le M$ on $B_{6s}(y)\subset B$. Set
        \[
        H=(s^m\|P\|_{n,B_{6s}(y)})^{1/d_m},\qquad v=M-w+H .
        \]
Since $v\ge H$, apply \eqref{eq:absorption-powers} with $V=P/H^{d_m}$, taken as zero for $H=0$, and $\mu=\ell\mathbf1_{\{w>0\}}\,\mathrm d\mathrm{vol}$. On $\{w=0\}$ we have $v\ge M$. Thus
        \[
        \frac{M^{d_m}|B_s(y)\cap\{w=0\}| +\ell s^m|B_s(y)\cap\{w>0\}|}{|B_s(y)|}
        \le C\big(M-\sup_{B_{3s}(y)}w+H\big)^{d_m}.
        \]
Choose $s$ so that $\ell s^m=M^{d_m}$. The left hand side is then $M^{d_m}$. By \eqref{eq:vol} we have
$$H^{d_m}\le Crs^{m-1}\|P\|_{n,B}.$$ 
Hence, with $0<c<1$,
\[
 \sup_{B_{3s}(y)}w\le(1-c)M+C(r^m\|P\|_{n,B})^{1/d_m}.
\]

Suppose $M_0>0$. Set $M_i=(1-c/2)^iM_0$ and $s_i=(M_i^{d_m}/\ell)^{1/m}$. Starting with $B_r$, decrease the radius by $6s_i$ at the $i$th step. The hypothesis gives
\[
 6\sum_i s_i=\frac{6(M_0^{d_m}/\ell)^{1/m}}{1-(1-c/2)^{d_m/m}}\le(1-\theta)r
\]
if $C_\theta$ is sufficiently large. As long as $C(r^m\|P\|_{n,B})^{1/d_m}\le cM_i/2$, the preceding estimate at each center of the smaller ball lowers the bound from $M_i$ to $M_{i+1}$. When this condition first fails we have the desired bound. If $P=0$, we let $i\to\infty$.
\end{proof}

We apply Lemma~\ref{lem:decay} to the sublevel sets of $u$ to estimate a nonincreasing part of the reaction.

\begin{lemma}\label{lem:cut}
On a ball $B=B_r$ at an interior scale let $u$ be a locally bounded positive solution of \eqref{main} and let $f_-\ge0$ be nonincreasing on its range. Suppose that
\[
f(x,u)\ge f_-(u)-P,\qquad P\ge0.
\]
For any $M_0>0$ with $f_-(u)=0$ when $u>\inf_B u+M_0$, we have
\begin{equation}\label{eq:cut}
\|(f_-(u)-C r^{-p}M_0^d)_+\|_{L^{n,1}(B_{r/2})}\le C\|P\|_{L^{n,1}(B)}.
\end{equation}
Here $C$ depends only on $n,p$ and the ball constants.
\end{lemma}

\begin{proof}
After rescaling we may assume $r=1$. Put $\epsilon=\|P\|_{L^{n,1}(B)}<\infty$ and $H=\epsilon^{1/d}$. For $\ell\ge L=C_0M_0^d$ let $D_\ell=\{f_-(u)>\ell\}$. If $D_\ell$ is nonempty, then, up to a null set,
\[
 D_\ell=\{u<t_\ell\},\qquad t_\ell\le\inf_B u+M_0 .
\]
Indeed $f_-$ is nonincreasing and every level set of $u$ is null by the coarea formula and Lemma~\ref{lem:flux}. Let $w=(t_\ell-u)_+$. In the equation for $u$ multiply a nonnegative test by $\min\{1,w/\delta\}$ and let $\delta\downarrow0$. We obtain $\Delta_p w\ge\ell\mathbf1_{\{w>0\}}-P$.
Since $w\le M_0$ and $\|P\|_{n,B}\le\epsilon$ by Minkowski's inequality, Lemma~\ref{lem:decay} gives, for $C_0$ large,
\begin{equation}\label{eq:cutheight}
\sup_{B_{3/4}}w\le CH.
\end{equation}
For $H=0$ this proves \eqref{eq:cut}.

Take $0\le\eta\le1$ supported in $B_{3/4}$, equal to one on $B_{1/2}$, with $|\nabla\eta|\le C$. Set $k=2np$ and test the equation for $u$ with
$\eta^k(\min(1,w/\delta)+w/H)$. The derivatives in $w$ have the same sign. By \eqref{eq:cutheight} and Young's inequality the cutoff term is bounded by
        \[
        \frac1{2H}\int_{D_\ell}\eta^k|\nabla u|^p
        +C\epsilon\int_{D_\ell}\eta^{k-p}.
        \]
Absorb the first term and let $\delta\downarrow0$. Since $f(x,u)>0$ and $f(x,u)\ge\ell-P$ on $D_\ell$, this gives
        \[
        \ell\,\nu(D_\ell)\le\int_{D_\ell} Z\,\mathrm d\nu,\qquad
        \mathrm d\nu=\eta^k\,\mathrm d\mu,\qquad
        Z=P+C\epsilon\eta^{-p}\quad\text{on }\{\eta>0\},
        \]
where $\mu$ is normalized volume on $B$. The choice of $k$ ensures
        \[
        \nu\{Z>\tau\}\le\mu\{P>\tau/2\}
        +\min\{1,(C\epsilon/\tau)^{2n}\}.
        \]
It follows that
\[
 \int_0^\infty\nu\{Z>\tau\}^{1/n}\,\mathrm d\tau\le C\epsilon .
\]
In the estimate of $\ell\,\nu(D_\ell)$, the set $\{Z\le\ell/2\}$ contributes at most $\ell\,\nu(D_\ell)/2$. On the remaining
set we sum over the levels $2^{j-1}\ell<Z\le2^j\ell$, $j\ge0$, and take the $n$th root to obtain
\[
\nu(D_\ell)^{1/n}\le C\sum_{j\ge0}2^{j/n}\nu\{Z>2^{j-1}\ell\}^{1/n}.
\]
Integrate from $L$ to infinity. The series $\sum_{j\ge0}2^{-j(1-1/n)}$ converges. Since $\nu=\mu$ on $B_{1/2}$, doubling gives \eqref{eq:cut}.
\end{proof}

\subsection{Moser iteration for the logarithmic gradient}\label{sec:res-nm}

For $V_u=f(\cdot,u)/u^d$ bounded we can absorb the Ricci
deficit before iterating, by dividing by a single positive
function. This gives the gradient estimate in Theorem~\ref{local}.
In Theorem~\ref{stability} we only control the local $L^{n,1}$
norm of $V_u$. We begin with the linear estimates for this case.
For the role of $L^{n,1}$ in gradient regularity in Euclidean
space see Kuusi and Mingione \cite{KM}.

Let $B=B_r\ne M$ be at an interior scale through $8B$, and let
$\mathcal L=\operatorname{div}(\mathbf A\nabla\,\cdot\,)$ and $\lambda$
be as in \eqref{eq:heat}. Write $G_\lambda=(\lambda-\mathcal L)^{-1}$
with zero Dirichlet data. Norms without a domain refer to $B$ with normalized volume.

For bounded data we claim
    \begin{align}
        \|G|g|\|_\infty&\le Cr^2\|g\|_{L^{n,1}},
        &\|G g^2\|_\infty&\le Cr^2\|g\|_{L^{n,1}}^2\quad(n>2),
        \label{eq:scalar-lorentz}\\
        \|G\operatorname{div}\mathbf F\|_{\infty,B}
        &\le Cr\|\mathbf F\|_{L^{n,1}(B)} &&(n\ge2).
        \label{eq:divdata}
    \end{align}
    Here $G=(\lambda'-\mathcal L-\mathbf b\cdot\nabla)^{-1}$
    on $B$ with zero Dirichlet values, $r\|\mathbf b\|_\infty\le C_0$,
    and $\lambda'\ge\lambda$ with $\lambda'r^2$ fixed and sufficiently
    large in terms of $C_0$ and the ellipticity bounds.
    For $\mathbf b=0$ we may take $\lambda'=\lambda$.

    \medskip\noindent\emph{Scalar data.}
    For $S\subset B$ write $a=|S|/|B|$. By the Gaussian upper
    bound used in \eqref{eq:heat}, doubling and contractivity,
    \[
    \|G_\lambda\mathbf1_S\|_\infty
    \le C\int_0^{1/\lambda}\min\{1,a(r/\sqrt t)^n\}\,\mathrm dt
    \le Cr^2
    \begin{cases}
        a^{2/n},& n>2,\\
        a^{1/2},& n=2.
    \end{cases}
    \]
    Indeed we sum a geometric series on intervals of length
    $1/\lambda$ and split the first integral at $r^2a^{2/n}$,
    using $a(1+|\log a|)\le C\sqrt a$ in the plane.
    For $b(s)=(|\{|g|>s\}|/|B|)^{1/n}$ we have
\[
\int_0^\infty 2s b(s)^2\,\mathrm ds\le(\int_0^\infty b)^2
\]
    by monotonicity. Integration over the levels of $|g|$ proves
    \eqref{eq:scalar-lorentz} for $G_\lambda$.

We will need a form estimate for $Y=G_\lambda Q$, with $Q\ge0$.
Write $M_0=\|Y\|_\infty$. The heat kernel representation yields
$0\le Y\le M_0$. With the test $(M_0-Y)\phi^2$ we obtain
\[
\kappa_0\int_B\phi^2|\nabla Y|^2
\le \lambda M_0^2\int_B\phi^2+
 2\kappa_1 M_0\int_B|\phi||\nabla\phi||\nabla Y|.
\]
Hence, by approximation and Fatou's lemma,
\begin{equation}\label{eq:scalar-form}
 r\|\phi\nabla Y\|_2\le C M_0(\|\phi\|_2+r\|\nabla\phi\|_2)
 \qquad(\phi\in W^{1,2}_0(B)).
\end{equation}
For $0<\sigma<1$, we use a cutoff in this inequality and another in the
equation for $Y$ to get
\begin{equation}\label{eq:scalar-energy}
 r\|\nabla Y\|_{2,\sigma B}+r^2\fint_{\sigma B}Q\le C_\sigma M_0.
\end{equation}

\medskip\noindent\emph{Divergence data.}
We estimate the mean of the solution by duality. Summation over
the radii will require an $L^a$ estimate of the datum with $a<n$.
For $n=2$ this calls for higher integrability of the gradient of
the adjoint solution.
    Extend $\mathbf A$ by $I$ and the bounded data $Q\ge0$,
    $\mathbf F,\mathbf b$ by zero from $B$ to $2B$, with
    $r\|\mathbf b\|_\infty\le C_0$. Fix $0\le\tau r^2\le C_1$.
    For $U=B_s$ with $32U\subset2B$ and $s/r$ sufficiently small,
    let $v_U\in W^{1,2}_0(8U)$ solve
    \[
    (\tau-\mathcal L-\mathbf b\cdot\nabla)v_U
    =\mathbf1_U Q+\operatorname{div}(\mathbf1_U\mathbf F).
    \]
    For some $1<a<n$, with $a=2$ if $n>2$, we claim
    \begin{equation}\label{eq:res-local-mean}
        \fint_U |v_U|\le C\left(s^2\fint_U Q+s\|\mathbf F\|_{a,U}\right).
    \end{equation}

Since $B\ne M$, the diameter of $M$ is at least $r$. For $24s<r$
we can therefore take a minimizing segment of length $12s$ from
the center of $U$. The ball of radius $s$ about its endpoint
lies in $16U\setminus8U$ and has volume comparable to $|16U|$.
By zero extension and \eqref{eq:pi} on $16U$ we have the Dirichlet Poincar\'e
    inequality on $8U$. The form and its adjoint are therefore
    coercive for $s/r$ small in terms of $C_0$ and the ball and
ellipticity bounds. For $0\le\xi\le\mathbf1_U$ solve the adjoint problem
\[
 (\tau-\mathcal L)\phi+\operatorname{div}(\mathbf b\phi)=\xi,
 \qquad \phi\in W^{1,2}_0(8U).
\]
Testing first with the negative part and then with $\phi$ gives
$\phi\ge0$ and $\|\phi\|_{2,8U}+s\|\nabla\phi\|_{2,8U}\le Cs^2$.
For $z=\phi+s^2$ we have
\[
 \mathcal Lz-\operatorname{div}\big((\phi/z)\mathbf b z\big)
 =\tau\phi-\xi\ge-s^{-2}z.
\]
Thus \eqref{eq:kmean} with $m=q=2$ gives $\sup_{4U}\phi\le Cs^2$.

    In dimension two put $g=|\nabla\phi|+s$. On a ball $V$ of radius
    $b\le s$ with $4V\subset4U$, testing with $\phi-\phi_{2V}$
    times a squared cutoff function supported in $(3/2)V$ gives
    \[
    \fint_V g^2\le Cb^{-2}\fint_{(3/2)V}|\phi-\phi_{2V}|^2+Cs^2
    \le C\left(\fint_{4V}g^{3/2}\right)^{4/3}.
    \]
    Indeed $|\mathbf b\phi|\le Cs$ and $|\xi-\tau\phi|\le C$
    on $4U$. For the second inequality apply \eqref{eq:sob} with
    $m=3/2,N=2$ to the difference cut off in $2V$, then use
\eqref{eq:pi}. For any $2V\subset3U$ we deduce
$\|g\|_{2,V}\le C\|g\|_{3/2,2V}$. Indeed the distance from the
center of $V$ to the complement of $3U$ is at most $6s$ by the
segment above, so $b\le3s$. Cover $V$ by a bounded number of
balls of radius $b/10$ centered in $V$. Their fourfold dilates
lie in $2V$, and doubling gives the claim.

We apply \cite[Theorem~2.2, p.~9 of the preprint]{BernicotFrey}
on $2U$ with exponents $3/2,2$ and dilations $3/2,7/4$.
The preceding inequality gives the required maximal function
bound since $2V\subset3U\subset(7/2)U$. We use $8U$ with restricted
distance and measure. It is doubling since each relative ball
of radius $t\le16s$ contains a ball of radius $t/4$ along a
minimizing segment to the center. For some $\nu>0$ we obtain
    \begin{equation}\label{eq:highergrad}
        \|g\|_{2+\nu,2U}\le C\|g\|_{3/2,4U}\le Cs .
    \end{equation}
Take $\xi=\mathbf1_{U\cap\{v_U>0\}}$ and then
$\xi=\mathbf1_{U\cap\{v_U<0\}}$. In either case
\[
 \left|\int_U \xi v_U\right|
 =\left|\int_U(Q\phi-\mathbf F\cdot\nabla\phi)\right|.
\]
Adding the two bounds proves \eqref{eq:res-local-mean} with
$a=2$ for $n>2$ and $a=(2+\nu)/(1+\nu)<2$ for $n=2$.

Fix $x\in U/2$ and put $s_j=2^{-j}s$, $U_0=U$,
$U_j=B_{s_j}(x)$ for $j\ge1$. We use the same $\tau$ and
coefficients at all scales. On $U_{j+1}$ the two data agree
as distributions, so $v_{U_j}-v_{U_{j+1}}$ solves the homogeneous
equation there. Applying \eqref{eq:kmean} with $q=1$ to its
positive and negative parts gives, by doubling,
    \[
    \sup_{U_{j+2}}|v_{U_j}-v_{U_{j+1}}|
    \le C\left(\fint_{U_j}|v_{U_j}|+\fint_{U_{j+1}}|v_{U_{j+1}}|\right).
    \]
    We sum up to $k-2$ and average on $U_k$. By doubling the
    remaining average of $|v_{U_{k-1}}|$ is bounded by its mean on
    $U_{k-1}$ times a fixed constant. Thus at Lebesgue points,
    \begin{equation}\label{eq:res-local-sum}
        |v_U(x)|\le C\sum_{j\ge0}
        \left(s_j^2\fint_{U_j} Q+s_j\|\mathbf F\|_{a,U_j}\right).
    \end{equation}
    For $1\le m<n$ and $f$ extended by zero from $B$,
    \begin{equation}\label{eq:res-layers}
        \sum_{j\ge0}s_j\|f\|_{m,U_j}\le C_m r\|f\|_{L^{n,1}(B)} .
    \end{equation}
    For an indicator of relative measure $z$ in $B$, we split at
    $s_j=rz^{1/n}$ and use \eqref{eq:vol} to bound the sum by
    \[
    C\sum_j s_j\min\{1,(r/s_j)^{n/m}z^{1/m}\}\le C_m rz^{1/n}.
    \]
The part with $s_j>rz^{1/n}$ is summable uniformly because $m<n$.
Integrating
the indicators of $\{|f|>t\}$ and using Minkowski's inequality
gives \eqref{eq:res-layers}.

Suppose now that $32U\subset B$. For $s_j^2/2\le t\le s_j^2$
the Dirichlet kernel on $B$ dominates the one on $2U_j$,
which is at least $c/|U_j|$ on $U_j\times U_j$ by
\cite[Theorem~5.6(i)]{LierlSaloffCoste}. These time intervals
are disjoint and $e^{-\lambda t}\ge c$. Averaging the first
$k+1$ contributions to $G_\lambda Q$ on $U_k$ gives
\[
 \sum_{j=0}^k s_j^2\fint_{U_j} Q\le C\fint_{U_k}G_\lambda Q
 \le C\|G_\lambda Q\|_\infty .
\]
Let $k\to\infty$ in this bound and use \eqref{eq:res-local-sum}.
Testing with $\eta^2v_U$ for a cutoff in $U/2$ equal to one on
$U/4$ then gives
\begin{equation}\label{eq:res-local-bound}
\|v_U\|_{\infty,U/2}+s\|\nabla v_U\|_{2,U/4}\le C\left(\|G_\lambda Q\|_\infty+r\|\mathbf F\|_{L^{n,1}(B)}\right),
\end{equation}
since $s\|\mathbf F\|_{2,U}\le Cr\|\mathbf F\|_{L^{n,1}(B)}$.

\medskip\noindent\emph{Iteration for the Dirichlet problem.}
It remains to prove \eqref{eq:scalar-lorentz} and \eqref{eq:divdata}
on the whole ball in the presence of a drift. Write
\[
P=\lambda'-\mathcal L-\mathbf b\cdot\nabla,\qquad
v=G(Q+\operatorname{div}\mathbf F),\qquad Y=G_\lambda Q,\qquad
M_0=\|Y\|_\infty.
\]
On $2B$ let $w\in W^{1,2}_0(2B)$ solve $Pw=\operatorname{div}\mathbf F$
with the extended data. On $B$ we have
\[
P(v-Y)=R+\operatorname{div}\mathbf F,\quad
R=(\lambda-\lambda')Y+\mathbf b\cdot\nabla Y,\quad
r^2\|R\phi\|_2\le CM_0(\|\phi\|_2+r\|\nabla\phi\|_2)
\]
for $\phi\in W^{1,2}_0(B)$, by \eqref{eq:scalar-form}. We test the two
equations with $w$ and $v-Y$, respectively. By coercivity, doubling and
$\|\mathbf F\|_2\le\|\mathbf F\|_{L^{n,1}}$,
\begin{equation}\label{eq:res-energy}
\begin{aligned}
\|w\|_{2,2B}+r\|\nabla w\|_{2,2B}+\|v-Y\|_2+r\|\nabla(v-Y)\|_2\\
\le C\big(M_0+r\|\mathbf F\|_{L^{n,1}}\big)=: K.
\end{aligned}
\end{equation}
At each center in $B$ choose $U=B_s$ with $s/r$ fixed and small.
For $\tau=\lambda'$ and zero scalar datum, \eqref{eq:res-local-sum}
and \eqref{eq:res-layers} bound $v_U$ on $U/2$ by $CK$.
Since $P(w-v_U)=0$ on $U$, \eqref{eq:kmean} for the two parts of
$w-v_U$ implies
\[
\sup_{U/2}|w-v_U|\le C\fint_U(|w|+|v_U|)\le CK
\]
by \eqref{eq:res-local-mean} and \eqref{eq:res-energy}. Thus $\|w\|_{\infty,B}\le CK$.

On $B$ set $X=v-Y-w$, so that $PX=R$.
Choose $M\ge\max(K,\|w\|_{\infty,B})$ with $M>0$.
Put $Z=\max\{M,|X|\}$ and $Z_L=\min\{Z,L\}$ for $L>M$.
For $j\ge2$ with $Z\in L^j(B)$ use
\[
 T=(X-M)_+-(-X-M)_+,\qquad
 \phi=T Z_L^{j-2},\qquad \psi=T Z_L^{j/2-1}.
\]
The functions $\phi,\psi$ and $Z_L^{j/2}-M^{j/2}$ are Lipschitz
functions of $X$ vanishing on $[-M,M]$. They belong to
$W^{1,2}_0(B)$ even if the sphere is not smooth. Indeed approximate
$X+w$ by compactly supported functions and subtract $w$ before
composing. The compositions are compactly supported since
$|w|\le M$, bounded in $W^{1,2}$ and convergent in $L^2$.

Write
\[
 I^2=\fint_B\mathbf1_{\{|X|>M\}}Z_L^{j-2}|\nabla X|^2,
 \qquad J^2=\fint_B Z^j .
\]
Then $\|\psi\|_2\le J$, $\|\nabla\psi\|_2\le(j/2)I$ and
$M\|Z_L^{j/2-1}\|_2\le J$. The estimate for $R$ gives
\[
 r^2\fint_B|R\phi|
 \le r^2\|R\psi\|_2\|Z_L^{j/2-1}\|_2\le C(J+jrI)J .
\]
Test $PX=R$ with $\phi$. On $|X|>M$ its derivative with respect to $X$ is at least $Z_L^{j-2}$. Since $X\phi\ge0$ and the drift
contributes at most $CrIJ$ after scaling, we have
$$\kappa_0r^2 I^2\le C(J+jrI)J.$$
It follows that $rI\le CjJ$. By \eqref{eq:sob} for $Z_L^{j/2}-M^{j/2}$ with $N_2=\max(n,3)$ and $\chi_2=N_2/(N_2-2)$,
\[
\|Z_L^{j/2}\|_{2\chi_2,B}\le C(jrI+J)\le Cj^2J.
\]
We let $L\to\infty$ and take $j_i=2\chi_2^i$. Thus
\[
\|Z\|_{j_{i+1},B}\le(Cj_i^4)^{1/j_i}\|Z\|_{j_i,B},\qquad
\|Z\|_{\infty,B}\le C\|Z\|_{2,B}\le CM.
\]
As $M$ decreases to $\max(K,\|w\|_{\infty,B})$, we conclude that $\|v\|_{\infty,B}\le CK$. For $\mathbf F=0$ we use the bounds for $G_\lambda$
proved above. For $Q=0$ we obtain \eqref{eq:divdata}.

We apply these estimates to the logarithmic gradient.

\begin{lemma}\label{lem:grad}
At an interior scale with $k_T^\Omega\le\epsilon(n,p)$, let $u$ be a locally bounded positive solution of \eqref{main} and set $V_u=f(\cdot,u)/u^d$. Then
\begin{align}
\sup_{B_{r/2}}|\nabla\log u|&\le C\big(r^{-1}+\|V_u\|_{\infty,B_r}^{1/p}\big),\label{eq:grad-bounded}\\
\sup_{B_{r/2}}|\nabla\log u|&\le C\big(r^{-1}+(r\|V_u\|_{L^{n,1}(B_r)})^{1/d}\big).\label{eq:grad-endpoint}
\end{align}
Both constants depend only on $n$ and $p$.
\end{lemma}

\begin{proof}[Proof of \eqref{eq:grad-bounded}]
Fix $x\in B_{r/2}$ and let
\[
R=\tfrac14\big(r^{-1}+\|V_u\|_{\infty,B_r}^{1/p}\big)^{-1}.
\]
We work on $B_R(x)$ with the metric $R^{-2}g$. The Kato bound is unchanged at time $T/R^2$, and the new potential $V=R^pV_u$ satisfies $0\le V\le1$
on $B_1$. We write $t=|\nabla\log u|$ in this metric. As in \cite[Theorem~2.6 and Lemma~4.5]{SWZ}, we use a higher power in the integral estimate to bound the initial norm.

On $\{t>0\}$ set
\[
e=\nabla\log u/t,\quad l=\log t,\quad b=Vt^{-d},\quad
\mathcal L=\operatorname{div}(\mathbf A_e\nabla\,\cdot\,).
\]
We extend $\mathbf A_e$ by the identity on $\{t=0\}$.
Since $\operatorname{div}(t^d e)=-dt^p-V$, we have
\[
m_0:=\operatorname{div}e=-d\partial_e l-dt-b,\qquad
\nabla_e e-m_0e=\mathbf A_e\nabla l+(dt+b)e.
\]
The tangential restriction of $\nabla e$ is symmetric, so
$\operatorname{tr}((\nabla e)^2)\ge m_0^2/h$. By \eqref{eq:flux} for $e$
and Young's inequality,
\begin{align*}
\mathcal Ll+\operatorname{div}(be)&\ge-\rho-(1-1/h)m_0^2-dt(\partial_e l+m_0)\\
&\ge\frac{d^2}{2h}t^2-\rho-C_1(|\nabla l|^2+b^2).
\end{align*}
Indeed the coefficient of $t^2$ in the first line is $d^2/h$.
Fix $a>2d$ large enough that $a\min(1,d)>2C_1+1$ and set
\[
H=1+t^a,\qquad \mathbf F=aVt^{a-d}e,\qquad \sigma=2/a.
\]
We put $\mathbf F=0$ at $t=0$. On the regular set we multiply
the test function by $at^a$ and use the identity
\[
\mathcal LH+\operatorname{div}\mathbf F
=at^a\big(\mathcal Ll+\operatorname{div}(be)+a|\nabla l|^2_{\mathbf A_e}
+ab\partial_e l\big).
\]
We bound the last term by Young's inequality. Since $t^ab^2\le t^{a-2d}\le H$,
we obtain
\[
\mathcal LH+\operatorname{div}\mathbf F\ge cH^{1+\sigma}
 -C_0(1+\rho)H,\qquad |\mathbf F|\le C_0H.
\]
The inequality holds weakly on $B_1$. Indeed $z=t^d=u^{-d}|\mathbf J|$ belongs
to $W^{1,2}_{\rm loc}$ by Lemma~\ref{lem:flux}, and $H=1+z^{a/d}$
is locally bounded. For a nonnegative test function supported in
$K\Subset B_1$ we insert the cutoff $\min\{1,(z/\epsilon-1)_+\}$.
On $\{\epsilon<z<2\epsilon\}$ the terms from its derivative are bounded
in absolute value after integration by
\[
C_K\epsilon^{a/d-2}\int_K(|\nabla z|^2+|\nabla z|).
\]
This tends to zero. The remaining integrals converge since the critical
set has measure zero. All product tests on the regular set are justified
by bounded Sobolev approximation.

The Kato bound must be independent of the exponent in the
iteration. For this reason we set
\[
\omega=1+2C_0G_\lambda\rho,\qquad Z=H/\omega
\]
on $B_1$, with $\lambda$ as in \eqref{eq:heat}.
The heat kernel representation and \eqref{eq:heat} imply $1\le\omega\le2$
for $k_T^\Omega$ sufficiently small. Thus
\[
-\mathcal L\omega=2C_0\rho-\lambda(\omega-1)\ge C_0\rho\omega-\lambda.
\]
By symmetry of $\mathbf A_e$,
\begin{align*}
\operatorname{div}(\omega^2\mathbf A_e\nabla Z+\omega\mathbf F)
&=\omega(\mathcal LH+\operatorname{div}\mathbf F)
-H\mathcal L\omega+\mathbf F\cdot\nabla\omega\\
&\ge cZ^{1+\sigma}-C(1+|\nabla\omega|)Z.
\end{align*}
We obtain the identity by testing with $\omega\phi$ and $H\phi$,
respectively, for $\phi\ge0$. By \eqref{eq:scalar-form} applied
to $G_\lambda\rho$ on $B_1$ and Cauchy--Schwarz, for
$\phi\in W^{1,2}_0(B_1)$ and $0<\epsilon\le1$ we have
\[
 \int|\nabla\omega|\phi^2
 \le\epsilon\int|\nabla\phi|^2+C\epsilon^{-1}\int\phi^2.
\]

We can now iterate. For $j\ge2$ we test the inequality for $Z$
with $\eta^2 Z^{j-1}$, where $0\le\eta\le1$ has compact support in
$B_1$. Put $X=Z^{j/2}$. By ellipticity and $|\omega\mathbf F|\le CZ$, we have
\begin{align*}
\frac cj\int\eta^2|\nabla X|^2+c\int\eta^2Z^{j+\sigma}
&\le C\int\eta X|\nabla X|(j^{-1}|\nabla\eta|+\eta)\\
&\quad+C\int(\eta|\nabla\eta|+\eta^2)X^2+C\int|\nabla\omega|(\eta X)^2.
\end{align*}
We use Young's inequality and the preceding estimate for $\phi=\eta X$
with $\epsilon=c'/j$, where $c'>0$ is small. After multiplication by $j$ we obtain
\[
\int|\nabla(\eta Z^{j/2})|^2+cj\int\eta^2Z^{j+\sigma}
\le Cj^2\int(|\nabla\eta|^2+\eta^2)Z^j.
\]
For $j=2$ take $\eta=\zeta^m$, $m=1+2/\sigma$, with $\zeta=1$ on $B_{3/4}$,
$0\le\zeta\le1$ and $|\nabla\zeta|\le8$. Since $(2m-2)/(2m)=2/(2+\sigma)$, we have
\[
I:=\fint_{B_1}\zeta^{2m}Z^{2+\sigma}
\le C\fint_{B_1}(\zeta^{2m}Z^{2+\sigma})^{2/(2+\sigma)}
\le CI^{2/(2+\sigma)}.
\]
Therefore $\|Z\|_{2+\sigma,B_{3/4}}\le C$. Put
\[
N_2=\max(n,3),\qquad \chi_2=\frac{N_2}{N_2-2},\qquad
j_i=(2+\sigma)\chi_2^i,\qquad r_i=\tfrac12+2^{-i-2}.
\]
With cutoffs between $B_{r_{i+1}}$ and $B_{r_i}$, we obtain from
\eqref{eq:sob} and the gradient term in the power estimate
\[
\|Z\|_{j_{i+1},B_{r_{i+1}}}\le(C4^i j_i^2)^{1/j_i}
\|Z\|_{j_i,B_{r_i}}.
\]
Since $\sum_i(1+i+\log j_i)/j_i<\infty$,
\[
\sup_{B_{1/2}}Z\le\|Z\|_{2+\sigma,B_{3/4}}
 \prod_{i=0}^\infty(C4^i j_i^2)^{1/j_i}\le C.
\]
We conclude from $t^a\le2Z$ that $|\nabla\log u|(x)\le C/R$ in the original metric.
\end{proof}

\begin{proof}[Proof of \eqref{eq:grad-endpoint}]
Fix $x\in B_{r/2}$ and set
\[
R=c\big(r^{-1}+(r\|V_u\|_{L^{n,1}(B_r)})^{1/d}\big)^{-1}
\]
with $c=c(n,p)$ small. We rescale $B_R(x)$ to $B_1$ and divide $u$ by its infimum there. By \eqref{eq:vol} the rescaled potential $V=R^pV_u$
satisfies 
$$\|V\|_{L^{n,1}(B_1)}\le CR^{p-1}r\|V_u\|_{L^{n,1}(B_r)}\le C.$$
The weak Harnack inequality \eqref{wh} with radius $1/2$ implies
\[
\|u\|_{d,B_1}\le C\inf_{B_{3/2}}u\le C.
\]
Now $\|V\|_{n,B_1}\le C$. We apply \eqref{eq:kmean} with $q=d$, $\max(n,p)<N<np$ and $\nu=n$ to obtain $1\le u\le C$ on $B_{3/4}$. Let $s=|\nabla u|$ and $g_0=Vu^d$. Then
\begin{equation}\label{eq:grad-start}
\|g_0\|_{L^{n,1}(B_{3/4})}+\fint_{B_{1/2}}s^p\le C.
\end{equation}
For the integral we use the test $\eta^p u^{-d}$ from \eqref{eq:picone}, absorbing only half the gradient term.

On $\{s>1\}$ put $l=\log s$, $e=\nabla u/s$ and $b=g_0s^{-d}$. Write $\mathcal L=\operatorname{div}(\mathbf A_e\nabla\,\cdot\,)$ with the matrix extended by $I$ elsewhere. Let $\mathrm{II}^\circ$ be the trace-free second fundamental form of a regular level set. Since $\operatorname{div}e=-d\partial_e l-b$ and $\nabla_e e=\nabla l-e\partial_e l$, \eqref{eq:flux} for $e$ gives
        \begin{equation}\label{eq:grad-log}
            \mathcal L l+\operatorname{div}(b e)
            =\operatorname{Ric}(e,e)+|\mathrm{II}^{\circ}|^2
            -(1-1/h)(d\partial_e l+b)^2 .
        \end{equation}
Fix $D=B_\delta(y)\subset B_{1/2}$, $a=2p$ and $S=\max(1,\sup_D s^a)$. On $D\cap\{s>1\}$ we have $\mathcal L H\ge-Q-\operatorname{div}\mathbf F$ with
        \[
        (H,Q,\mathbf F)=
        \begin{cases}
            (s^a,a S\rho+C S^{1-2d/a} g_0^2,a s^a b e),&n>2,\\
            (l,\rho,b e),&n=2.
        \end{cases}
        \]
In the plane the square in \eqref{eq:grad-log} vanishes. For $n>2$ we multiply by $as^a$ and use
        \[
        a|\nabla l|_{\mathbf A_e}^2+a b\partial_e l
        -(1-1/h)(d\partial_e l+b)^2\ge-C b^2
        \]
since $ad>d^2$. These operations are valid by Lemma~\ref{lem:flux}.

Extend $\mathbf F$ by zero on $\{s\le1\}$ and set $Z=G_\lambda(Q+\operatorname{div}\mathbf F)$ on $D$, with $\lambda\delta^2$ fixed as in \eqref{eq:heat}. Since $\delta\|g_0\|_{L^{n,1}(D)}\le C$ by \eqref{eq:grad-start} and \eqref{eq:vol}, we obtain from \eqref{eq:heat},
\eqref{eq:scalar-lorentz} and \eqref{eq:divdata}
\begin{equation}\label{eq:grad-correct}
A:=\|Z\|_{\infty,D}\le
\begin{cases}
C(k_T^\Omega S+S^{1-d/a}),& n>2,\\
C,& n=2.
\end{cases}
\end{equation}
On $\{s>1\}$ put $w=(H-H(1)-Z-A-\epsilon)_+$ for $0<\epsilon<1$, and set $w=0$ elsewhere. Since $|Z|\le A$, the truncation vanishes in a neighborhood of $\{s\le1\}$. On $\{s>1\}$ we have $\mathcal L(H-Z)\ge-\lambda Z$. For $\xi_\tau=\min\{1,w/\tau\}$ and $0\le\phi\in C^\infty_c(D)$ the test $\phi\xi_\tau$ yields
\[
-\int_{D\cap\{s>1\}}\xi_\tau
 \langle\mathbf A_e\nabla(H-Z),\nabla\phi\rangle
\ge-\lambda A\int_D\phi\xi_\tau+
 \frac1\tau\int_{\{0<w<\tau\}}\phi|\nabla w|_{\mathbf A_e}^2.
\]
As $\tau\downarrow0$, we obtain $\mathcal Lw\ge-\lambda A$ on $D$. Set
\[
W=\begin{cases}
1+w+A,&n>2,\\
e^{aw},&n=2.
\end{cases}
\]
By \eqref{eq:grad-correct} and convexity of the exponential,
        \[
        \mathcal L W\ge-C\delta^{-2}W,\qquad
        W\le 1+s^a+A,\qquad s^a\le C(W+A).
        \]
Here $a=2p$, so the moment $q=1/2$ in \eqref{eq:kmean}
uses exactly the integral in \eqref{eq:grad-start}. With $m=2$,
$N=\max\{n,3\}$ and bounded rescaled potential we obtain
\[
 \sup_{D/2}s^a
 \le C\left(1+A+\left(\fint_D s^p\right)^2\right)
 \le C(1+A+\delta^{-2n}).
\]
In the last step we used \eqref{eq:vol} to compare $D$ with
$B_{1/2}$. By \eqref{eq:grad-correct}, for fixed $\theta>0$
and sufficiently small $k_T^\Omega$ this is at most
$\theta S+C_\theta\delta^{-2n}$.
Choose $\theta<2^{-2n}$ and put
\[
r_i=\tfrac12-2^{-i-2},\qquad S_i=\max(1,\sup_{B_{r_i}}s^a).
\]
For $y\in B_{r_i}$ we take $D=B_{r_{i+1}-r_i}(y)$. Thus
\[
S_i\le\theta S_{i+1}+C_\theta 2^{2ni},\qquad
S_0\le\theta^k S_k+C_\theta\sum_{i=0}^{k-1}(2^{2n}\theta)^i.
\]
By Lemma~\ref{lem:flux}, $\sup_{B_{1/2}}s$ is finite. We let
$k\to\infty$ and use $u\ge1$ to conclude that
$|\nabla\log u|(x)\le C/R$ in the original metric.

For bounded $V_u$ the same argument works on a ball of radius
$c(r^{-1}+\|V_u\|_{\infty,B_r}^{1/p})^{-1}$, since the rescaled
$L^{n,1}$ norm is then bounded. This also proves \eqref{eq:grad-bounded}.
    \end{proof}

    \subsection{Proof of Theorem~\ref{local} and examples}

    \begin{proof}[Proof of the local estimate in Theorem~\ref{local}]
        We prove the local estimate also for perturbed equations.
        Suppose $\bar f(x,s)>0$ is continuous and satisfies \eqref{eq:logspace}
        and \eqref{eq:increment} in place of $f$. For a locally bounded
        solution of \eqref{main} put
        \[
        E=(f(x,u)-\bar f(x,u))/u^d .
        \]
We work at $o$ in the metric $r^{-2}g$. The ball $B_r(o)$ becomes
$B_1(o)$, the two sources and $E$ are multiplied by $r^p$, and
$L$ by $r$. We take $r$ small enough for all the dilated balls
used below to be at interior scales. In these units suppose
        \begin{equation}\label{eq:normal-budget}
            L\le L_0(n,p,\Lambda),\qquad \|E\|_{L^{n,1}(B_3)}\le1 .
        \end{equation}
We claim $|\nabla\log u|(o)\le C(n,p,\Lambda,\Lambda_0)$.
For $E=0$ we also obtain $f(o,u(o))/u(o)^d\le C$.
For signed $E$ we will only estimate $f(x,u)/u^d$ in $L^{n,1}$
on a smaller ball. This suffices for \eqref{eq:stability-data}.

To prove this assertion normalize $\inf_{B_1}u=1$, replacing the sources by $m^{-d}f(x,ms)$ and $m^{-d}\bar f(x,ms)$ when dividing heights by $m$. By doubling and \eqref{wh}, $1\le\|u\|_{d,B_1}\le C\inf_{B_3}u$, so $u\ge c>0$ on $B_3$. The same inequality and \eqref{eq:picone} give
        \[
        \fint_{B_1}\big(u^d+\bar f(x,u)/u^d\big)\le C
        \]
by \eqref{eq:normal-budget}. With $f_*(s)=e^{-3L}\bar f(o,s)$ we have $f_*\le\bar f\le e^{6L}f_*$ on $B_3$. Thus $f_*(s_0)\le C$ at some $1\le s_0\le C$. For $c\le v\le s\le s_0$, \eqref{eq:increment} gives
        \[
        s f_*(s)\le \Lambda\int_v^s f_* +\Lambda_0 v f_*(v)
        \le \Lambda_0 v f_*(v)(s/v)^\Lambda
        \]
by integrating the logarithmic derivative bound $\Lambda/s$ for the middle expression. Set 
$$f_-(v)=\max_{v\le s\le s_0}f_*(s)$$ 
for $c\le v\le s_0$ and $f_-(v)=0$ for $v>s_0$. Then $f_-(v)\le C f_*(v)$, so, we have 
$$f(x,u)\ge c_1 f_-(u)-C|E|\quad \mbox{on}\,\, B_3.$$ 
Here the error need only be estimated where $u\le s_0$. Apply Lemma~\ref{lem:cut} to $c_1 f_-$ with $M_0=s_0$. On $B_1$ it gives
\begin{equation}\label{eq:lowcrop}
\|(f_-(u)-C)_+\|_{L^{n,1}(B_1)}\le C\|E\|_{L^{n,1}(B_3)}.
\end{equation}

Now put
        \[
        F(s)=\frac{\Lambda_0 s_0f_*(s_0)}{\Lambda}+\int_{s_0}^{\max(s,s_0)}f_*(t)\,\mathrm dt.
        \]
By \eqref{eq:increment}, $sF'\le\Lambda F$. Choose $L_0$ so that $\Lambda_1=e^{6L_0}\Lambda<p^*$. We have \eqref{eq:bracket} on $B_1$
with $\Lambda_1$ and
\[
P=C_1+|E|+e^{6L}(f_-(u)-C)_+,\qquad F(1)+\|P\|_{L^{n,1}(B_1)}\le C.
\]
Indeed above $s_0$ we use $F'=f_*$, and below $s_0$ we use $u\ge1$
and \eqref{eq:lowcrop}, with $C_1$ sufficiently large.
Choose $D$ to bound both quantities in the preceding display.
After the normalization following \eqref{eq:bracket},
$F(1)$ increases by one and the norm of $P$ by at most $p$.
Lemma~\ref{lem:level} thus gives, in the original notation,
\[
\sup_{B_{1/8}}\big(u+F(u)\big)\le C,\qquad
\frac{f(x,u)}{u^d}\le\Lambda_1\frac{F(u)}{u^p}+P\le C+P.
\]
When $E=0$, \eqref{eq:lowcrop} gives $f_-(u)\le C$ almost
everywhere on $B_1$. By continuity of $f(x,u)$ and $u$,
and by \eqref{eq:grad-bounded},
\[
\sup_{B_{1/8}}f(x,u)/u^d\le C,\qquad
\sup_{B_{1/16}}|\nabla\log u|\le C.
\]
For a signed error, doubling bounds the $L^{n,1}(B_{1/8})$ norm of $C+P$,
so \eqref{eq:grad-endpoint} yields the same gradient bound.

Under the unperturbed hypotheses the logarithmic derivative estimate
starting at one gives $f(x,s)\le\Lambda_0 f(x,1)s^{\Lambda-1}$ for $s\ge1$.
Hence Lemma~\ref{lem:flux} ensures local boundedness. At each point of
$B_R$ we take $r=c_0\min(R,\sqrt T,L^{-1})$, with $c_0$ sufficiently
small and $1/0=\infty$. In the original metric we have
\[
|\nabla\log u|+\big(f(x,u)/u^d\big)^{1/p}\le Cr^{-1}
\le C(R^{-1}+T^{-1/2}+L),
\]
as required.
\end{proof}

    On the whole manifold the lower bound in \eqref{eq:common}
    allows us to estimate the primitive by comparing medians on
    overlapping balls.

    \begin{lemma}\label{lem:overlap}
        Let $u$ be a positive entire weak solution of
        \eqref{main} with $f(x,u)\ge f_0(u)$ for a positive continuous
        function $f_0$ on $(0,\infty)$. Suppose doubling and
        \eqref{eq:pi} for $q=1$ hold uniformly up to scale $8r$,
        and \eqref{wh} holds at radius $r$ for positive
        $p$-supersolutions on $B_{6r}$ at every center.
        Then $\inf_M u=0$, $f_0$ is integrable at zero and for any
        median $s(o)$ of $u$ on $B_r(o)$ we have
        \begin{equation}\label{eq:overlap}
            F_0(\inf_{B_r(o)}u)\le F_0(s(o))\le C\left(\frac{\inf_{B_r(o)}u}{r}\right)^p.
        \end{equation}
        Here $C$ depends only on $p$ and the three ball estimates.
    \end{lemma}

\begin{proof}
We first estimate the integral of $f_0$ between two heights. Let $B=B_{2r}(y)$ and $u\ge m$ on $4B$. Suppose that for $0<a<b$ each of $\{u\le a\}$ and $\{u\ge b\}$ occupies at least a fraction $\omega>0$ of $B$. We claim
\begin{equation}\label{eq:median-strip}
 I=\int_a^b f_0\le C_\omega r^{-p}(b-m)^p .
\end{equation}
Put $H(s)=I^{-1}\int_s^b f_0$ for $a<s<b$ and extend by one below and zero above. Test with
        $$\eta^p[(b-u)_++(b-m)H(u)],$$ 
where $0\le\eta\le1$ is one on $2B$, supported in $4B$ and $|\nabla\eta|\le C/r$. We get
\[
\fint_{2B} f_0(u)\left[H(u)+ I^{-1}\mathbf1_{\{a<u<b\}}|\nabla u|^p\right]\le Cr^{-p}(b-m)^d .
\]
Indeed the bracket in the test is at most $2(b-m)$ and vanishes for $u\ge b$. Absorb the cutoff term by half of $\int_{\{u<b\}}\eta^p|\nabla u|^p$ using Young's inequality, then divide by $b-m$. The chain rule and Young's inequality bound $I^\alpha|\nabla(H(u)^2)|$ by twice the integrand, since $H^{p/d}\le H$. The mean oscillation of $H(u)^2$ on $B$ is at least $\omega$. Thus \eqref{eq:pi} yields 
$$I^\alpha\le C_\omega r^{1-p}(b-m)^d,$$ as claimed.

Choose a median $s(x)$ on each $B_r(x)$, so that $\{u\le s(x)\}$ and $\{u\ge s(x)\}$ each occupy at least half the ball. Put
\[
 m_j=\inf_{B_{(j+1)r}(o)}u,\qquad s_j=\inf_{x\in\overline B_{jr}(o)}s(x)\quad(j=0,1,\ldots),
\]
where $\overline B_0(o)=\{o\}$ and $m_j$ is an essential infimum. Every point $x\in\overline B_{(j+1)r}(o)$ lies within $r$ of some $y\in\overline B_{jr}(o)$ by a minimizing segment. Take Lebesgue points $x\in B_{(j+1)r}(o)$ with $u(x)\to m_j$. Apply \eqref{wh} to $u-m_{j+7}+\delta$ on the corresponding balls $B_{6r}(y)$. At least half of each $B_r(y)$ has $u\ge s(y)\ge s_j$, and $\inf_{B_{3r}(y)}u\le u(x)$. By doubling and passage to the limit,
        \[
        m_j\le s_j\le m_{j+7}+C(m_j-m_{j+7}).
        \]
Thus both sequences decrease to $m_\infty=\inf_Mu$.

If $s_{j+1}<s_j$, take $x\in\overline B_{(j+1)r}(o)$ with $s(x)<s_j$ arbitrarily close to $s_{j+1}$, and choose $y$ for $x$ as above. Both $B_r(x),B_r(y)$ occupy fixed fractions of $B=B_{2r}(y)$ by doubling, $s(y)\ge s_j$ and $u\ge m_{j+7}$ on $4B$. By \eqref{eq:median-strip} at $s(x),s_j$ and passage to the limit, 
$$\int_{s_{j+1}}^{s_j} f_0\le Cr^{-p}(m_j-m_{j+7})^p,$$ 
also for equal endpoints. Summing from any $j$, we obtain
        \[
        \int_{m_\infty}^{s_j} f_0\le Cr^{-p}
        \left(\sum_{i\ge j}(m_i-m_{i+7})\right)^p
        \le Cr^{-p}[7(m_j-m_\infty)]^p.
        \]
If $m_\infty>0$, then $s_j\ge m_j>m_\infty$. Indeed if $m_j=m_\infty$, take an accumulation point of the Lebesgue points just used. Apply \eqref{wh} there to $u-m_\infty+\delta$ and let $\delta\downarrow0$. Then $u$ is constant on a ball, contradicting $f>0$. Division by $s_j-m_\infty$ contradicts $f_0(m_\infty)>0$ in the limit. Take $j=0$ to conclude.
\end{proof}

\begin{proof}[Proof of the entire estimate in Theorem~\ref{local}]

For $s\ge1$ we have $F_0(s)\le F_0(1)s^\Lambda$ by \eqref{eq:common}.
Hence $u$ is locally bounded by Lemma~\ref{lem:flux}. Fix $o\in M$
and let $r=c_0\sqrt T$ for $T<\infty$, with $c_0$ sufficiently small.
For $m=\inf_{B_r(o)}u$ put
\[
\widehat g=r^{-2}g,\quad v=u/m,\quad
\widehat F(s)=r^pm^{-p}F_0(ms),\quad
\widehat f(x,s)=r^pm^{-d}f(x,ms).
\]
By \eqref{eq:overlap}, $\widehat F(1)\le C$. On the rescaled unit ball $\inf v=1$ and \eqref{eq:bracket} holds with $P=0$. To apply Lemma~\ref{lem:level} we take $F(s)=\widehat F(s)+s^p$, $P=p$ and $\max\{\Lambda,p\}$ in place of $\Lambda$. Since $F(1)\le C+1$, we can take
$D=\max\{C,p\}$. Returning to $\widehat F$ gives
\[
\sup_{B_{1/8}}\big(v+\widehat F(v)\big)\le C,\qquad
\frac{\widehat f(x,v)}{v^d}\le\Lambda\frac{\widehat F(v)}{v^p}\le C.
\]
By the iteration for bounded potentials in Lemma~\ref{lem:grad}, $|\nabla_{\widehat g}\log v|(o)\le C$. Therefore
\[
r|\nabla_g\log u|(o)+r\left(\frac{F_0(u(o))}{u(o)^p}\right)^{1/p}
=|\nabla_{\widehat g}\log v|(o)+
\left(\frac{\widehat F(v(o))}{v(o)^p}\right)^{1/p}\le C.
\]
This proves \eqref{entireest} for finite $T$. If $k_\infty\le\epsilon$, we let $T\to\infty$ and obtain a contradiction to $F_0(u(o))>0$.
\end{proof}

Let $1<p<n$. At the critical exponent we take the Sobolev extremal of Talenti \cite[(3)]{Talenti} in the normalization
\[
 U(r)=\left(1+\frac{d\,r^{p/d}}{(n-p)n^{1/d}}\right)^{-(n-p)/p}.
\]
Indeed $(-U')^d=(r/n)U^{n d/(n-p)}$, so that $-\Delta_p U=U^{p^*-1}$ on $\mathbb R^n$. More generally the radial solution of $-\Delta_p U=U^q$ with
$U(0)=1$ and $U'(0)=0$ stays positive for every $q\ge p^*-1$. Use the integral equation \eqref{eq:polemap} with weight $r^h$. While $U>0$, its derivative is bounded since the energy $E=\alpha|U'|^p+U^{q+1}/(q+1)$ decreases. Direct differentiation gives
    \[
    \frac{\mathrm d}{\mathrm dr}
    \left[r^n E-\frac{n-p}{p}r^{n-1}U(-U')^d\right]
    =r^{n-1}U^{q+1}\left(\frac n{q+1}-\frac{n-p}{p}\right)\le0 .
    \]
The expression in brackets vanishes at zero. At a finite first zero of $U$ it would be positive, since $r^h(-U')^d$ is strictly increasing while $U>0$. Hence $U$ is entire and \eqref{localest} fails as $R\to\infty$.

Still with $1<p<n$, take $nd/(n-p)<q<p^*-1$. Put $a=d/(q-d)$ and $z=|x|^{p/d}$. On $\mathbb R^n$ the function $u=(1+z)^{-a}$ satisfies
    \[
    -\Delta_p u=b(x)u^q,\qquad
    b(x)=(ap/d)^d\,\frac{n+(n-p-pa)z}{1+z}.
    \]
Indeed $|\nabla u|^{p-2}\nabla u=-(ap/d)^d(1+z)^{-d(a+1)}x$ also at the origin. Since $0<a<(n-p)/p$, the coefficient is bounded above and away from zero. At each point $s f(x,s)/F(x,s)=q+1<p^*$. Thus \eqref{eq:simple} alone does not imply the Liouville conclusion. For $u_\lambda(x)=\lambda^{p/(q-d)}u(\lambda x)$ the coefficient is $b(\lambda x)$. Both $\|\nabla\log b(\lambda\,\cdot)\|_\infty$ and
$\|\nabla\log u_\lambda\|_\infty$ grow linearly in $\lambda$. This proves the necessity of the order of $L$ in \eqref{localest}.

For every $p>1$, the integral condition \eqref{upper} on an autonomous reaction suffices for the entire estimate but need not give a local gradient bound.

\begin{example}\label{ex:localfail}
For every $n,p$ and $0<\Lambda<p^*$ a single smooth positive $f_0$ satisfying \eqref{upper} admits positive solutions on the Euclidean ball $B_2$ with unbounded $\sup_{B_1}|\nabla\log u|$.
\end{example}
    
\begin{proof}
Put $P=p/d$. For $j\ge2$ prescribe $U_j(0)=2$ and
        \[
        -U_j'(r)=M_j\left(\frac{jr}{(1+(jr)^P)^{n/P}}\right)^{1/d},
        \qquad U_j(2)=3/2 .
        \]
The factor multiplying $M_j$ tends to zero for $r>0$ and is bounded by one, so $M_j\to\infty$. At $r=1/j$, $-U_j'$ is a fixed positive multiple of $M_j$. We have $U_j'(0)=0$ and, weakly on $B_2$,
        \[
        -\Delta_p U_j=nj M_j^d(1+(jr)^P)^{-1-n/P}=g_j(U_j).
        \]
Here $g_j$ is smooth and positive on a neighborhood of $[3/2,2]$ since $U_j$ as a function of $(jr)^P$ has smooth nonzero derivative.

        Choose $0<\delta<\min(p,1)$ so small that $3\delta\le\Lambda$.
        Start with $f_0(s)=s^{\delta-1}$. For each $j$ choose $m_j>0$
        successively so small that $m_{j+1}<m_j/4$ and
        $m_j^d g_j(s/m_j)<s^{\delta-1}$ on $[3m_j/2,2m_j]$.
        Substitute this smaller function there, using a smooth cutoff
        equal to one on this interval and supported in a neighborhood
        inside $(5m_j/4,9m_j/4)$ where it is defined, positive and smaller.
        Then $u_j=m_j U_j$ are solutions with the desired slopes.
        By the choice of these intervals at most one of $s,s/2$
        belongs to their union. Hence
        $F_0(s)\ge s^\delta/(\delta(1+2^\delta))$, by integrating
        $f_0(t)+2^{\delta-1}f_0(t/2)\ge t^{\delta-1}$ from zero to $s$.
        This gives \eqref{upper}.
\end{proof}

    \subsection{Strict comparison and propagation of equality}
    \label{sec:strict-power}
    \label{sec:level-identity}

We compare $|\nabla\log u|^p$ with a function of $\log u$.
We keep the derivative of the error in divergence form and
differentiate only the combination of the reference reaction
and the prescribed slope that occurs in the model equation.

    For a continuous reference source $f_0\ge0$, write $V(s)=f_0(s)/s^d$.
    For a locally bounded solution of \eqref{main} put
    \[
    v=\log u,\quad t=|\nabla v|,\quad Y=t^p,\quad
    E_0=\frac{f(x,u)-f_0(u)}{u^d}.
    \]
    On $\{t>0\}$, we have $v\in W^{2,2}_{\rm loc}$ by the proof of
    Lemma~\ref{lem:flux}. Again take $e=\nabla v/t$.
    Let $\mathrm{II}$ be the restriction of $\nabla e$ to the tangent
    space of a level set (a symmetric map), $m_0=\operatorname{div}e$ its trace, and
    $\mathrm{II}^{\circ}$ its trace-free part.

    \begin{lemma}\label{lem:diff}
        For $\psi\in C^1$ assume that $a=\alpha\psi'+d\psi+V(e^v)$ is $C^1$
        on the interval of log heights in use. Set
        \[
        P=Y-\psi(v),\quad S=dP+a(v),\quad
        \mathcal R=S\alpha\psi'(v)+S^2/h-a'(v)Y,\quad
        X=\frac{\mathbf A_e\nabla P}{pY}+\frac{E_0}{t^d}e.
        \]
        On $\{t>0\}$ in that interval we have in distributions
        \begin{align}
            \operatorname{div}X+
            t^{-d}\left(d-\frac{2\alpha S}{hY}\right)\partial_e P
            &=\operatorname{Ric}(e,e)+|\mathrm{II}^{\circ}|^2
            -\left(1-\frac1h\right)\langle X,e\rangle^2 \notag\\
            &\quad +t^{-2d}\big(\mathcal R+(2/h-1)SE_0\big).
            \label{eq:normal}
        \end{align}
        For $n=2$ we have $\mathrm{II}^\circ=0$ and $1-1/h=0$.
    \end{lemma}
    \begin{proof}
        Put $Z=\partial_e(t^d)-\alpha\psi'=\alpha\partial_e P/t$.
        Since $\operatorname{div}(t^de)=-dY-V(u)-E_0$,
        \[
        t^d m_0=-S-E_0-Z,\qquad
        X=\nabla_e e-m_0e-(S/t^d)e .
        \]
        The tangential equality follows from $\nabla_e e=\nabla^\perp\log t$,
        where $\perp$ denotes projection orthogonal to $e$.
        Apply the vector field identity \eqref{eq:flux} to $e$.
        The range of $\nabla e$ is perpendicular to $e$, so that
        $\operatorname{tr}((\nabla e)^2)=|\mathrm{II}|^2$. Thus
        \[
        \operatorname{div}(\nabla_e e-m_0e)
        =\operatorname{Ric}(e,e)+|\mathrm{II}^{\circ}|^2-(1-1/h)m_0^2 .
        \]
        Subtract $S m_0/t^d$ and
        \[
        \partial_e(S/t^d)=t^{-d}(d\partial_eP+a't)
        -t^{-2d}S(\alpha\psi'+Z).
        \]
        The terms quadratic in $S,E_0$ and $Z$, after multiplication by $t^{2d}$,
        are
        \[
        -(1-1/h)(S+E_0+Z)^2+S(S+E_0+2Z)
        =S^2/h+(2/h-1)SE_0+2SZ/h-(1-1/h)(E_0+Z)^2.
        \]
        This gives \eqref{eq:normal}. All products use only first weak derivatives
        of $e,t,S$ on relatively compact subsets of the regular set.
    \end{proof}

To use the sign of the spatial term we separate a locally Lipschitz
part $D$ of the error $E_0$. Identity \eqref{eq:normal} remains
valid if we replace $E_0,S,\mathcal R$ by
    \begin{equation}\label{eq:spliterror}
        E_0-D,\qquad S+D,\qquad
        \mathcal R+(\alpha\psi'+2S/h)D+D^2/h-t^d\partial_eD ,
    \end{equation}
    respectively, with the same replacement in $X$. Indeed
    $t^d m_0$ is unchanged, and the last term comes from
    differentiating $S+D$.

The same weak inequality will exclude contact for a strict
comparison and propagate equality when the positive lower
bound vanishes. We take $B$, $\mathcal L$ and $G_\lambda$
as in Section~\ref{sec:res-nm}.

    \begin{lemma}\label{lem:kvanish}
        Suppose $0\le w\le M_0$ belongs to $C(B)\cap W^{1,2}_{\rm loc}(B)$
        and satisfies
        \[
        \mathcal L w+\operatorname{div}\mathbf F+\mathbf b\cdot\nabla w
        \ge L-Q-\gamma|\nabla w|^2
        \quad\text{on }\{w>0\},\qquad L>0,\quad Q,\gamma\ge0.
        \]
        Take $\mathbf F,Q$ bounded, $r\|\mathbf b\|_\infty\le C_0$,
        $2M_0\gamma\le \kappa_0$ and $\gamma=0$ when $n=2$.
        For $1/2\le\theta<1$,
        \[
        Lr^2\ge C_\theta M_0\quad\Longrightarrow\quad
        \sup_{\theta B}w\le C_\theta
        \big(\|G_\lambda Q\|_\infty+r\|\mathbf F\|_{L^{n,1}}\big).
        \]
        The constants depend on $n,\theta,C_0$ and the ball and
        ellipticity bounds.
    \end{lemma}

For this lemma and the next we first remove the two error terms.
For bounded $Q\ge0,\mathbf F$ and $r\|\mathbf b\|_\infty\le C_0$
put $D=G(Q+\operatorname{div}\mathbf F)$ as in Section~\ref{sec:res-nm}.
For $0<\sigma<1$ we have
    \begin{equation}\label{eq:solve-drift}
        \begin{gathered}
            (\lambda'-\mathcal L-\mathbf b\cdot\nabla)D= Q+\operatorname{div}\mathbf F
            \quad\text{on }B,\\
            \|D\|_{\infty,\sigma B}+r\|\nabla D\|_{2,\sigma B}\le C_\sigma
            \big(\|G_\lambda Q\|_\infty+r\|\mathbf F\|_{L^{n,1}}\big).
        \end{gathered}
    \end{equation}
Indeed the iteration after \eqref{eq:res-energy} bounds $D$,
and \eqref{eq:scalar-energy} and \eqref{eq:res-energy} bound the
gradients of $G_\lambda Q$ and $D-G_\lambda Q$.

Write $\mathcal L_{\mathbf b}=\mathcal L+\mathbf b\cdot\nabla$.
Let $a\ge0$ be continuous and locally in $W^{1,2}$ on
$\{a<M\}$, $M>0$. Suppose there that
    \[
    \mathcal L_{\mathbf b}a\le C_1 r^{-2}a+Q+\operatorname{div}\mathbf F
    +\gamma|\nabla a|^2-R .
    \]
    Take $C_1,\gamma\ge0$, $M\gamma$ bounded and $\gamma=0$ for
    $n=2$. Regard $R\ge0$, locally in $W^{-1,2}$ on this set, as
    a measure. Set $K=2\gamma/\kappa_0$, $T(a)=(1-e^{-Ka})/K$,
    with $T(a)=a$ for $K=0$. On $0\le a<M$ we have $c\le T'\le1$
    and
    \[
    \mathcal L_{\mathbf b}T(a)\le C_1 r^{-2}T(a)
    +Q+CK|\mathbf F|^2+\operatorname{div}(T'\mathbf F)-cR .
    \]
Indeed test with $T'(a)$ times a nonnegative test. Then
    $aT'\le T(a)$ and $-KT'\mathbf A\nabla a\cdot\nabla a$
    absorbs $\gamma T'|\nabla a|^2$ and $KT'\mathbf F\cdot\nabla a$.
    These bounded Sobolev tests follow by local approximation, using
    dominated convergence for the squares and duality for $R$.

Apply \eqref{eq:solve-drift} to $Q+CK|\mathbf F|^2$ and $T'\mathbf F$, extending the latter by zero off the strip. Set 
$$F_*=r\|\mathbf F\|_{L^{n,1}}\qquad \mbox{and}\qquad D_*=\|G_\lambda Q\|_\infty+F_*.$$ 
By \eqref{eq:scalar-lorentz}, it follows that
    \[
    A:=\|D\|_{\infty,\sigma B}+r\|\nabla D\|_{2,\sigma B}\le C_\sigma(D_*+K F_*^2).
    \]
On $\sigma B$ put, for $\epsilon>0$,
    \[
    Z=T(a)+D+(2+\lambda'r^2)A+\epsilon,\qquad z=\min\{T(M),Z\}.
    \]
On $\{a<M\}$,
\[
 \mathcal L_{\mathbf b}Z\le C_1 r^{-2} T(a)+\lambda'D-cR.
\]
To truncate from above, multiply a nonnegative test by $\min\{1,(T(M)-z)/b\}$ and let $b\downarrow0$. Since $D\ge-A$ almost everywhere and $\epsilon>0$, this multiplier vanishes near $\{a\ge M\}$ on each compact subset.
On $\{0<T(M)-z<b\}$, differentiating the multiplier in $-\int\langle\mathbf A\nabla Z,\nabla(\cdot)\rangle$ gives
$b^{-1}|\nabla z|_{\mathbf A}^2$ times the test on the left. We may discard this nonnegative term.

\begin{proof}[Proof of Lemma~\ref{lem:kvanish}]
We may assume $0<M_0$ and $D_*\le M_0$. Take $M=M_0$, $a=M_0-w$, $C_1=0$, $R=L$ and $\sigma=(1+\theta)/2$. Since $KM_0\le1$, $A\le C_\sigma D_*$. For $Lr^2\ge C_\theta M_0$ with $C_\theta$ large we have $\lambda'A\le cL/2$. Thus $W=T(M_0)-z$ satisfies
\[
0\le W\le M_0,\qquad\mathcal L_{\mathbf b}W\ge(cL/2)\mathbf1_{\{W>0\}} .
\]
Apply Lemma~\ref{lem:decay} on $\sigma B$ with inner ratio $\theta/\sigma$ and zero error. Then $W=0$ on $\theta B$. Let $\epsilon\downarrow0$ and use $T'\ge c$ to conclude by continuity of $w$.
\end{proof}

If the source has no positive lower bound, we estimate its
mass near a point where the deficit $w$ is small.

\begin{lemma}\label{lem:prop}
Let $B=B_r(o)$ be as in Lemma~\ref{lem:kvanish}, with fixed radius and the same bounds on the coefficients. Let $\ell>0$ and $w\ge0$ be continuous in $B$, with $w\in W^{1,2}_{\rm loc}$ on $\{w<3\ell\}$. Suppose there
\begin{equation}\label{eq:prop-sup}
\mathcal L w+\mathbf b\cdot\nabla w\le Cw+Q+\operatorname{div}\mathbf F-R ,
\end{equation}
where $Q\ge0,\mathbf F$ are bounded on $B$ and $R\ge0$ belongs locally to $W^{-1,2}$ on that set. Put $U=(\ell-w)_+$ and $\delta=w(o)+\|G_\lambda Q\|_\infty+\|\mathbf F\|_{L^{n,1}}$. For $\delta$ sufficiently small, on a smaller concentric ball $B'$ of fixed radius we have
\begin{equation}\label{eq:prop-est}
\fint_{B'}\big(\ell-U+|\nabla U|+|\nabla U|^2\big)+|B|^{-1}\langle R,\zeta^2 U\rangle\le C'\delta
\end{equation}
for Lipschitz cutoffs $\zeta$ supported in $B'$. The bounds depend only on $r,\ell,C$, the ball and coefficient bounds and the Lipschitz norm of $\zeta$.
\end{lemma}

\begin{proof}
The argument also allows an extra term $\gamma|\nabla w|^2$ on the right of \eqref{eq:prop-sup} with fixed $\gamma\ge0$, zero for $n=2$. Constants may then depend on $\gamma$. Use the preceding correction with $a=w$, $M=3\ell$, $C_1=Cr^2$ and $\sigma=3/4$. For $\delta,\epsilon$ small we have $A\le C'\delta$ and the cap is inactive with a uniform margin on $\{w\le\ell\}$. Since $\lambda'D\le r^{-2}Z$,
        \[
        \mathcal L_{\mathbf b}z\le(C_1+1)r^{-2}z
        -c\,R|_{\{w<\ell\}} .
        \]
Indeed for small $b$ the truncation multiplier equals one as a Sobolev function on $\{w<\ell\}$. By positivity we may retain $R$ there, first on compact subsets and then by exhaustion.

Take $B'=B_{r/16}(o)$. Since $T(w)\le w$ and $|D|\le A$ almost everywhere, continuity of $w$ gives
\[
 \operatorname*{ess\,inf}_{3B'}z
 \le w(o)+(3+\lambda'r^2)A+\epsilon.
\]
We have used only the essential bound for $D$. Thus \eqref{eq:absorption-powers} with $m=2$ gives
\[
\fint_{2B'}(z+|\nabla z|)+\frac{R(B'\cap\{w<\ell\})}{|B|}\le C'(\delta+\epsilon).
\]
Dropping the measure, test with $\eta^2(T(M)-z)$ for a cutoff function supported in $2B'$ and equal to one on $B'$. Ellipticity and the bounds on $z$ and the drift give
        \[
        \fint_{B'}|\nabla z|^2\le C'\fint_{2B'}(z+|\nabla z|).
        \]
On $\{U>0\}$ we have $\nabla U=(\nabla D-\nabla z)/T'$. Also $\ell-U\le C'z$ on $B'$ and, by continuity of $U$,
\[
 \langle R,\zeta^2 U\rangle
 \le\ell\|\zeta\|_\infty^2 R(B'\cap\{w<\ell\}).
\]
Using \eqref{eq:solve-drift} and letting $\epsilon\downarrow0$, we obtain \eqref{eq:prop-est}.

For arbitrary $\delta$ we have the same estimate with right hand side $C'(\delta+F_*^2)$. Indeed, for $\delta$ above the small threshold we test the inequality for $T(w)$ with $\eta^2 U$. On $\{U>0\}$ the principal term controls $c\eta^2|\nabla U|^2$ since $\nabla T(w)=-T'\nabla U$. Applying Young's inequality to the terms involving $\nabla\eta$, $\mathbf b$ and $\mathbf F$, we get
        \[
        \fint_{B'}|\nabla U|^2+
        \frac{\langle R,\eta^2U\rangle}{|B|}
        \le C'\left(1+\fint_{2B'}Q+F_*^2\right).
        \]
Here $\|\mathbf F\|_2\le F_*/r$, and $\fint_{2B'}Q\le C'\|G_\lambda Q\|_\infty$ by \eqref{eq:scalar-energy}. This proves the assertion since $U\le\ell$ and $\eta=1$ on $B'$.
\end{proof}

We now allow the radius $r$ and the gradient scale $q$ to vary independently. This is needed near a radial maximum, where the model speed tends to zero. Take $B=B_r(o)$ as in Lemma~\ref{lem:kvanish}, $q>0$, $rq\le C_0$ and $\kappa\ge0$. Recall that $\rho_\kappa=(-\lambda_{\min}\operatorname{Ric}-h\kappa)_+$.
Let $P\le P_*$ be continuous, with
$$Z=(P-P_*+mq^p)_+/q^p\in W^{1,2}_{\rm loc}(B).$$
On $\{Z>0\}$ suppose the left hand side of \eqref{eq:normal} is at least the right hand side, $E_0$ is bounded and
    \[
    t\asymp q,\qquad r|S|\le C_0 q^d,\qquad
    r^2(t^{-2d}\mathcal R-h\kappa)\ge\ell>0 .
    \]
Then for $0<m\le c\min(1,\ell)$,
\begin{equation}\label{eq:scale-gap}
\frac{P(o)-P_*}{q^p}\le -m+C k_{r^2}^\Omega(\rho_\kappa)+Crq^{-d}\|E_0\|_{L^{n,1}(B)} .
\end{equation}
The constants depend only on $n,p,C_0$, the ball bounds and the comparison constants in $t\asymp q$.

\begin{proof}
Multiply \eqref{eq:normal} by $p$ and substitute $\nabla P=q^p\nabla Z$ on $\{Z>0\}$. The matrix, drift and divergence datum are
        \[
        \frac{q^p}{Y}\mathbf A_e,\qquad
        p q^p t^{-d}\left(d-\frac{2\alpha S}{hY}\right)e,\qquad
        p t^{-d}E_0 e .
        \]
The matrix is uniformly elliptic and $r$ times the drift is bounded by $C(rq+r|S|/q^d)$. Since $|X|\le C(|\nabla Z|+q^{-d}|E_0|)$, the right side is at least
        \[
        \frac{p\ell}{r^2}-p\rho_\kappa-C\frac{|E_0|}{rq^d}
        -C\mathbf1_{\{n>2\}}\left(|\nabla Z|^2+\frac{E_0^2}{q^{2d}}\right).
        \]
Extend the matrix by $I$ and the remaining coefficients and data by zero off this set. Apply Lemma~\ref{lem:kvanish} with $\theta=1/2$, $M_0=m$ and $L=p\ell/r^2$. Taking $c$ small ensures both $2m\gamma\le\kappa_0$ and $p\ell\ge C_{1/2}m$.

The proof of \eqref{eq:heat} uses the scalar heat flow only
up to time $r^2$. We apply it to $\rho_\kappa$ and use
\eqref{eq:scalar-lorentz} for the remaining scalar terms.
Writing $$b_0=rq^{-d}\|E_0\|_{L^{n,1}(B)},$$ 
we get
        \[
        \sup_{B/2} Z\le C\big(k_{r^2}^\Omega(\rho_\kappa)
        +b_0+\mathbf1_{\{n>2\}}b_0^2\big).
        \]
If $b_0\ge m$ use $Z\le m$, and otherwise use $b_0^2\le b_0$. Since $(P(o)-P_*)/q^p\le Z(o)-m$, this proves \eqref{eq:scale-gap}.
\end{proof}

\section{Gradient comparison and rigidity}\label{sec:exact}

At a fixed height the largest speed among positive decreasing solutions on $\mathbb R$ need not be the limit of the radial speeds as the central value tends to infinity. We first determine both speeds.

\subsection{Selection of the model}\label{sec:profiles}

For now assume only that $f_0>0$ is continuous and integrable near zero. Set $F_0(0)=0$, $K=pF_0/s^p$ and $V=f_0/s^d$. By definition $H_{f_0}(B)\uparrow H_{f_0}$ as $B\to\infty$. For constant damping $H>0$ the phase $\Phi(s)=|U'(U^{-1}(s))|^p$ of a decreasing solution of \eqref{eq:profile-intro} satisfies $\alpha\Phi'=H\Phi^\alpha-f_0$. We call a positive phase with $\Phi(0+)=0$ admissible. Then
\begin{equation}\label{eq:admissible}
H L(s)=F_0(s)+\alpha\Phi(s),\qquad L(s)=\int_0^s\Phi^\alpha .
\end{equation}
Integrating $(\Phi^{1/p})'=H/d-f_0/(d\Phi^\alpha)$ from zero and substituting in \eqref{eq:admissible} gives
\begin{equation}\label{eq:phasebound}
 \Phi(s)^{1/p}\le Hs/d,\qquad K(s)\le H^p/d^d .
\end{equation}
If $H_1\ge H_2\ge0$, then $\Phi_1'\ge\Phi_2'$ wherever $\Phi_1>\Phi_2$. Thus $((\Phi_1-\Phi_2)_+)^2$ has nonnegative derivative. The resulting order extends to continuous endpoints. We use nonnegative compactly supported Lipschitz tests on the line or $I_\pm=\{\pm t\ge0\}$, with action
 $$\mathcal J_H(v;I)=\int_I e^{Ht}(|v'|^p/p-F_0(v))\,\mathrm dt.$$
By $r=Ht$, nonnegativity on the line means $H\ge H_{f_0}$.

\begin{proposition}\label{prop:action}
For $0<B<\infty$ the phase $\Phi_B$ with $\Phi_B(B)=0$ exists and is unique on $[0,B]$. We have
        \begin{equation}\label{eq:boundedtest}
            H\ge H_{f_0}(B)\quad\Longleftrightarrow\quad \Phi_B(0)=0.
        \end{equation}
In this case \eqref{eq:admissible} holds on $[0,B]$ and $\Phi_B$ is the smallest phase positive on $(0,B)$ and zero at zero.

On $(0,\infty)$ an admissible phase exists precisely when $H\ge H_{f_0}$. The largest and smallest phases $\Phi_+$ and $\Phi_-$ satisfy
        \begin{align}
            F_0(s)+\alpha\Phi_+(s)&= H\inf_{v(0)=s}\mathcal J_H(v;I_+),\label{eq:future}\\
            F_0(s)+\alpha\Phi_-(s)&=-H\inf_{v(0)=s}\mathcal J_H(v;I_-).\label{eq:past}
        \end{align}
For $H\ge H_{f_0}(B)$ these formulas also hold on $[0,B]$, with the two extreme phases on this interval and tests $v\le B$. In both formulas the functional after scaling is
        \begin{equation}\label{eq:fixedaction}
            H\mathcal J_H(v(H\,\cdot);I_\pm)
            =\int_{I_\pm}e^r(H^p|v'|^p/p-F_0(v))\,\mathrm dr .
        \end{equation}
For fixed $s>0$, $\Phi_+(s)$ is strictly increasing and concave in $H^p$, while $\Phi_-(s)$ is nonincreasing and convex.
\end{proposition}

\begin{proof}
Write $W=\Phi^{1/p}$ and $z=\Phi(0)$. Integration gives $HL=F_0+\alpha(\Phi-z)$. For every test in the range of the phase,
        \begin{equation}\label{eq:calibration}
            e^{Ht}(|v'|^p/p-F_0(v))+(e^{Ht}L(v))'
            =e^{Ht}\big[|v'|^p/p+\alpha W(v)^p+v' W(v)^d-\alpha z\big].
        \end{equation}
Young's inequality bounds the bracket below by $-\alpha z$, with equality precisely when $v'=-W(v)$.

Solve downwards from $\Phi_B(B)=0$. Peano's theorem with $\max(\Phi,0)^\alpha$ in the equation, the inward derivative at zero and comparison give a unique positive phase below $B$. The bound $\alpha\Phi_B\le F_0(B)$ and integrability of $f_0$ give continuity at zero. Set $z=\Phi_B(0)$. On $I_-$ descend from $B$ to $s$ ending at time zero, remaining at $B$ beforehand. The travel time is finite since $\alpha\Phi_B(t)\sim f_0(B)(B-t)$ near $B$.
This works down to $s=0$ if $z>0$, and for $z=s=0$ take $v=0$. A linear cutoff on $[-j-1,-j]$ changes the integral by
$O(e^{-Hj})$. Hence \eqref{eq:calibration} gives
        \[
        -H\inf_{v(0)=s,\,v\le B}\mathcal J_H(v;I_-)
        =HL(s)+\alpha z=F_0(s)+\alpha\Phi_B(s).
        \]
For $s=0$ the infimum is $-\alpha z/H$. If $z>0$, a test of
negative action on $I_-$ therefore extends by zero to the line.
If $z=0$, integrating \eqref{eq:calibration} on the line gives
nonnegative action for every test with $v\le B$.
This proves \eqref{eq:boundedtest}. Comparison from $B$ proves minimality. For $H\ge H_{f_0}$, $\Phi_B\uparrow\Phi_-$ as $B\to\infty$ by comparison and \eqref{eq:phasebound}. Dominated convergence in \eqref{eq:admissible} and exhaustion of the tests prove admissibility and \eqref{eq:past}.

On either height interval solve upwards from $\Phi(0;z)=z>0$. On a sufficiently short interval the integral equation is a contraction on $z/2\le\Phi\le 3z/2$, since $f_0$ is integrable at zero and the power is Lipschitz on this range. The difference from any admissible phase stays at least $z$, and $\Phi(s;z)^{1/p}\le z^{1/p}+Hs/d$. Thus continuation and monotone passage to the limit as $z\downarrow0$ give the largest phase $\Phi_+$. By \eqref{eq:calibration} at $z=0$ and then on a path descending to zero in time $T_z$ at speed $\Phi(\cdot;z)^{1/p}$ and extended by zero,
        \[
        \int_0^s\Phi_+^\alpha\le\inf_{v(0)=s}\mathcal J_H(v;I_+)
        \le\int_0^s\Phi(t;z)^\alpha\,\mathrm dt-\frac{\alpha z}H(e^{HT_z}-1).
        \]
We drop the last term and let $z\downarrow0$ to obtain \eqref{eq:future}. The infima in \eqref{eq:fixedaction} are concave in $H^p$. For each test function on $I_+$, H\"older's inequality gives
\[
s^p\le\left(\int_0^\infty e^{-r/d}\,\mathrm dr\right)^d\int_0^\infty e^r|v'|^p\,\mathrm dr =d^d\int_0^\infty e^r|v'|^p\,\mathrm dr .
\]
Thus each affine function of $H^p$ in the infimum for $I_+$ has slope at least $s^p/(p d^d)$. This also proves strict increase.
\end{proof}

For $pF_0(s)=s^p$, integration by parts and H\"older give
\[
\int e^{Ht}v^p\le(p/H)^p\int e^{Ht}|v'|^p
\]
on the line. Linear cutoff factors on the two unit intervals adjoining $[0,R]$ applied to $e^{-Ht/p}$ show sharpness as $R\to\infty$. Scaling the amplitude in this test and using \eqref{eq:phasebound} we get
    \begin{align}
        d^d\sup K&\le H_{f_0}^p\le p^p\sup K,\label{eq:critbounds}\\
        p^p\inf_{(0,B]}K&\le H_{f_0}(B)^p\le p^p\sup_{(0,B]}K.\label{eq:localquotient}
    \end{align}

We next vary $H$ while keeping the reaction fixed. For $x=\log s$ write $w(x)=\Phi(s)^{1/p}/s$ and denote the largest slope by $w_H$. Then
    \begin{equation}\label{eq:slopemodel}
        w'=L_H(x,w):=\frac Hd-w-\frac{V(e^x)}{d w^d}.
    \end{equation}

\begin{lemma}\label{lem:subphase}
A bounded positive $C^1$ subsolution $v$ on the line implies $H\ge H_{f_0}$ and $v\le w_H$.
\end{lemma}

\begin{proof}
For $\Phi(s)=s^p v(\log s)^p$ integrate $\alpha\Phi'\le H\Phi^\alpha-f_0$ from zero. This gives $F_0+\alpha\Phi\le HL$, so \eqref{eq:calibration} holds with $\ge$ and $z=0$. On the line this gives $H\ge H_{f_0}$. On $I_+$ it gives $L(s)\le\inf_{v(0)=s}\mathcal J_H(v;I_+)$. Now \eqref{eq:future} yields $\Phi\le\Phi_+$.
\end{proof}
    
Since $L_H$ is jointly concave in $(H,w)$, convex combinations give subsolutions. So does $w_H+(H'-H)/d$ at $H'\ge H$ by direct substitution. Thus $w_H(x)$ is concave in $H$ and
    \begin{equation}\label{eq:dampinc}
        w_{H'}\ge w_H+(H'-H)/d .
    \end{equation}
Secants from $H_{f_0}$ bound the Lipschitz constant by $H/[d(H-H_{f_0})]$ to the right of any $H>H_{f_0}$, uniformly in $x$. At $H_{f_0}$ we have
local uniform convergence by monotonicity, upper semicontinuity of the infimum in \eqref{eq:fixedaction} and Dini's theorem.

We shall also use a bound which is stronger at small slopes. For $H'\ge H\ge H_{f_0}$,
\begin{equation}\label{eq:floor}
 w_{H'}^p-w_H^p\ge ((H')^p-H^p)/d^p .
\end{equation}
Indeed, apply the lower bound for the affine slopes in the proof of Proposition~\ref{prop:action} and divide by $\alpha s^p$.

For $H=h\ge H_{f_0}$ and $g=\mathrm dt^2+e^{2t}|\mathrm dx'|^2$, \eqref{eq:phasebound} makes $s\mapsto\int_s^1\Phi^{-1/p}$ onto $\mathbb R$. Its inverse $U$ satisfies $U'=-\Phi(U)^{1/p}$ and solves the autonomous equation. Conversely a positive entire weak profile has $$(e^{Ht}\omega)'=e^{Ht}f_0(U)>0$$ 
for $\omega=-|U'|^{p-2}U'$, by testing against products in $t,x'$. The local lower bound in Lemma~\ref{lem:flux} and one-dimensional continuity imply $\omega,U\in C^1$. If $\omega(t_0)\le0$, then for $t\le t_0-1$ there holds
$$e^{Ht}\omega(t)\le e^{H(t_0-1)}\omega(t_0-1)<0.$$ 
Integration backwards contradicts $U>0$. A finite positive limit of $U$ at either end would give
$\omega\ge c>0$ there by integration on $[t-1,t]$. Thus $U$
decreases from infinity to zero. Since $e^{Ht}\omega(t)$ is
increasing,
\[
 U(t)=\int_t^\infty\omega(s)^{1/d}\,\mathrm ds
 \ge d\omega(t)^{1/d}/H .
\]
Hence the phase is admissible, and $\Phi_+$ gives the largest
speed at every height. It determines $U$ up to translation.

For $f_0(s)=\lambda s^d$, $0<\lambda\le(h/p)^p$, the constant roots in \eqref{eq:roots} are extremal. By \eqref{eq:slopemodel} a slope below the smaller root reaches zero in finite forward time, and above the larger it exceeds $H/d$ in finite backward time.

For the radial problem we now assume \eqref{upper}. With $J=\sinh^h r$ and
$$H(r)=J'(r)/J(r)=h\coth r,$$
we compare radii and speeds at the same height, allowing jumps in the speed.

Suppose $m>0$ is locally Lipschitz and nonincreasing. Write $\omega=(-m')^d$ and assume
\begin{equation}\label{eq:minflux}
\mathrm d(J\omega)\ge J f_0(m)\,\mathrm dr.
\end{equation}
We take the right-continuous representative of $J\omega$.
It is increasing and strictly positive away from zero. Thus the
inverse $r(s)$ of $s=m(r)$ is locally bi-Lipschitz at interior
heights. The phase $\Psi(s)=\omega(r(s))^{1/\alpha}$ is
left-continuous and satisfies
    \begin{equation}\label{eq:bmphase}
        r'=-\Psi^{-1/p},\qquad \alpha\,\mathrm d\Psi=
        [G\Psi^\alpha-f_0(s)]\,\mathrm ds-\mathrm d\nu,\qquad
        G=H(r(s)),\quad\nu\ge0 .
    \end{equation}
Indeed $\mathrm d\omega\ge [f_0(m)-H\omega]\,\mathrm dr$. The increasing power $\omega^{1/\alpha}$ preserves the nonnegative singular derivative, including jumps. The decreasing change of variable reverses its sign, and on the absolutely continuous part $\alpha(\omega^{1/\alpha})'=\omega^{1/d}\omega'$. If equality holds in \eqref{eq:minflux}, then $\nu=0$.

For $G_1\ge G_2\ge0$ and $\nu_1\le\nu_2$ set $Z=\Psi_1-\Psi_2$.
Let $c$ be the divided difference of $z^\alpha$, using its derivative
on the diagonal. Then $\alpha\,\mathrm dZ\ge G_1c Z\,\mathrm ds$.
Multiplication by $\exp(-\alpha^{-1}\int^sG_1c)$ gives a nondecreasing
function on compact interior intervals. For $s<t$ this yields
    \begin{equation}\label{height-order}
        Z_+(s)\le Z_+(t)\exp\left(-\alpha^{-1}\int_s^t G_1 c\right).
    \end{equation}
This extends to one-sided limits since the exponential is at most one.

On an infinite radius interval $m\downarrow0$. Otherwise $f_0(m)\ge c>0$ eventually, and integration on $[r-1,r]$ gives $\omega(r)\ge c\exp(-H(1))$ for large $r$, a contradiction. Since $J\omega$ is nondecreasing and $H$ is decreasing,
$\omega(r+x)\ge\omega(r)e^{-Gx}$ for $G=H(r)$ and $x\ge0$. Thus
    \begin{equation}\label{eq:minheight}
        \omega(r)^{1/d}\le Gm(r)/d,\qquad K(m(r))\le G^p/d^d .
    \end{equation}
The first follows by integration. For the second integrate \eqref{eq:bmphase} to height zero, using $\omega\to0$, decreasing damping and
$$\int_0^{m(r)}G(Gs/d)^d\,\mathrm ds=G^p m(r)^p/(pd^d).$$

We solve $$(J(-U')^d)'=Jf_0(U)$$ with $U(0)=B>0$ and $U'(0)=0$. Suppose $J=r^kj(r)$ near zero, where $k\ge0$ and $j>0$ is
of class $C^2$. The corresponding integral operator is
    \begin{equation}\label{eq:polemap}
        v\longmapsto B-\int_0^r
        \left(\frac{\int_0^t J(z)f_0(v(z))\,\mathrm dz}{J(t)}
        \right)^{1/d}\mathrm dt .
    \end{equation}
For small radii this map preserves $B/2\le v\le3B/2$ since the inner ratio is $O(t)$. It is continuous and compact in the uniform norm, so Schauder's theorem gives a solution.

For uniqueness we use $x=B-U$ as independent variable. Since 
$$(-U')^d\sim f_0(B)r/(k+1),$$
we have
    \[
    P=\frac{|U'|^p}{x}\longrightarrow\frac{f_0(B)}{(k+1)\alpha},
    \qquad T=\frac{r}{x^\alpha}
    \longrightarrow\left[\alpha\left(\frac{f_0(B)}{k+1}\right)^{1/d}\right]^{-\alpha}.
    \]
    Writing $G=J'/J$, we obtain
    \[
    xP'=\frac{f_0(B-x)}{\alpha}-P-\frac{x^\alpha G(x^\alpha T)}{\alpha}P^\alpha,
    \qquad xT'=P^{-1/p}-\alpha T .
    \]
As $x\downarrow0$, $x^\alpha G(x^\alpha T)\to k/T$ in
$C^1_{\rm loc}(T>0)$. The limiting Jacobian in $(P,T)$ is
\[
 \begin{pmatrix}
 -1-kP^{\alpha-1}/T & kP^\alpha/(\alpha T^2)\\
 -P^{-1/p-1}/p &-\alpha
 \end{pmatrix}.
\]
At the common limit a fixed rescaling of the first coordinate
makes the off-diagonal entries sum to zero, or to an arbitrarily
small number if $k=0$. The symmetric part is therefore negative
definite in a neighborhood for all small $x$. By the mean value
formula the squared distance between two solutions in these
coordinates is nonincreasing from zero. This proves uniqueness.
By compactness and \eqref{eq:polemap}, both $U$ and $U'$ depend
continuously on $B,j$ for fixed $k$, uniformly near zero.

Return to $J=\sinh^h r$. Away from the pole the right side of
\eqref{eq:bmphase} with $\nu=0$ is locally Lipschitz in $(r,\Psi)$
for $r,\Psi>0$. The term $f_0(s)$ cancels in differences. Since
$J(-U')^d$ increases and
\[
 (F_0(U)+\alpha |U'|^p)'=-H(r)|U'|^p,
\]
the speed stays bounded above and away from zero near any
finite positive endpoint. Such an endpoint must be a first zero.
It persists under perturbation by Gronwall's inequality in the
height variable, from a fixed small height down to zero.
At an infinite endpoint the speed tends to zero by
\eqref{eq:minheight}. The flux through a sphere of radius $r$ is
$O(r^n)$ at the pole, so the weak equation holds there as well.
Write $R_B$ for the endpoint, $r_B$ for the inverse profile and
$\Psi_B$ for its phase. Thus $B$ is admissible exactly when
$\Psi_B(0)=0$.

\begin{lemma}\label{lem:firstzero}
Let $m$ satisfy \eqref{eq:minflux} on $[0,\infty)$ with $J=\sinh^h r$. Then $H_{f_0}(m(r))\le H(r)$ for $r>0$. If $R_B<\infty$, then $m(R_B)<B$.
\end{lemma}

\begin{proof}
Write $\Phi_{B,L}$ for the solution of
$\alpha\Phi'=L\Phi^\alpha-f_0$ with $\Phi(B)=0$. At heights
below $m(r)$ the coefficient $J'/J$ is at most $H(r)$.
By \eqref{height-order}, the phase of $m$ dominates
$\Phi_{m(r),H(r)}$. Both vanish at height zero, so the first
claim follows from \eqref{eq:boundedtest}.
If $R_B<\infty$, the damping of the pole solution is at least
$H(R_B)$ up to its first zero. This time
$0<\Psi_B(0)\le\Phi_{B,H(R_B)}(0)$, whence
\[
 H_{f_0}(m(R_B))\le H(R_B)<H_{f_0}(B).
\]
Monotonicity of the quotient in its height bound gives $m(R_B)<B$.
\end{proof}

On hyperbolic space Lemma~\ref{lem:level} for the autonomous equation implies, for fixed large $C_*$ and small $r_0$,
\begin{equation}\label{eq:absheight}
B_{C_*r}\Subset\Omega,\quad r\le r_0,\quad\inf_{B_r}u\le a\quad\Longrightarrow\quad\sup_{B_{r/8}}u\le C(a).
\end{equation}
Indeed, divide heights by $m=\max(1,a)$ and lengths by $r$.
In \eqref{eq:bracket} take $F(s)=r^pF_0(ms)/m^p$ and $P=0$
before normalization. Then $F(1)$ is bounded in terms of $a$
and $F_0$. In the original metric $k_T^\Omega\le hT$, and we
take $T$ to be a fixed large multiple of $r^2$.

If $B\to\infty$ and the terminal speeds stay bounded, then
$r_B(s)\to\infty$ for each fixed $s>0$. Otherwise, along a
subsequence, $r_B(s)\le L$. For $R_B>L+1$ we apply
\eqref{eq:absheight} successively towards the pole in steps
of length at most $r/2$, with $r$ fixed and $C_*r<1$.
For $R_B\le L+1$ take $r=\min(r_0,R_B/(2C_*))$. Since
$J(-U')^d$ is increasing, integration from $r$ to $R_B$ gives
\[
 U(r;B)\le R_B\big(\omega(R_B)J(R_B)/J(r)\big)^{1/d}\le C_L.
\]
In either case \eqref{eq:absheight} bounds $B$, a contradiction.

\begin{proposition}\label{prop:models}
Every $B$ with $H_{f_0}(B)\le h$ is admissible. A finite positive supremum $A$ of admissible values is attained (take $A=0$ for the empty set). Moreover $A=\infty$ exactly when $H_{f_0}\le h$, and then $\Psi_B\to\Phi_-$ locally uniformly on positive heights.
\end{proposition}

\begin{proof}
Use $\Psi_B\le\Phi_{B,h}$ by \eqref{height-order} and openness of finite first zeros. For admissible $B\to\infty$, $H(r_B(s))\to h$ locally uniformly by the preceding radius estimate. Lemma~\ref{lem:firstzero} gives $H_{f_0}(s)\le h$ for each $s$, so all poles are admissible. For fixed $C<B$, we have $$\Phi_{C,H(r_B(C))}\le\Psi_B\le\Phi_-$$
below $C$. The first comparison starts at $C$ and uses that $H$ decreases. To pass to the limit set $D=\Phi_{C,h}-\Phi_{C,L}$ for $L\ge h$.
We have $D\ge0$ by \eqref{height-order} and $\alpha D'\ge-(L-h)\Phi_{C,L}^{\alpha}$. Integrating up to $C$, where $D(C)=0$, we get
\[
 0\le D\le C(L-h)(F_0(C)/\alpha)^\alpha/\alpha .
\]
Thus the lower bound tends uniformly to $\Phi_{C,h}$. Let $C\to\infty$ and use monotone convergence to the continuous $\Phi_-$ on compact intervals.
\end{proof}

\begin{lemma}\label{lem:polecontact}
Suppose $m$ satisfies \eqref{eq:minflux} on $[0,\infty)$, $m(0)=a>0$ and $r_a\circ m$ is $1$-Lipschitz. Then $a$ is admissible and $m=U(\cdot;a)$.
\end{lemma}

\begin{proof}
        At the same height the inverse radius of $m$ is at least
        that of the pole solution, so its damping is smaller or equal.
        Inequality \eqref{height-order} gives $-m'\ge-U'(\cdot;a)$ at corresponding
        heights, since the pole has zero initial speed. The Lipschitz
        bound gives the opposite inequality almost everywhere.
        Integration of the inverse radii now gives equality.
\end{proof}

    By rescaling, these radial arguments hold with
    $J_\sigma=(\sinh(\sigma r)/\sigma)^h$ and
    $H_\sigma=h\sigma\coth(\sigma r)$. We use $\Psi_{B,\sigma}$
    for the phase from $B$ and $R_{B,\sigma}$ for its first zero
    radius, possibly infinite. Thus $A_\sigma=\infty$ precisely
    when $H_{f_0}\le h\sigma$. In that case the selected speed is
    the largest constant damping speed for $H=h\sigma$.

\subsection{Radial minima and local gradient comparison}

For stability and almost rigidity we need a radial comparison when $k_T^\Omega(\rho_\kappa)$ is small.

Fix $0<T<\infty$ with $k_T^\Omega(\rho_\kappa)<\gamma\le3/4$. Put $c=(n-2)/h$ and $D=1-c\gamma$. On any prescribed relatively
compact subset of $\Omega$ we use a smooth conformal metric $\widetilde g=e^{2\vartheta}g$, $0\le \vartheta\le C\gamma$, with measure
$\mathrm d\widetilde\mu=e^{-\varphi}\mathrm d\mu_{\widetilde g}
=e^{2\vartheta}\mathrm d\mu_g$, where $\varphi=(n-2)\vartheta$.
We use the simultaneous change of metric and measure in Carron,
Mondello and Tewodrose \cite[Section~3.2 of the preprint]{CarronMondelloTewodrose}.
Here we choose the conformal factor locally, so as to obtain
\eqref{eq:ricone}. On a larger smooth relatively compact domain
choose a smooth majorant $Q$ of $\rho_\kappa$. By domain
monotonicity its Kato integral is at most
$k_T^\Omega(\rho_\kappa)+T\|Q-\rho_\kappa\|_\infty$,
which we make smaller than $\gamma$. For the Dirichlet heat flow
on this domain put
    \[
    v=\int_0^T(1-t/T)P_t Q\,\mathrm dt,\qquad
    \vartheta=c^{-1}\log(1+cv/D)
    \]
with $\vartheta=v$ if $c=0$. We have $v\le\gamma$ and
    $$-\Delta v=Q-T^{-1}\int_0^TP_t Q\,\mathrm dt.$$ 
Thus 
$$-\Delta \vartheta\ge\rho_\kappa-\gamma/(DT)+c|\nabla \vartheta|^2.$$ 
Cut $\vartheta$ off outside the prescribed region to make $\widetilde g$ complete. In that region the conformal formula gives
\begin{align}
\operatorname{Ric}_{\widetilde g}+\widetilde\nabla^2\varphi +h^{-1}\mathrm d\varphi\otimes\mathrm d\varphi
&=\operatorname{Ric}_g-\Delta \vartheta\,g-c\,\mathrm d\vartheta\otimes\mathrm d\vartheta \notag\\
&\ge-(h\kappa+\gamma/(DT))\widetilde g .\label{eq:ricone}
\end{align}
Write $J_\varphi(t,\xi)$ for the polar density of $\widetilde\mu$ along a minimizing $\widetilde g$-geodesic, with $t$ arclength. Set
    \[
    s(t)=\int_0^t e^{-2\varphi/h}\,\mathrm dr,\qquad
    a=e^{2c\sup\vartheta}\sqrt{\kappa+\gamma/(hDT)} .
    \]
Here $\varphi$ is evaluated along the geodesic and the supremum
is taken before the cutoff. We recall the radial comparison of
Wylie and Yeroshkin \cite[Lemmas~4.1--4.3]{WylieYeroshkin} in this
normalization. Before the cut time put $m=\partial_t\log J_\varphi$.
Since 
$$a^2(s')^2\ge\kappa+\gamma/(hDT),$$ 
the Riccati inequality and \eqref{eq:ricone} give
\[
 m'\le ha^2(s')^2-(m^2+2\varphi'm)/h,\qquad
 \frac{\mathrm d}{\mathrm ds}(m/s')
 \le ha^2-(m/s')^2/h .
\]
Multiplying the positive part of $m/s'-ha\coth(as)$ by $\sinh^2(as)$ gives a nonincreasing function with limit zero at the center. Integration along segments in the chosen region yields
\begin{equation}\label{eq:ray-kato}
J_\varphi(t,\xi)=\left(\frac{\sinh(a s(t))}{a}\right)^h\Theta(t,\xi),\qquad \Theta(\cdot,\xi)\ \text{nonincreasing}.
\end{equation}
We set the density and $\Theta$ equal to zero after the cut time. For $k=k_{t_0}(\rho_1)$ small, take $T=t_0$, $\kappa=1$, $\gamma=2k$, using the original metric for $k=0$. Then $0\le \vartheta\le Ck$, $a=1+O(k)$ and $e^{-2c\sup\vartheta}\le s'\le1$ give
\begin{align}
\partial_t\log J_\varphi(t,\xi) &\le ha\coth(a s(t))\le(h+Ck)\coth t,\label{eq:ray-lap}\\
 J_\varphi(t,\xi) &=(1+O_R(k))(\sinh t)^h\Theta(t,\xi) \qquad(0<t\le 3R).\label{eq:ray-ratio}
\end{align}
The first inequality uses $as(t)\ge t$ before the cut time and holds for the weighted Laplacian of distance off the center in distributions, by the nonpositive jump. The second follows from $s(t)/t=1+O(k)$ and smoothness of $\sinh x/x$ at zero.

For Theorems~\ref{comparison} and \ref{stability} we have
    \begin{equation}\label{eq:global-log}
        |\nabla\log u|\le L_*
    \end{equation}
uniformly in the solution. For $b=E=0$ use \eqref{entireest}.
If $b\not\equiv0$ or \eqref{eq:window} holds, $\bar f=f_0+b$
satisfies \eqref{eq:logspace} with constant at most two.
This includes the Busemann case with $2$ in \eqref{eq:b}. Under \eqref{eq:window} we may take $\Lambda=Q+1$ in \eqref{upper}.
If $b=0$ under this window, or if \eqref{eq:b} holds, then $f_0$
is nondecreasing. Thus $F_0(t)\le tf_0(t)$, $\Lambda\ge1$ and \eqref{eq:increment} follows with $\Lambda_0=\Lambda$, since
$$sb(x,s)\le\int_t^s b(x,z)\,\mathrm dz+tb(x,t).$$
For \eqref{eq:powerb} take $x=y$ and $\xi\to\infty$ with $\xi t$ fixed to get \eqref{eq:simple} with exponent $\max(Q,d+d/n)<p^*-1$. Hence Lemma~\ref{lem:flux} applies as $|E|\in L^n_{\rm loc}$. Since $k_{t_0}(\rho)\le ht_0+k$ and polar integration in \eqref{eq:ray-ratio} gives $|B_{\sqrt{t_0}}|\le C|B_{c_0\sqrt{t_0}}|$ for fixed $c_0>0$, a ball of radius $c_0\sqrt{t_0}$ rescales to satisfy \eqref{eq:normal-budget} for small $t_0,c_0,k+\varepsilon$. The ensuing local estimate proves \eqref{eq:global-log} with $L_*=L_*(n,p,Q)$ in Theorem~\ref{stability}.

\begin{lemma}\label{lem:minflux}
Consider a sequence of solutions on possibly different manifolds as above with $k_i+\varepsilon_i\to0$ and a common bound \eqref{eq:global-log}. The reference reactions may vary, with $f_{0,i}\to f_0$ locally uniformly on $(0,\infty)$, $f_0>0$. Choose centers $o_i$ with $u_i(o_i)$ in a compact subinterval of $(0,\infty)$. Then
 \[
  m_i(r)=\min_{\overline B_r(o_i)}u_i
 \]
have locally uniformly converging subsequences on $[0,\infty)$. Every limit $m$ is positive, locally Lipschitz and satisfies \eqref{eq:minflux}. This includes a single exact solution by taking a constant sequence.
\end{lemma}
    
\begin{proof}
The functions $\log m_i$ are equi-Lipschitz by shortening geodesics. On each fixed $B_R(o_i)$ we have $u_i\asymp_R1$, $|\nabla u_i|\le C_R$ and $\fint_{B_R}|E_i|\to0$. Indeed \eqref{eq:ray-ratio} and $1\le e^{\vartheta_i}\le1+Ck_i$ give doubling up to any fixed scale with constants depending on that scale. A finite cover of uniformly bounded cardinality now suffices in \eqref{eq:stability-data}.

Let $0<a<b<R$ and let $\phi$ satisfy
$\phi'<0$, $\phi(a)\le m(a)$, $\phi(b)\le m(b)$ and $(J(-\phi')^d)'=cJ$ for $0\le c<\min_{[m(b),m(a)]}f_0$.
We claim $\phi\le m$. Take the metric of \eqref{eq:ricone} on a larger ball and its distance $\widetilde r$ from $o_i$. For fixed $\delta>0$ the test $\eta_i=(\phi(\widetilde r)-\delta-u_i)_+$ vanishes near the boundary of the annulus for large $i$, since $\widetilde r=r+o(1)$. In the original metric, with $S_i(v)=|\nabla v|^{p-2}\nabla v$, \eqref{eq:ray-lap} gives
        \[
        \int e^{(2-p)\vartheta_i}
        \langle S_i(\phi(\widetilde r)),\nabla\eta_i\rangle
        \le\int (c+o(1))\eta_i e^{2\vartheta_i}.
        \]
Only the set $\{\eta_i>0\}$ enters the source estimate. There $m(b)-o(1)\le u_i\le m(a)$, so $f_{0,i}(u_i)\ge c+c_1$ for some $c_1>0$. Subtract the weak equation for $u_i$. The principal term is nonnegative by monotonicity of $S_i$. By the gradient bounds, the term containing $e^{(2-p)\vartheta_i}-1$ is $o(|B_R|)$. The preceding mean estimate gives the same bound for the term containing $E_i u_i^d$. Since $b_i\ge0$, we get $c_1\int\eta_i\le o(|B_R|)$. If $\phi>m$ somewhere, choose $\delta$ small. Since the minimum is on the corresponding sphere by Lemma~\ref{lem:flux}, the Lipschitz bound gives $\eta_i\ge c_2>0$ on a ball of fixed radius, contrary to doubling.

With $c=0$, this is concavity of $m$ in $\int_r^\infty J^{-1/d}$ (equal endpoints are automatic). A constant interval would extend back to zero. On such a ball use instead $J(-\phi')^d=c\int_0^r J$ with outer value $m(0)$ and small $c>0$. Then $\phi(0)>m(0)$, $\phi$ stays close to $m(0)$ and the same test applies through the center since $(-\phi')^d=O(r)$. Thus $Q=J(-m')^d$ is positive and nondecreasing. If $Q'(r_*)<cJ(r_*)$ for some $0<c<f_0(m(r_*))$ at a point of differentiability, take $\phi(r_*)=m(r_*)$ and $J(-\phi')^d=Q(r_*)+c\int_{r_*}^r J$. Then $J(-\phi')^d<Q$
just to the left of $r_*$ and $J(-\phi')^d>Q$ just to the right. Hence $\phi<m$ on both sides. A small upward translation contradicts comparison on a short interval. This proves \eqref{eq:minflux} since the singular derivative of $Q$ is nonnegative.
\end{proof}

Use $v,t,Y,e$ from Lemma~\ref{lem:diff}. For a positive comparison slope $w(v)$ set $\psi=w^p$, $P=Y-\psi(v)$ and
    \[
    a=\alpha\psi'+d\psi+V=G w^d,\qquad S=dP+a ,
    \]
where $V$ is evaluated at $e^v$. Assume $G$ is $C^1$ and use the radius variable $\mathrm dr=-\mathrm dv/w$. Thus, 
$$\alpha\psi'=(G-dw)w^d-V\qquad \mbox{and}\qquad a'=G\alpha\psi'/w-G_r w^{p-2}.$$ 
The expression $\mathcal R$ in Lemma~\ref{lem:diff} satisfies
    \begin{equation}\label{sc:algebra}
        \frac{\mathcal R}{w^{2d}}=
        \frac{(G+dP/w^d)^2}h+G_r\frac Y\psi
        +\frac P\psi(G-dw)\left(\frac V{w^d}+dw-G\right).
    \end{equation}
In particular at equality $t^{-2d}\mathcal R=G^2/h+G_r$.

We can truncate $b$ at any constant on a ball. Write $\widehat b$ for the truncated function, allowing also $\widehat b=b$, and set
    \[
    D=\widehat b(x,u)/u^d,\qquad
    \widehat E=E+(b(x,u)-\widehat b(x,u))/u^d .
    \]
We use \eqref{eq:powerb}, taking $\mathcal B$ constant $\sqrt3$ or $2$ in case \eqref{eq:b}. Put $c_b=\mathcal B(0)$ and $q_b=\lim_{t\to\infty}\mathcal B(t)/t$. Then $b$ satisfies the spatial bound in \eqref{eq:b} with $c_b$, and $s^{-q_b}b(x,s)$ is nonincreasing.
Thus $E_0=D+\widehat E$ in Lemma~\ref{lem:diff}. In \eqref{eq:normal} we can use $S+D,\widehat E$ and, in place of $\mathcal R$, a term bounded below by
\begin{equation}\label{eq:gain}
        \widehat{\mathcal R}
        =\mathcal R+\big((1+2/h)S-V-t^d\mathcal B(t)\big)D+D^2/h .
\end{equation}
Both truncation and convolution with a nonnegative kernel in
$\log s$ preserve the growth bound. Let $D_j$ be the resulting
locally Lipschitz functions of $x$ after evaluation at $s=u(x)$
and division by $u(x)^d$. At a differentiability point with
$t>0$, move a distance $\delta$ along the geodesic tangent to
$e$. The increase in $v$ is $t\delta+o(\delta)>0$.
Use \eqref{eq:powerb} with the quotient of this increase by $\delta$ as its first parameter. We get
$$\partial_eD_j\le(\mathcal B(t)-dt)D_j$$ 
almost everywhere. Apply \eqref{eq:spliterror} to $D_j$ with $S=dY+\alpha\psi'+V$. Local uniform convergence gives \eqref{eq:normal} with $\ge$ and the stated replacements.

\begin{lemma}\label{lem:stripbound}
Let $0<q\le C_0$, $0<R\le R_0$ with $R_0\le1$ sufficiently small in terms of $t_0$ and the ball constants, so that $2R_0\le\sqrt{t_0}$ and all required dilates are interior. Suppose $t\le C_0 q$ on $B_{2R}(o)$. We can truncate $b$ so that on $B_R(o)$
        \begin{equation}\label{eq:crop}
            R D\le Cq^d,\qquad
            \|\widehat E\|_{L^{n,1}(B_R)}
            \le C\|E\|_{L^{n,1}(B_{2R})}\le C\varepsilon/R .
        \end{equation}
        Suppose $P\le P_*$ and on $B_R\cap\{P>P_*-m q^p\}$,
        \begin{equation}\label{eq:strip}
            t\asymp q,\qquad R|S|\le C_1 q^d,\qquad
            R^2(t^{-2d}\widehat{\mathcal R}-h)\ge\ell>0 .
        \end{equation}
        If $0<m\le c\min(1,\ell)$, then
        \begin{equation}\label{eq:stripres}
            \frac{P(o)-P_*}{q^p}\le -m+C(k+q^{-d}\varepsilon).
        \end{equation}
        The constants depend only on $n,p,t_0,C_0,C_1$ and the
        comparison constants in \eqref{eq:strip}.

        For $q=1$ and $P\le0$ suppose instead that on $\{-m<P\le0\}$
        in the ball, for $j=1$ or $2$ and $\eta\ge0$,
        \begin{equation}\label{eq:stripweak}
            t\asymp1,\qquad |S|\le C_1,\qquad
            t^{-2d}\widehat{\mathcal R}\ge h+C_1P+c_1D^j-\eta ,
            \qquad c_1>0 .
        \end{equation}
        Then for a smaller concentric ball $B'$ and some $0<m'<m$,
        \begin{equation}\label{eq:stripmean}
            \fint_{B'}\left(\min(1,-P)+
            \mathbf1_{\{P>-m'\}}|\nabla P|
            +\left(\frac{b(x,u)}{u^d}\right)^j\right)
            \le C(-P(o)+k+\varepsilon+\eta).
        \end{equation}
        Here $\varepsilon\le1$ and constants may depend also on $R,m,c_1$.
    \end{lemma}
    \begin{proof}
        Integrating the bound on $t$ along geodesics from $o$ gives
        $u\asymp u(o)$ and $\operatorname{osc}u\le CRq u(o)$ on $B_{2R}$.
        Apply Lemma~\ref{lem:cut} to the nonincreasing function
        \[
        f_-(s)=e^{-2c_b R} b(o,s)
        \left(\frac{\inf_{B_{2R}}u}{s}\right)^{q_b}
        \]
on the range of $u$ there. Take $M_0=CRq u(o)$ at least as large
as the oscillation. Since $f(x,u)\ge f_-(u)-|E|u^d$, we may use
$|E|u^d$ as the error in Lemma~\ref{lem:cut}. We have
$$f_-(u)\le b(x,u)\le Cf_-(u)\qquad \mbox{and}\qquad R^{-p}M_0^d=Cq^d u(o)^d/R.$$ 
Thus truncating $b$ at a sufficiently large multiple of $q^d u(o)^d/R$ and dividing the excess by $u^d$ gives the first two bounds in \eqref{eq:crop}
by \eqref{eq:cut} and doubling. For the last bound use \eqref{eq:stability-data} and $|B_{\sqrt{t_0}}|/|B_{2R}|\le C R^{-n}$ by \eqref{eq:vol} and the volume comparison in the proof of \eqref{eq:global-log}.

Now \eqref{eq:crop} and \eqref{eq:strip} imply $R|S+D|\le Cq^d$. The truncation of $P$ is locally $W^{1,2}$ since $t\asymp q$ up to the relative boundary. Thus \eqref{eq:scale-gap} with $\kappa=1$ and the replacements in \eqref{eq:gain} proves \eqref{eq:stripres}, even with $R\|E\|_{L^{n,1}(B_{2R})}$ in place of $\varepsilon$. In the exact case the same bound holds throughout $B_{R/2}$ by the proof of \eqref{eq:scale-gap}.

Under \eqref{eq:stripweak} the same computation for $a=-P$ on $\{a<m\}$ gives
        \[
        \mathcal L a+\mathbf b\cdot\nabla a
        \le pC_1a-pc_1D^j+Q+\operatorname{div}\mathbf F+\gamma|\nabla a|^2,
        \]
with bounded drift, $Q=p\rho_1+C_R(|\widehat E|+\widehat E^2+\eta)$, $\mathbf F=p t^{-d}\widehat E e$ and $\gamma=C_R$. For $n=2$ omit $\widehat E^2$ and take $\gamma=0$. Extend the coefficients and data as before. Apply \eqref{eq:prop-est} to $w=a$ with $\ell=m/3$, allowing the gradient square and arbitrary $\delta$ as in the proof of Lemma~\ref{lem:prop}. By \eqref{eq:heat}, \eqref{eq:scalar-lorentz} and \eqref{eq:crop}, the right side, including the term $C'F_*^2$, is at most $C(-P(o)+k+\varepsilon+\eta)$ since $\varepsilon\le1$. Take a cutoff equal to one on a smaller ball. On $a<m/6$ we have $U\ge m/6$ and $|\nabla U|=|\nabla P|$, so the source pairing controls the integral of $D^j$ there. On the complement $D^j\le C(\ell-U)$ by \eqref{eq:crop}. Also $\min(1,a)\le C(\ell-U)$ and $\|b(x,u)/u^d-D\|_{2,B_R}\le C_R\varepsilon$ by \eqref{eq:crop} and the definition of $\widehat E$. These bounds give \eqref{eq:stripmean} with $m'=m/6$.
\end{proof}

\subsection{Comparison with a more negatively curved model}

Set $H_*=\lim_{B\downarrow0}H_{f_0}(B)$. For any solution in Theorem~\ref{comparison}, its radial minimum $m$ satisfies $H_*\le H_{f_0}(m(r))\le h\coth r$ for all $r>0$, by \eqref{eq:global-log} and Lemmas~\ref{lem:minflux} and~\ref{lem:firstzero}. In particular $H_*\le h$.

\begin{theorem}[Gradient comparison]\label{thm:unified}
Let $f_0>0$ be continuous and satisfy \eqref{upper}, and let $b\ge0$ be continuous. Let $u$ be a positive entire weak solution of \eqref{main}. Define $k,\varepsilon$ by \eqref{eq:stability-data}. For $1<\sigma\le2$ there exists $\delta_\sigma>0$ such that
        \begin{equation}\label{eq:unified}
            k+\varepsilon\le\delta_\sigma
            \quad\Longrightarrow\quad
            A_\sigma>0,\qquad u\le A_\sigma,\qquad |\nabla u|\le W_\sigma(u)
        \end{equation}
in each of the following cases.
        \begin{enumerate}
            \item Suppose $H_*\le h$ and either $b=0$ or \eqref{eq:b} holds.
            If $H_{f_0}>h$, assume $\inf_M u\le K$ for a fixed $K>0$.
            If $H_{f_0}\le h$, we may replace $\sqrt3$ in \eqref{eq:b} by $2$.
            Choose $t_0>0$ sufficiently small in terms of $n,p,\Lambda$.
            The threshold may depend on $n,p,t_0,f_0,K,\sigma$.
            If $H_{f_0}<h$ or $H_*<h<H_{f_0}$, we can take
            $\delta_\sigma=c(\sigma-1)$ with $c>0$ independent of $\sigma$.
            \item Let $d\le Q<p^*-1$. Under \eqref{eq:window}, take $b$ as in
            Theorem~\ref{stability}, including \eqref{eq:powerb} in the
            logarithmically convex case. No restriction on $\inf_M u$ or
            $H_*$ is required. We may take $\delta_\sigma=c(\sigma-1)$
            with $c,t_0>0$ depending only on $n,p,Q$.
        \end{enumerate}
\end{theorem}

In (1), if $\liminf_{s\to\infty}V(s)>0$, we may choose $K$ in terms of $f_0$ alone for sufficiently small errors.

\noindent\emph{Proof of Theorem~\ref{thm:unified}.}

Write $\tau=\sigma-1$. We assume $k+\varepsilon\le c_*\tau$, decreasing $c_*>0$ as needed. In (1) we first consider $\sigma$ close to one. The constant $c_*$ may depend on $\sigma$ when $H_*=h$ or $H_{f_0}=h$. In (2) we work on $1<\sigma\le2$, with uniform constants.

\medskip\noindent\emph{The initial gradient bound.}
   
It remains to prove \eqref{eq:global-log} in (1) for $b=0$ and signed errors. On $\{u\ge1\}$ we then have
    $$f(x,u)\le\Lambda F_0(1)u^{\Lambda-1}+|E|u^d$$
by \eqref{upper}. Since $E\in L^n_{\rm loc}$, Lemma~\ref{lem:flux}
applies. We estimate $\ell=\inf_M u$ also when $b\ge0$.
Fix $r$ as in Lemma~\ref{lem:overlap} with $8r\le\sqrt{t_0}$.
Use the test for \eqref{eq:median-strip}, writing $a<s$ for the
two heights, $\Delta=s-m$ and $I=F_0(s)-F_0(a)$. It gives
\[
 \fint_{2B}\left[f(x,u)H(u)+
 I^{-1}\mathbf1_{\{a<u<s\}}f_0(u)|\nabla u|^p\right]
 \le C r^{-p}\Delta^d=:L .
\]
We have $f_0(u)\le f(x,u)+|E|u^d$ and $H=0$ above $s$.
Poincar\'e and H\"older applied to $H(u)^2$ now tells us that
    \[
    1\le C r I^{-\alpha} L^{1/p}
    \left(\fint_{2B} f_0(u)H(u)^{1/\alpha}\right)^\alpha
    \le C r I^{-\alpha}L^{1/p}(L+C_r\varepsilon s^d)^\alpha .
    \]
Indeed $\fint_{2B}|E|\le C_r\varepsilon$ by doubling. Raising to the power $1/\alpha$ and using $r^{p/d}L^{1/d}=C\Delta$ we can derive
$$I\le C\Delta(L+C_r\varepsilon s^d).$$ 
With the medians of Lemma~\ref{lem:overlap} we take $s=s_i$ and let $a\downarrow s_{i+1}$.
For each nonzero increment $\Delta=s_i-m_{i+7}\le C(m_i-m_{i+7})$, independently of the
error, since $u$ is $p$-superharmonic. Summing and using
$\sum_{i\ge j}(m_i-m_{i+7})\le7(m_j-\ell)$ yields
\begin{equation}\label{eq:signedmedian}
F_0(s_j)-F_0(\ell)\le C_r\big[(m_j-\ell)^p+\varepsilon s_j^d(m_j-\ell)\big].
\end{equation}
If $\ell>0$, Lemma~\ref{lem:flux} excludes an interior minimum, so $s_j\ge m_j>\ell$. Divide by $s_j-\ell$ and let $j\to\infty$.
We obtain $V(\ell)\le C_r\varepsilon$, proving the assertion about $K$.

When $H_{f_0}\le h$, \eqref{eq:phasebound} gives $F_0(s)\le Cs^p$
for all $s>0$. Otherwise $H_*\le h$ and \eqref{eq:boundedtest}
give this bound first near zero and then, by continuity, on $(0,K]$.
In particular $F_0(\ell)\le C\ell^p$. From $s_0\le Cm_0$ and
\eqref{eq:signedmedian} we get $F_0(m_0)\le Cm_0^p$. For $b=0$ we
can now argue as in the proof of \eqref{entireest} on rescaling by
$r$, with $P=r^p|E|$. Lemma~\ref{lem:level} bounds the rescaled
solution and its primitive, and \eqref{eq:grad-endpoint} gives
\eqref{eq:global-log}.

\medskip\noindent\emph{A criterion at contact.}
For a trial function $\psi(v)$ as in Lemma~\ref{lem:diff} put $P=Y-\psi$, and define
    \begin{align}
        L(Y)&=(1+2/h)S-V-Y^\alpha\mathcal B(Y^{1/p}),\notag\\
        \mathcal C(Y)&=\mathcal R-hY^{2\alpha}-\tfrac h2 L(Y)_-^2 .
        \label{eq:cost}
    \end{align}
When $b=0$ we omit the squared negative part here and in \eqref{eq:contact} below. By \eqref{eq:gain},
$$\widehat{\mathcal R}-hY^{2\alpha}\ge\mathcal C(Y)+D^2/(2h).$$
For a model profile $\psi=w^p$, \eqref{sc:algebra} yields
    \begin{equation}\label{eq:contact}
        \frac{\mathcal C(\psi)}{w^{2d}}
        =G_r+\frac{G^2}{h}-h
        -\frac h2\left[(1+2/h)G-\frac{V}{w^d}-\mathcal B(w)\right]_-^2 .
    \end{equation}

Suppose $P\le0$ on $M$. At $o\in M$ choose $0<R\le1$ and $0<\eta\le C_1R$. Put $q=R^{1/d}$ and $r=\beta R$ for a fixed sufficiently small $\beta>0$. Suppose $t\le C_0q$ on $B_{2r}(o)$. On $B_r(o)$ wherever $\psi\le(C_0^p+1)q^p$, assume
    \begin{equation}\label{eq:contact-test}
        \psi\ge c_0q^p,\quad
        |\psi'|+|a|+q^p|a'|+V\le C_1,\qquad
        \mathcal C(\psi)\ge c_0\eta/R.
    \end{equation}
Then
    \begin{equation}\label{eq:contact-gap}
        P(o)\le q[-c\eta+C(Rk+\varepsilon)] .
    \end{equation}
On $P>-m q^p$ with $m=c'\eta/R$ small we have
$$\psi\le(C_0^p+1)q^p,\quad Y\asymp q^p\quad \mbox{and} \quad |S|\le C.$$
At fixed height the function $y\mapsto\mathcal C(q^p y)$ is uniformly Lipschitz between $Y/q^p$ and $\psi/q^p$.
Indeed $y$ stays in a compact subinterval of $(0,\infty)$,
and $a'$ in $\mathcal R$ occurs with the factor $q^p y$.
Hence $\mathcal C(Y)\ge c_0\eta/(2R)$. Since $t^{2d}\asymp R^2$,
\eqref{eq:strip} holds at radius $r=\beta R$ with
$\ell=c''\beta^2\eta/R$. Choose $c'$ after $\beta$ so that
$m\le c\min(1,\ell)$. Now \eqref{eq:stripres} gives
\[
 P(o)\le q^p[-c'\eta/R+C(k+\varepsilon/R)].
\]
This is \eqref{eq:contact-gap}, since $q^d=R$ and $q^p=Rq$.

We use the method of continuation in a family of comparison
functions, as in Andrews and Xiong
\cite[proof of Theorem~13 of the preprint]{AndrewsXiong}.
In the radial case we vary the central value, following Sun
\cite[proof of Theorem~3.2]{SunComparison}. Here the strict
inequality needed for continuation follows from \eqref{eq:contact-gap}.
Indeed, suppose that $\eta$ and the constants in \eqref{eq:contact-test}
are independent of both the point and the parameter. If
$k+\varepsilon\le c\eta$ with $c$ sufficiently small, then
$P\le0$ implies $\sup_M P<0$, since $R\ge\eta/C_1$. Thus the set of
parameters for which $P\le0$ is open and closed whenever
$\min\{\psi,L_*^p+1\}$ depends continuously on the parameter in
the uniform norm on the range of $v$. We only need this on compact
parameter intervals. At an endpoint we can pass to a pointwise limit.

    \medskip\noindent\emph{The speed bound and constant damping.}
    Under \eqref{eq:b} we use
    \begin{equation}\label{eq:speed}
        (1+2/h)G-f_0(s)/W^d\ge c_b .
    \end{equation}
    For an entire constant damping profile with $G\ge h$,
    $W^d\ge f_0/G$ by monotonicity. Indeed if $W^d<f_0/G$ at some
    height, the equation $d\,\mathrm dW/\mathrm ds=G-f_0/W^d$
    forces a zero at a larger height. This proves \eqref{eq:speed}
    with $c_b=2$.

    For the radial damping $G=hc$, $c=\sigma\coth(\sigma r)$,
put $k_1=\sqrt{c^2-\sigma^2}$ and $J'/J=G$. We have
$(hc+k_1)'+(hc+k_1)k_1=(h-1)k_1(c-k_1)\ge0$.
Thus $(J/(hc+k_1))'\le J$. Integrating the radial equation
and using the monotonicity of $f_0$, we obtain
    \[
    W^d\ge f_0(s)J^{-1}\int_0^r J
    \ge f_0(s)/(hc+k_1),\qquad 2c-k_1\ge\sqrt3\,\sigma .
    \]
The last inequality follows from
$(2c-k_1)^2-3\sigma^2=(c-2k_1)^2$.
This proves \eqref{eq:speed} for $\sigma\ge1$ and $c_b=\sqrt3$.

In (2), $V(s)=s^{-d}f_0(s)$ is nondecreasing. Hence
$pF_0(s)/s^p=\int_0^1 p z^d V(sz)\,\mathrm dz\uparrow\sup V$.
Replacing $v$ by $av$ in the quotient on $\mathbb R$ and
letting $a\to\infty$, we obtain by monotone convergence as in
\eqref{eq:critbounds}
    \begin{equation}\label{eq:monocrit}
        H_{f_0}=p(\sup V)^{1/p}.
    \end{equation}
    Thus a mixture with some $q_i>d$ has only radial models,
    and if all $q_i>d$ then small poles are admissible by
    \eqref{eq:localquotient}.

    If $H_{f_0}\le h\sigma$, vary the constant damping $G$ from
    $G_0>2h+pL_*$ down to $h\sigma$. In (1) we need this argument
    only for $H_{f_0}\le h$. By \eqref{eq:phasebound} and
    \eqref{eq:floor}, $V,w_G$ are bounded and $w_G$ is bounded
    away from zero, uniformly as $\sigma\downarrow1$ if $H_{f_0}<h$.
    In (2), $G/p\le w_G\le G/d$ by Lemma~\ref{lem:subphase} and
    \eqref{eq:monocrit}. If \eqref{eq:powerb} is used,
    $\log V(e^v)$ is convex, nondecreasing and bounded above, hence
constant. Thus $w_G$ is the larger root of $(G-dw)w^d=V$ (with the roots counted with multiplicity). Since $\beta_p\le1$ and $dw_G\le G$, we have
$$\mathcal B(w_G)-dw_G\le\max\{\sqrt3,G/n\}<2G/h.$$
In all cases \eqref{eq:contact} gives 
$$\mathcal C(\psi)/w^{2d}\ge h(\sigma^2-1).$$ 
Equation~\eqref{eq:slopemodel} bounds $\psi'$ and $a'$. Thus \eqref{eq:contact-test} holds with $R=1$, $\eta=\tau$. Comparison starts by \eqref{eq:dampinc}, and the continuity after that formula allows continuation to $h\sigma$, taking a pointwise limit if $h\sigma=H_{f_0}$.

\subsection{Radial comparison and the equality case}

\noindent\emph{Bounds for the heights.}
Suppose $H_{f_0}>h\sigma$. In (1) choose $1<\sigma_0\le2$, $C_0>K$ and $R<\infty$ such that
    \[
    h\coth R<h\sigma_0<H_{f_0}(C_0),
    \qquad 1<\sigma\le\sigma_0 .
    \]
For sufficiently small errors $M_0=\sup_M u$ is bounded in terms of the fixed data. Otherwise a sequence with vanishing errors and unbounded suprema attains a fixed value $C>C_0e^{L_*R}$ by connectedness, after passage to a subsequence. At these centers \eqref{eq:global-log} and Lemma~\ref{lem:minflux} imply $m(R)>C_0$ for the limiting minimum. By Lemma~\ref{lem:firstzero}, $H_{f_0}(C_0)\le H_{f_0}(m(R))\le h\coth R$, a contradiction.

In (2), besides \eqref{eq:global-log} we have
    \begin{equation}\label{eq:boundV}
        V(u)\le C .
    \end{equation}
    Indeed $V(u)$ is comparable to its central value on a fixed small
    ball by \eqref{eq:window}. In \eqref{eq:picone} use a cutoff there,
    $b\ge0$ and $\fint|E|\le C\varepsilon$.

    In this case $M_0<\infty$ as well. Otherwise \eqref{eq:ray-lap}
    integrated from radius one, $1\le e^\vartheta\le1+Ck$ and fixed-scale
    doubling imply, uniformly in the center,
    \begin{equation}\label{eq:volume-speed}
        |B_R|\le C e^{(h+Ck)R}|B_1|\qquad (R\ge1).
    \end{equation}
Fix $h+Ck<pa<h+Ck+1$. For every $R$ we can choose a center with
$u(o)>R e^{L_*R}$, so $\inf_{B_R}u\ge R$. Write $r$ for the
distance to this center. A cover by fixed small balls of bounded
overlap gives
\[
 \int_{B_R}|E|e^{-pa r}\le C\varepsilon\int_{B_{R+1}}e^{-pa r}.
\]
The part of the weighted volume with $r>R/2$ is $o(|B_1|)$
by \eqref{eq:volume-speed}. On $B_{R/2}$ the ratio of
$(e^{-ar}-e^{-aR})_+$ to $e^{-ar}$ tends uniformly to one.
Use the former function in \eqref{eq:picone} and divide by
$\int_{B_R}e^{-pa r}\ge e^{-pa}|B_1|$. Since $V(u)\ge V(R)$,
letting $R\to\infty$ gives $\sup V\le a^p+C\varepsilon$.
Now let $pa\downarrow h+Ck$. By \eqref{eq:monocrit},
$H_{f_0}\le h+C(k+\varepsilon)\le h\sigma$, a contradiction.

For the radial equation the coefficient of $(-U')^d$ is
$h\sigma\coth(\sigma r)$. In treating \eqref{eq:powerb} we
shall modify this coefficient only for comparison functions
with a finite first zero.

    Write $G=hc$, $w=-U'/U$, $T=V(U)/w^d$,
    $\theta=2-\beta_p$, $m=h+\theta$ and
    \[
    Z=(\log w^d)'-\theta c=T+dw-mc
    \]
    with derivatives in $r$. For $b=0$ or under \eqref{eq:b} we use
    $c=\sigma\coth(\sigma r)$. The following adjustment is needed only
    in (2) under \eqref{eq:window} and \eqref{eq:powerb}, with
$\log f_0(e^v)$ convex. Starting with $c=\sigma\coth(\sigma r)$, we solve
    \begin{equation}\label{eq:adjust}
        c'=\sigma^2-c^2+\Gamma^2,\qquad
        \Gamma=\big(\sigma\mathcal B(w/\sigma)+T-(h+2)c\big)_+ .
    \end{equation}
By the radial equation, $rT\to n$, $rc\to1$ and $w\to0$
at the pole. Hence $\Gamma=0$ initially. The system is locally
Lipschitz for positive $U,w$ and $c\ge\sigma\coth(\sigma r)$.
    At $t=w$ the normalized linear coefficient in \eqref{eq:gain} is
    \begin{equation}\label{eq:adjust-sign}
        (h+2)c-T-\mathcal B(w)\ge-\Gamma-\sqrt3(1-\sigma)_+ .
    \end{equation}
For $\sigma\ge1$, we have $G'+G^2/h=h(\sigma^2+\Gamma^2)$. Thus \eqref{eq:contact} gives
    \begin{equation}\label{eq:adjust-gain}
        \mathcal C(\psi)/w^{2d}\ge h(\sigma^2-1)+h\Gamma^2/2 .
    \end{equation}

For $k_1=\sqrt{c^2-\sigma^2}$ we have $k_1'\ge-ck_1$, hence, we have
$$(hc+k_1)'+(hc+k_1)k_1\ge(h-1)(c-k_1)k_1\ge0.$$
As in the proof of \eqref{eq:speed}, this gives $T\le hc+k_1$ and
    \[
    (h+2)c-T\ge2c-k_1\ge\max(c,\sqrt3\,\sigma).
    \]
If $\Gamma>0$, either $dw+\beta_p\sigma$ or $(h+2)dw/m$ exceeds this maximum, so $w\ge c_0 c$ for some $c_0>0$. Also $Z>0$, since otherwise $dw\le mc$ and $(h+2)c-T\ge dw+\beta_p c$ exclude both alternatives.

\begin{lemma}\label{lem:no-return}
Assume \eqref{eq:window} and convexity of $\log f_0(e^v)$. Consider either $c=\sigma\coth(\sigma r)$ or \eqref{eq:adjust}. If $Z$ is positive at some radius, then it remains positive, $U$ has a finite zero, and
\begin{equation}\label{eq:after}
(wU^{\theta/m})'\ge0
\end{equation}
thereafter. In particular \eqref{eq:adjust} leaves every admissible profile unchanged.
\end{lemma}

\begin{proof}
Let $\gamma$ denote the logarithmic derivative of $V$ at $U$.
Since $\log V(e^v)$ is convex and nondecreasing, $\gamma$ is
nonnegative and nonincreasing along the profile. At a corner we
take the derivative from the side under consideration. With
$\Gamma=0$ in the unmodified equation, we have
$T'/T=-Z-\theta c-\gamma w$ and
        \[
        Z'=cw(p\theta-\gamma T/c)-mcP(c)+(w-T-\theta c)Z-m\Gamma^2,
        \qquad P(c)=(\theta-1)c+\sigma^2/c .
        \]
Suppose a component $(r_1,r_2)$ of $\{Z>0\}$ ends at $Z(r_2)=0$. Here $T/c$ strictly decreases since $c'/c\ge-c$ and $\theta\ge1$. If $r_1>0$, then $\Gamma=0$ at each endpoint and the interior derivatives imply that
        \[
        \frac w{P(c)}(p\theta-\gamma T/c)
        \quad\text{is at least }m\text{ at }r_1
        \quad\text{and at most }m\text{ at }r_2 .
        \]
The factor $p\theta-\gamma T/c$ is nondecreasing and starts
positive. We show that $w/P(c)$ has strictly larger value at $r_2$.
Write $c_i=c(r_i)$ and similarly for $T,w$. If $c_2\ge c_1$, use
$dw_i/c_i=m-T_i/c_i$ and the decrease of $P(c)/c$ in $c$.
If $c_2<c_1$, put $\xi=1-\sigma^2/c^2$. Then
        \[
        -cP'(c)/P(c)=(\beta_p-\xi)/(\theta-\xi)\le\theta/(d\xi),
        \qquad
        (\log(w k_1^{\theta/d}))'\ge Z/d>0.
        \]
For the first inequality use the definition of $\beta_p$ to write
\[
 \theta(\theta-\xi)-d\xi(\beta_p-\xi)=
 \begin{cases}
 (1-\xi)(1-d\xi),&0<d\le1,\\
 (\theta-\sqrt d\,\xi)^2,&d>1 .
 \end{cases}
\]
Both expressions are nonnegative for $0<\xi<1$.
Thus $P(c)k_1^{\theta/d}$ is nondecreasing in $c$, whereas
$wk_1^{\theta/d}$ strictly increases in $r$. Division gives the
desired strict inequality, a contradiction.

If $r_1=0$, the limit $rZ\to1-\theta$ forces $\theta=1$ and
$d\le1$. Now $w/P=wc/\sigma^2$ increases since $w'/w>c/d$
and $c'/c\ge-c$. The endpoint bound at $r_2$ therefore holds
throughout, including where $p\theta-\gamma T/c\le0$.
Thus $Z'\le(w-T-c)Z$. Since $r(w-T-c)\to-n-1$,
$(rZ)'<0$ near zero, contrary to $rZ\to0$ and $Z>0$.

Finally $dw'/w\ge\max(\theta c,dw-hc)\ge\theta dw/m$
on $\{Z>0\}$. This gives \eqref{eq:after}. Consequently
$(U^{\theta/m})'=-(\theta/m)wU^{\theta/m}$ stays below a
negative constant. The endpoint is finite. If $U$ had a positive
limit there, $\alpha|U'|^p\le F_0(U(0))$, the increase of $w$
and $mc<T+dw$ would bound $w,1/w,c$ and allow continuation.
\end{proof}

\medskip\noindent\emph{Starting the comparison.}
For $B>\max\{A_\sigma,M_0\}$ the unmodified radial solution has
a finite first zero. Under the alternative hypothesis
\eqref{eq:powerb} in (2) we use \eqref{eq:adjust} instead.
Lemma~\ref{lem:no-return} gives the same conclusion in this case.
To start the comparison we must estimate the speed at bounded
heights as $B\to\infty$ (cf.\ Sun \cite[Lemma~3.8]{SunComparison}).

In (1) fix $d<q_0<p^*-1$ and continue $f_0$ above $C_1>C_0$ by
$f_0(C_1)(s/C_1)^{q_0}$. Integration gives \eqref{upper} with
$\max(\Lambda,q_0+1)$, and monotonicity is preserved when required.
For either reaction an admissible pole above $C_0$ reaches $C_0$
at a radius $r$ satisfying
\[
 h\sigma\coth(\sigma r)\ge H_{f_0}(C_0)>h\sigma_0
\]
by Lemma~\ref{lem:firstzero} after rescaling. This bounds $r$
uniformly in $1\le\sigma\le\sigma_0$. The logarithmic gradient
bound \eqref{entireest} on the space form then bounds the pole
independently of $C_1$. We choose $C_1$ larger than this bound
and the bound for $M_0$. Neither the admissible poles nor the
reaction along $u$ have changed.

In either case $\liminf_{s\to\infty}pV(s)^{1/p}>h\sigma$,
by construction or \eqref{eq:monocrit}. Let $W_B$ be the speed
of the unmodified radial solution of central value $B$. We
claim that $W_B(0)\to\infty$ as $B\to\infty$. Otherwise, along
a sequence with $W_B(0)$ bounded, the radius at each fixed height
tends to infinity by the argument following \eqref{eq:absheight}.
Choose $l_1$ and $\delta>0$ with $pV^{1/p}\ge h\sigma+2\delta$
above $l_1$. For fixed $l_2>l_1$ we eventually have
$G\le h\sigma+\delta$ below $l_2$. Thus
    \[
    W_B(l_1)\le W_B(0)+(h\sigma+\delta)l_1/d,\qquad
    d\,\frac{\mathrm dw}{\mathrm d\log s}
    \le G-pV^{1/p}\le-\delta\quad(l_1\le s\le l_2).
    \]
These inequalities would give $d w(l_1)\ge\delta\log(l_2/l_1)$
with the left side bounded independently of $l_2$. This is impossible.
In (1) the same argument works along any sequence in $[1,\sigma_0]$,
by rescaling to curvature $-1$. Since
$\alpha W_B(s)^p\ge\alpha W_B(0)^p-F_0(s)$, the logarithmic
slopes tend uniformly to infinity on every $(0,s_0]$.

Suppose instead that an adjusted slope stays bounded at some
$s\le s_0$ as $B\to\infty$. At the first change of damping,
say at height $l\ge s$, we have
$c_0\sigma\le w(l)\le w(s)(s/l)^{\theta/m}$ by \eqref{eq:after}.
Thus both $l$ and $w(l)$ are bounded. Up to this point the
solution agrees with the unmodified one, a contradiction.
For fixed $B$, $w\to\infty$ as $s\downarrow0$, locally uniformly
in $B$. Indeed, for the unmodified equation $W_B(0)$ is
positive and continuous in $B$. After the first change of
coefficient, $w$ increases to infinity by \eqref{eq:after}.
Choose a small height at which the modified slope is large
and below which all the unmodified slopes are large. Continuous
dependence at this height and monotonicity after the change
give the same conclusion for nearby central values.

    We can therefore start with a fixed large $B_0$ in (1), and
    with a sufficiently large $B_0$ for each solution in (2).

\medskip\noindent\emph{Bounds for the trial slopes.}
Put $x=\log(B/s)$ at $s=U(r)$ and write $\psi=w^p$, $a=G w^d$, with primes in $v=\log s$ for $\psi,a$. In (1) choose $s_0>0$ with $H_{f_0}(s_0)<h\sigma$. Take $H_{f_0}(s_0)<h$ if $H_*<h$. Then $A_\sigma\ge s_0$ by Proposition~\ref{prop:models}. For
    $s\le s_0$ the phase of every trial profile dominates the
    largest phase on $[0,s_0]$ for constant damping $h\sigma$.
    Indeed the former starts at zero height with strictly positive
    speed and has damping at least $h\sigma$, so \eqref{height-order}
    precludes a crossing. By \eqref{eq:floor} with the tests restricted
    to heights at most $s_0$,
    \begin{equation}\label{eq:floor-rad}
        w^p\ge\big((h\sigma)^p-H_{f_0}(s_0)^p\big)/d^p .
    \end{equation}
Also $V$ is bounded there by \eqref{upper} and \eqref{eq:phasebound}. For $x\ge x_0>0$ and $B\le B_0$, the energy inequality gives
    $$r\ge B(1-e^{-x_0})(\alpha/F_0(B_0))^{1/p}.$$
When $s\ge s_0$, also $w$ is bounded below by compactness and continuous dependence. These bounds are uniform in (1) if $H_*<h$.
In (1), $V(B)$ lies in a compact positive interval. In (2), $V(B)\ge(h\sigma/p)^p$ by \eqref{eq:localquotient} and Proposition~\ref{prop:models}, and $V(B)\le C$ if $x\le1$ at some height of $u$, by \eqref{eq:window} and \eqref{eq:boundV}.

Under these bounds on $V(B)$ we have uniformly near zero
    \begin{equation}\label{eq:topexp}
        (w^d/r,\alpha\psi/x,a/h,-\alpha\psi',xa')
        =\tfrac{V(B)}n(1,1,1,1,0)+o(1),\qquad r\asymp x^\alpha .
    \end{equation}
Normalize $B=1$. Until the coefficient changes, integrating the
radial equation gives $-U'=O(r^{1/d})$ and then
$w^d/r=V(1)/n+o(1)$, by uniform continuity in (1) and
\eqref{eq:window} in (2). In particular $rT\to n$ uniformly.
As $h+2=n+1$, the positive part in \eqref{eq:adjust} vanishes
on a uniform initial interval. Integrate $\mathrm dx/\mathrm dr=w$ and use
$\alpha\psi'=a-d\psi-V$ and $a'=G\alpha\psi'/w-G_r w^{p-2}$
in $v$. The leading terms in $a'$ cancel.

    We verify the remaining bounds for (2). If at height
$s$ of an unmodified solution we have $w(s)+V(s)\le L$, we normalize $s=1$.
    Then $\frac{\mathrm d}{\mathrm dr}(-U')^d\le L$ beyond $r(s)$,
    so the profile stays positive a further distance $c(L)>0$.
    By \eqref{localest} on fixed small balls up to $r(s)$,
    \[
    \sup_{s\le l\le B} w(l)\le C(L),\qquad
    r(l)\ge C(L)^{-1}\log(B/l).
    \]
    Here and below $w(l)$ denotes the slope at height $l$.
    At values $s$ of $u$ with $x\ge x_0>0$ and $w$ bounded above,
    \begin{equation}\label{eq:away-pole}
        r,w\ge c(x_0)>0,\qquad |G|+|G_r|\le C(x_0).
    \end{equation}
Indeed, for $r\ge c(x_0)$ we integrate the radial equation
over an interval of fixed length ending at $r$ to obtain
$V(s)\le C(x_0)w^d$. If $w$ were small, then $V(U)\le V(s)$
at larger radii, and the equation
$$\frac{\mathrm d}{\mathrm dr}w^d=V(U)+(dw-G)w^d$$
would prevent a crossing of $h/(4d)$, contrary to a finite zero. After the first change of damping $w\ge c_0\sigma$ increases and $mc\le T+dw$
bounds $c$ by \eqref{eq:boundV}, hence also $1/r$ and $|G_r|$.

\medskip\noindent\textit{Separation from the pole.}
Suppose $V(B)\le C$ as above and $t\le w$ along $u$. Then $z=U^{-1}(u)$ is $1$-Lipschitz. We claim
    \begin{equation}\label{eq:sep-vertex}
        \inf z\ge c_0\tau .
    \end{equation}
Divide heights by $B$ and sources by $B^d$ so that $B=1$. For some fixed small $R>0$ we have $G=h\sigma\coth(\sigma r)$ on $(0,3R]$. For $\omega=(-U')^d$, \eqref{eq:topexp} implies
$$\omega'=f_0(U)-G\omega=V(1)/n+o(1),$$ 
so $c\le\omega'\le C$. Let $a=z(o)<R$ and normalize $\mu$ by $|B_1(o)|$. Use the conformal metric of \eqref{eq:ray-lap} with distance $r$ to $o$,
balls $\widetilde B_t$ and measure $\mathrm d\widetilde\mu=e^{2\vartheta}\mathrm d\mu$. Write $\mathrm dS$ for weighted area on $r=t$ and $S(t)$ for its mass. In distributions off $o$,
    \begin{equation}\label{eq:area-near}
        \widetilde\Delta_\varphi r\le H_k(r),\qquad S'\le H_k S,\qquad
        H_k(r)=(h+C_0k)\coth r .
    \end{equation}
Set 
$$\mathcal D=\omega(r)(H_k-\widetilde\Delta_\varphi r)\,\mathrm d\widetilde\mu\ge0,$$ 
including the singular measure on the cut locus. For almost every $t<2R$ in (2) we have
    \begin{align}
        &\mathcal D(\widetilde B_t)+\int_{\widetilde B_t}b(x,u)\,\mathrm d\mu
        +c\tau\int_{\widetilde B_t}r^2\,\mathrm d\widetilde\mu \notag\\
        &\qquad+\int_{r=t}\big(\omega(t)-\omega(z)
        |\widetilde\nabla z|^{p-2}\partial_r z\big)\,\mathrm dS
        \le C(a+k+\varepsilon+kS(t)). \label{eq:sep-flux}
    \end{align}
Indeed the divergence of $\omega(r)\widetilde\nabla r$ gives
    \[
    \int_{\widetilde B_t} f_0(U(r))\,\mathrm d\widetilde\mu
    =\omega(t)S(t)+\mathcal D(\widetilde B_t)
    +\int_{\widetilde B_t}(G-H_k)\omega\,\mathrm d\widetilde\mu .
    \]
There is no atom at $o$, since $\omega(r)=O(r)$.
As $\partial_\sigma(\sigma\coth(\sigma r))\asymp r$, we have
$$(G-H_k)\omega\ge c\tau r^2-Ck.$$ 
Testing the equation for $u$ with radial cutoffs gives
\[
 \int_{\widetilde B_t}\big(f_0(u)+b(x,u)+E u^d\big)\,\mathrm d\mu
 =\int_{r=t}e^{(p-2)\vartheta}\omega(z)
 |\widetilde\nabla z|^{p-2}\partial_r z\,\mathrm dS .
\]
The factor on the right comes from the norm of the gradient, since $\mathrm d\widetilde\mu=e^{2\vartheta}\mathrm d\mu$.
Now $z\le r+a$, so, by \eqref{eq:window} 
$$f_0(u)\ge f_0(U(r))-Ca.$$
Subtract the two identities and use $\vartheta=O(k)$ and $\int_{\widetilde B_t}|E|\,\mathrm d\mu\le C\varepsilon$ to obtain \eqref{eq:sep-flux}.

In (1), $f_0$ need only be continuous. We show that, for $R<t<2R$, the right side of \eqref{eq:sep-flux} requires at most the additional term
    \[
    C\delta\left(\mathcal D(\widetilde B_t)+\int_{r=t}(t+a-z)\,\mathrm dS\right),\qquad \delta=\operatorname{osc}_{[0,3R]}f_0(U).
    \]
The normalization $B=1$ is understood here. After subtraction of its minimum write $g(r)=f_0(U(r))-\min_{[0,3R]}f_0(U)$. On $a<r<t$ set
    \[
    F=\delta a+\int_z^r g(l)\,\mathrm dl,\qquad 0\le F\le\delta(r+2a-z),\qquad F\le2\delta r .
    \]
Since $\partial_r z\le1$, $g(r)-g(z)\le\partial_r F$. Integration by parts on this annulus gives
    \[
    \int_{a<r<t}\partial_r F\,\mathrm d\widetilde\mu
    \le\int_{r=t} F\,\mathrm dS
    +\int_{a<r<t}\frac F{\omega(r)}\,\mathrm d\mathcal D .
    \]
The inner boundary term is nonpositive and $H_kF\ge0$. We may
take inner radii decreasing to $a$. To estimate the omitted ball
choose a point at distance one from $o$ in the conformal metric.
The ball $\widetilde B_a$ lies between the spheres of radii $1-a$
and $1+a$ about this point. We make the conformal change on a
ball containing these annuli and the minimizing segments.
By \eqref{eq:area-near} about the new center, the areas at these
radii are bounded by a constant times their average on $[1/2,3/4]$,
which is bounded by doubling. Thus
$\widetilde\mu(\widetilde B_a)\le Ca$. Since $\omega(r)\ge cr$
and $S(t)\le C_R$ for $R<t<2R$, we obtain
    \[
    \int_{\widetilde B_t}\!\big(f_0(U(r))-f_0(u)\big)\,\mathrm d\widetilde\mu
    \le C_R a+C\delta\left(\mathcal D(\widetilde B_t)
    +\int_{r=t}(t+a-z)\,\mathrm dS\right).
    \]
    Here $C$ is independent of $R$. The boundary integrand in
    \eqref{eq:sep-flux} is at least $c(t+a-z)-Ca$ since
    $|\widetilde\nabla z|\le1$. In (1) we first fix $R$ small enough
    to absorb both terms with $\delta$, by uniform continuity.
    A ball of radius $R/8$ centered at distance $3R/4$ from $o$
    has measure bounded below by doubling. Consequently
    $\tau\le C_R(a+k+\varepsilon)$ in both cases, proving
    \eqref{eq:sep-vertex} if $k+\varepsilon\le c_*\tau$.

    \medskip\noindent\textit{Comparison near and away from the pole.}
    Let $\chi$ be a smooth cutoff equal to one on $[0,x_0]$ and
    vanishing for $x\ge2x_0$, $0\le\chi\le1$. Set
    \[
    \zeta=-\lambda\tau x^{1/p}\chi(x),\quad
    \bar\psi=\psi+\zeta,\quad \bar a=a+\alpha\zeta'+d\zeta,\quad
    P=Y-\bar\psi,\quad S=dP+\bar a .
    \]
    We choose $x_0<1/2$ small, then $\lambda>0$ small. Assume
    $P\le0$ throughout $M$. Where $\zeta\ne0$ we have $V(B)\le C$
    and $z=U^{-1}(u)\ge c_0\tau$ by \eqref{eq:sep-vertex}, so
    $\bar\psi\ge\psi/2$ by \eqref{eq:topexp}.

    Let $\overline{\mathcal C}$ denote \eqref{eq:cost} for $\bar\psi$.
    We claim that
    \begin{equation}\label{eq:singular-gain}
        \overline{\mathcal C}(\bar\psi)
        \ge c\lambda\tau x^{-\alpha}\qquad(x\le x_0).
    \end{equation}

    Before correction, at $Y=\psi$ and $D=0$ we have
    $\mathcal R-h\psi^{2\alpha}=h(\sigma^2-1)\psi^{2\alpha}$
    by \eqref{sc:algebra}.
    The correction decreases $Y$ and changes $\mathcal R$ by
    \[
    \alpha\big((1+2/h)a+\alpha\psi'\big)\zeta'
    -\alpha\psi\zeta''-a'\zeta+O(x|\zeta'|+|\zeta'|^2)
    =\big(\alpha h V(B)/n+o(1)+O(\lambda)\big)\zeta' .
    \]
    Here we expanded $\bar a\alpha\bar\psi'+\bar a^2/h-\bar a'\bar\psi$
    using \eqref{eq:topexp},
    $\zeta'=\lambda\tau x^{-\alpha}/p\le C\lambda$,
    $\zeta''=\alpha\zeta'/x$ and $\zeta=-px\zeta'$.

    The coefficient of $D$ in \eqref{eq:gain} is
    $V(B)/n+o(1)+O(\lambda)>0$ when present. This proves
    \eqref{eq:singular-gain}. For $x\ge x_0/4$ and $\bar\psi$
    bounded above, $w$ is bounded above and away from zero by
    \eqref{eq:floor-rad}, \eqref{eq:away-pole} and the compact
    height estimates. The coefficients in \eqref{eq:contact-test}
    are bounded there by the profile equation. Before correction
    $\mathcal C(\psi)\ge h(\sigma^2-1)w^{2d}$ by \eqref{eq:contact},
    \eqref{eq:speed} and \eqref{eq:adjust-gain}. Since
    $\|\zeta\|_{C^2}\le C_{x_0}\lambda\tau$ in this region, we have
    $\overline{\mathcal C}(\bar\psi)\ge c\tau$ for small $\lambda$.

    Take $R=z(o)$ if $x(o)<x_0/2$ and $R=1$ otherwise.
    On $B_{2\beta R}(o)$ for small fixed $\beta$, in the first case
    $z\asymp R$, $x\asymp R^{1/\alpha}$, $x\le x_0$ and
    $t\le w\le Cq$ with $q=R^{1/d}$. Also
    $\bar\psi\asymp q^p$ and $x|\bar a'|\le C$ by
    \eqref{eq:topexp} and $x|\zeta''|\le C\lambda$.
    In the second case $x\ge x_0/4$ by \eqref{eq:global-log}.
In the first case $x^{-\alpha}\asymp R^{-1}$ and
$R\ge c_0\tau$. Thus \eqref{eq:singular-gain} gives precisely
the last bound in \eqref{eq:contact-test} with $\eta=\lambda\tau$.
The same test applies in the second case with $R=q=1$.
By \eqref{eq:contact-gap},
\[
 Y(o)-\bar\psi(v(o))\le q[-c\lambda\tau+C(Rk+\varepsilon)]
 \le -\tfrac c2 q\lambda\tau .
\]
Here we fix $c_*$ last, so that $k+\varepsilon\le c_*\tau$
suffices in both cases. The gap is uniform in $o$ for fixed $\tau$.

Start at $B_0>eM_0$ sufficiently large, so that $\zeta=0$ along
$u$ and $P\le0$. On $\max(A_\sigma,M_0)<B\le B_0$ this inequality is
closed by pointwise continuity. It is open by the uniform gap,
continuous dependence on compact height intervals and uniform
divergence of the slopes at zero height. If $M_0\ge A_\sigma$,
we can let $B\downarrow M_0$ and choose $u(o)\to M_0$.
Then $x(o)\to0$ and $V(B)$ is bounded, so \eqref{eq:topexp}
gives $z(o)\to0$, contrary to \eqref{eq:sep-vertex}.
Hence $M_0<A_\sigma$. Let $B\downarrow A_\sigma$.
Since $\zeta\le0$ and the limiting admissible profile is unchanged
by Lemma~\ref{lem:no-return}, we get \eqref{eq:unified}.
    In (1) the constants in the radial argument are uniform for
    $H_*<h<H_{f_0}$, since $s_0$ in \eqref{eq:floor-rad} can be
    fixed with $H_{f_0}(s_0)<h$. In (2) the choice of the initial
    $B_0$ does not enter the constants in \eqref{eq:contact-gap}.

    \medskip\noindent\emph{Passage to the limit and rigidity.}
    For the exact data we have $H_*\le h$ as observed above, and
    may take $K=u(o)$ at any point. Apply \eqref{eq:unified} for
    $\sigma\downarrow1$. We justify the convergence of the selected
    models without assuming Theorem~\ref{comparison}.

    If $H_{f_0}\le h$, convergence follows from the continuity after
    \eqref{eq:dampinc}. Otherwise all $A_\sigma$ near one are
    bounded by the radius argument used to start comparison.
    Every positive subsequential limit is admissible by openness
    of finite zeros, so $\limsup_{\sigma\downarrow1}A_\sigma\le A_1$.
    If $A_1>0$, apply \eqref{eq:unified} to its radial solution on
    $\mathbb H^n$ to obtain the reverse inequality. In particular
    an exact solution forces $A_1>0$, since $u(o)\le A_\sigma$.
    Continuous dependence gives $W_\sigma(s)\to W_1(s)$ for
$0<s\le A_1$, including the pole by \eqref{eq:polemap} after rescaling.
    Thus \eqref{eq:sharp} holds, including for the zero-error case
    in (2), where one uses \eqref{eq:unified} directly.

For $0<\beta<\sigma$ with $A_\beta>0$, multiply the metric of
the model of curvature $-\beta^2$ by $\sigma^2$. Its Ricci
curvature is then bounded below by $-hg$ in the new metric.
The reaction is $\sigma^{-p}f_0$, the actual speed is
$W_\beta/\sigma$ and the comparison speed is $W_\sigma/\sigma$.
The exact bound just proved gives $A_\beta\le A_\sigma$ and
$W_\beta\le W_\sigma$ on the common range. For $A_\beta=0$
there is nothing to compare. Thus in the radial case of (1)
we may use the estimate at $\sigma_0$ for $\sigma_0\le\sigma\le2$,
decreasing $c$ by a factor $\sigma_0-1$ in the linear case.
This proves Theorem~\ref{thm:unified}.\hfill$\square$

    \begin{proof}[Completion of the proofs of Theorems~\ref{comparison}
        and~\ref{stability}]
        For positive error take $\sigma=1+c^{-1}(k+\varepsilon)$ in
        Theorem~\ref{thm:unified}(2), with $k+\varepsilon\le c$.
        It remains to classify equality for the exact bound.

Put $z=U^{-1}(u)$. By \eqref{eq:sharp}, $|\nabla z|\le1$ on
$\{u<A\}$. For $A<\infty$ we follow Sun
\cite[Corollary~3.9]{SunComparison}. On any unit speed geodesic
$\max\{z,\delta\}$, $\delta>0$, is locally constant near
$\{u=A\}$ and locally $1$-Lipschitz elsewhere. Integrating along
minimizing geodesics and letting $\delta\downarrow0$ gives the
same Lipschitz bound for $z$ on $M$. For the corresponding inverse
coordinate for a $p$-Green function see Mari, Rigoli and Setti
\cite[(1.10) of the corrected preprint]{MariRigoliSetti}.

Suppose $u(o)=A$. Then $U^{-1}(m_o(r))=\max_{\overline B_r(o)}z$
is $1$-Lipschitz in $r$, by shortening minimizing geodesics.
Lemmas~\ref{lem:minflux} and~\ref{lem:polecontact} give $m_o=U$.
Hence $u\ge U(\operatorname{dist}(o,\cdot))$, with equality
somewhere on each sufficiently small sphere about $o$. At any
such point inside the injectivity ball the two gradients agree.

Near any regular contact $Y,\psi$ are bounded away from zero.

For \eqref{eq:powerb} the coefficient at contact in \eqref{eq:gain} is nonnegative by \eqref{eq:adjust-sign} and Lemma~\ref{lem:no-return} for a radial profile, and by the constant damping calculation otherwise. For \eqref{eq:b} use \eqref{eq:speed}. Since $G_r+G^2/h=h$, \eqref{sc:algebra}
and local Lipschitz continuity in $Y$ give \eqref{eq:stripweak} with $j=2$ and $\eta=0$. Indeed the coefficient of $D$ is at least $-C|P|$, and
$$D^2/h-C|P|D\ge D^2/(2h)-hC^2P^2/2.$$
By \eqref{eq:stripmean} and continuity, $P=b(x,u)=0$ on a smaller ball. Hence the equality set is open and relatively closed in $\{0<u<A\}$.

On a connected component of equality we have $|\nabla z|=1$. Testing with $\phi/(-U'(z))^d$ gives $\Delta z=G(z)$, so $z$ is smooth. Since $\nabla^2z(\nabla z,\cdot)=0$, Bochner's formula gives
        \[
        0=|\nabla^2z|^2+G'+\operatorname{Ric}(\nabla z,\nabla z)
        \ge G^2/h+G'-h=0,\quad
        \nabla^2z=(G/h)(g-\mathrm dz\otimes\mathrm dz).
        \]
The gradient lines are unit geodesics extending through all regular heights by completeness and relative closedness. The level metrics satisfy $\partial_z g_z=2(G/h)g_z$.

For $G=H$, each descending line ends at $z=0$. Nearby lines have the same endpoint since level patches shrink in length by $\sinh t/\sinh s$ from height $s$ to $t\downarrow0$. By connectedness the endpoint $o$ is common. The Lipschitz bound gives $z=\operatorname{dist}(o,\cdot)$, so the component is also closed in the connected $M\setminus\{o\}$. Each radial geodesic minimizes on every finite interval, and its direction at the endpoint is $\nabla z$. This gives global polar coordinates. The round limit of $g_z/z^2$ at zero fixes $g_z=\sinh^2 z\,g_{\mathbb S^{n-1}}$.

For $G=h$ equality holds on $M$. The complete gradient flow from $N=\{z=0\}$ identifies $g=\mathrm dz^2+e^{2z}g_N$. The closed level $N$ is complete, connected by the product decomposition, and $\operatorname{Ric}_g+hg$ is the pullback of $\operatorname{Ric}_N$. Conversely such products are complete since finite length bounds $z$ and projected length, and $\Delta z=h$ gives the equation for every translate of $U(z)$. In either model $b(x,u(x))=0$ at arbitrarily small positive heights. The spatial bound at $\xi=0$ transfers each such zero to every point at the same height. Since $s^{-q_b}b(x,s)$ is nonincreasing, $b\equiv0$. Conversely, both models attain the bound everywhere when $b=0$.
\end{proof}

We next allow both the manifolds and the reference reactions
to vary. The difficulty is that $f_{0,i}\to f_0$ only on compact
subintervals of $(0,\infty)$.

    \begin{proposition}\label{prop:limrad}
        In Lemma~\ref{lem:minflux} let the limiting reaction satisfy
        \eqref{upper} and $H_{f_0}>h$. Suppose \eqref{eq:b} holds
        for $f_{0,i},b_i$ whenever $b_i\not\equiv0$.
        Then $A>0$ for $f_0$ and
        \begin{equation}\label{eq:radial-stab}
            \sup_{M_i}u_i\le A+o(1),\qquad
            |\nabla u_i|\le W(\min(u_i,A))+o(1)
        \end{equation}
        uniformly on $M_i$, where $W(0)=0$.
    \end{proposition}
    \begin{proof}
We first show that $\limsup_i\sup_{M_i}u_i<\infty$.
If this fails, fix $B>A$, so $R_B<\infty$. By connectedness
we can then choose, along a subsequence, points where
$u_i=C>\max\{\sup_i u_i(o_i),Be^{L_*R_B}\}$ for a fixed $C$.
The limiting minimum at these new centers would satisfy
$m(R_B)>B$ by \eqref{eq:global-log}, contrary to Lemma~\ref{lem:firstzero}.

Discarding finitely many terms and passing to a subsequence, we
may assume $\sup u_i\to a>0$. For $B>\max\{A,a\}$ fix
$a<s_*<B$. We claim that
        \begin{equation}\label{eq:limrad}
            \limsup_i\sup_{M_i}\big(|\nabla u_i|^p-\Psi_B(u_i)\big)\le0 .
        \end{equation}
We use the same continuation in the central value as above
(cf.\ Sun \cite[proof of Theorem~3.2]{SunComparison}). Here we
must keep the heights near a possible contact away from zero.
Extend $f_0$ above a sufficiently large $C_1>B$ as in
Theorem~\ref{thm:unified},
taking $C_1>\sup_i\sup_{M_i}u_i$. This changes neither the
admissible values nor $\Psi_B$. Choose $B_0>B$ so that
$\Psi_{B_0}(s)>L_*^p s^p$ on $[0,s_*]$. All the profiles with
$B\le B'\le B_0$ have finite first zeros. By compactness, for
$\sigma>1$ close to one the phases $\Psi_{B',\sigma}(s)$ are
continuous and positive on $[B,B_0]\times[0,s_*]$, and the
strict inequality at $B_0$ persists.

Fix such a $\sigma$. For large $i$, $\sup u_i<s_*$ and the function
\[
 B'\longmapsto\sup_{M_i}
 \big\{|\nabla u_i|^p-\Psi_{B',\sigma}(u_i)\big\}
\]
is continuous and negative at $B_0$. If it is nonnegative at $B$ along a subsequence, choose a zero $B'_i$ and points $x_i$ where the expression in braces tends to zero. Since $|\nabla u_i|\le L_*u_i$ and the phases have a common positive lower bound, $u_i(x_i)$ stays away from zero. By \eqref{eq:global-log} the same is true on $B_2(x_i)$. On these balls we may therefore use $f_0$ in place of $f_{0,i}$, with error
\[
 E_i+\frac{f_{0,i}(u_i)-f_0(u_i)}{u_i^d}.
\]
The second term tends to zero uniformly. In particular the local
$L^{n,1}$ error in \eqref{eq:contact-gap} tends to zero.

When $b_i\not\equiv0$ along a subsequence, $f_0$ is
nondecreasing, as required in \eqref{eq:speed}. For the uncorrected profiles,
\eqref{eq:contact} and \eqref{eq:speed} imply
$$\mathcal C(\psi)\ge h(\sigma^2-1)w^{2d}.$$ 
The heights on $B_2(x_i)$ range over a compact subinterval of $(0,B)$, so the remaining bounds in \eqref{eq:contact-test} hold uniformly with
$R=1$ and $\eta=\sigma-1$. By the choice of $B'_i$, $P\le0$ on $M_i$. Hence \eqref{eq:contact-gap} now gives
\[
 o(1)=P(x_i)
 =\frac{|\nabla u_i(x_i)|^p-\Psi_{B'_i,\sigma}(u_i(x_i))}
        {u_i(x_i)^p}
 \le -c(\sigma-1)+o(1),
\]
a contradiction. Thus for fixed $\sigma$ the supremum at $B$
is negative for all large $i$. Letting first $i\to\infty$ and
then $\sigma\downarrow1$ proves \eqref{eq:limrad}.

Choose new centers with $u_i(o_i)\to a$ and take a limiting
minimum $m$ as in Lemma~\ref{lem:minflux}. Since
$\min_{[0,s_*]}\Psi_B>0$, \eqref{eq:limrad} implies
$|\nabla(r_B\circ u_i)|\le1+o(1)$. Shortening geodesics as
above shows that $r_B\circ m$ is $1$-Lipschitz. Let
$B\downarrow\max\{A,a\}$. If $a>A$, Lemma~\ref{lem:polecontact}
would make $a$ admissible. Thus $0<a\le A$. Finally let
$B\downarrow A$ in \eqref{eq:limrad}. For any sequence of points
whose heights have a positive limit we use continuous dependence,
including zero speed at the pole. If the heights tend to zero,
we use \eqref{eq:global-log}. These two cases give the uniform
estimate \eqref{eq:radial-stab}.
    \end{proof}

    There are positive entire solutions with $b>0$ in both cases.
    Take a radial solution $u$ of $-\Delta_p u=C u^d$ on $\mathbb H^n$ with
    $0<C<(h/p)^p$. Its logarithmic slope stays below the smaller
    root $y$ in \eqref{eq:roots}, since at a first contact the
    derivative of its $d$th power would be
    $C-(h\coth r-dy)y^d<0$. Take $C$ small enough that $dy<\sqrt3$.
    For $d\le q<p^*-1$ put
    \[
    f_0(s)=a s^q,\qquad b(x,s)=Cu(x)^d-au(x)^q ,
    \]
    where $a>0$ is so small that $aq u(o)^{q-d}<dC$ at the center $o$.
    Then $b>0$ and $|\nabla_x\log b|\le d|\nabla\log u|<\sqrt3$.
    For $q>d$ amplitude scaling gives $H_{f_0}=\infty$.
    For $q=d$ we have $H_{f_0}=pa^{1/p}<h$.

    \begin{example}\label{ex:radial-constant}
        The spatial constant $2$ for the Busemann model cannot be used
        in general for the radial model. There is an $L<2$ such that for
        every $p\ge2$ and arbitrarily small $\epsilon>0$ the comparison
        fails on $\mathbb H^2$ for
        \[
        f_0(s)=\min\{(s/S)^m,1\},\qquad b(x,s)=\epsilon e^{-Lr},
        \qquad r=\operatorname{dist}(o,x),
        \]
        for suitable $S>0$ and $m>p-1$. The failure occurs at an
        interior height of the selected profile. We use $p\ge2$ so
        that $p^*=\infty$ and $sf_0(s)\le(m+1)F_0(s)$ is subcritical
        for arbitrarily large $m$.
    \end{example}

    \begin{proof}
        Put $J=\sinh r$, $I=\cosh r-1$ and
        $B(r)=\int_0^r J(t)e^{-Lt}\,\mathrm dt$, with $1<L\le2$.
        Above $S$ the radial speeds for $f_0$ and $f_0+b$ are
        \[
        v=(I/J)^{1/d}=\tanh^{1/d}(r/2),\qquad
        v_\epsilon=((I+\epsilon B)/J)^{1/d}.
        \]
If we set $f_0=0$ for $r>t$ in the second equation, the
decrease in the value of the solution from $t$ to infinity is
        \[
        P_\epsilon(t)=\int_t^\infty
        \left(\frac{I(t)+\epsilon B(s)}{J(s)}\right)^{1/d}
        \,\mathrm ds .
        \]
        The function $P_0$ increases strictly from zero to $d$.
        Indeed $P_0(t)=v(t)\int_0^\infty(J(t)/J(t+s))^{1/d}\,\mathrm ds$
        and both factors increase. At infinity
        \[
        P_0'(t)\sim 2e^{-t},\qquad
        \left.\partial_\epsilon P_\epsilon(t)\right|_0
        \sim 2B(\infty)e^{-t}.
        \]
        For the first formula the integral is $d+O(e^{-2t})$ with
        derivative $O(e^{-2t})$, by the exponential formula for $\sinh$.
        For the second, bound $B(s)$ between $B(t)$ and $B(\infty)$
        after differentiation under the integral.

        Fix $t$ large, then $\epsilon>0$ small. Choose
        \[
        S=P_\epsilon(t)+\epsilon^2=P_0(R).
        \]
        A radial solution for $f_0$ starting above $S$ reaches $S$ in
        finite time since $v\to1$. For an admissible solution this
        happens by radius $R$, since the subsequent drop is at least
        $P_0$ evaluated at the crossing radius. Thus all admissible
        heights are at most $S+\int_0^R v$.

For each equation, the solution reaching $S$ at $t$ remains
positive for large $m$. In fact, if we omit $f_0$ on $(t,\infty)$,
the two solutions have limits $S-P_0(t)>0$ and $\epsilon^2$,
respectively. On each $[t,T]$ we have $C^1$ convergence to
these solutions as $m\to\infty$. To see this, consider the
interval up to the first point where $u$ equals half the
smaller limit, or up to $T$ if there is no such point. Since
$J(-u')^d$ is increasing and positive at $t$, we have
$-u'\ge c_T>0$ there. Changing variables from $r$ to $u$ gives
$\int (u/S)^m\,\mathrm dr=O_T(1/m)$. Integration of the radial
equation then gives $C^1$ convergence, so the smaller value
cannot be reached on $[t,T]$ for large $m$.
        At a sufficiently large fixed radius we therefore have
        $y=-u'/u<1/(2d)$ and
        $(f_0(u)+b)/u^d<\tfrac12(2d)^{-d}$ for large $m$, using $b=0$
        for the first equation. The ratios $f_0(u)/u^d$ and $b/u^d$ are nonincreasing while
        $y\le1/(2d)$ since $L>1$. Thus
        \[
        (y^d)'=(f_0(u)+b)/u^d+(dy-\coth r)y^d
        \]
        prevents a first crossing. This proves the assertion.

        Fix $a>0$ with $a<t$. The solution of the second equation has
        height $s=S+\int_a^t v_\epsilon$ at $a$. For small $\epsilon$
        this is less than the admissible height $S+\int_0^t v$.
The selected pole lies between $S+\int_0^t v$ and
$S+\int_0^R v$. Since $v$ increases, its speed at $s$ is at most
$v(z)$, where
        \[
        \int_z^R v=\int_a^t v_\epsilon .
        \]
        At $\epsilon=0$ we have $z=a$ and $R=t$. Put
        $K(r)=B(r)/\tanh(r/2)$. Since
        $\partial_\epsilon v_\epsilon|_0=K v'$ and
        $\partial_\epsilon R|_0\to B(\infty)$ as $t\to\infty$, we obtain
        \[
        \lim_{t\to\infty}\frac{v(a)}{v'(a)}
        \left.\partial_\epsilon\big(v_\epsilon(a)-v(z)\big)\right|_0
        =v(a)K(a)+\int_a^\infty K v'-B(\infty).
        \]
        For $L=2$, setting $x=e^{-r}$ gives
        \[
        K(r)-B(\infty)=x(1-2x-x^2)/6 .
        \]
        Take $a=\log 3$. The difference is $1/81$ at $a$ and
        positive thereafter. Since $v(a)=2^{-1/d}\ge1/2$ and
        $v(a)+\int_a^\infty v'=1$, the limit is at least $1/162$.
        As $L\uparrow2$, $K-B(\infty)$ converges uniformly on
        $[a,\infty)$. We can thus fix $L<2$ independently of $p$. Taking
        $t$ large and then $\epsilon>0$ small yields $v_\epsilon(a)>v(z)$, as claimed.
    \end{proof}

    \section{The logarithmic bound and stability of the profiles}\label{sec:response}

For the homogeneous reaction $\lambda s^d$, the largest possible
logarithmic slope is the larger root $a_\lambda$ of \eqref{eq:roots}.
We first determine when this bound survives the addition of a positive
term $b(x,s)$. We then return to the bound at a prescribed height
and study its dependence on the curvature and the reaction.

\subsection{The sharp logarithmic bound}

    \begin{theorem}[Sharp logarithmic gradient bound]\label{thm:harmonic}
Suppose $\operatorname{Ric}\ge-hg$ and
$f(x,s)=\lambda s^d+b(x,s)$, where $b>0$ and
$0\le\lambda\le(h/p)^p$. We consider the bound
        \begin{equation}\label{eq:harmonic}
            |\nabla\log u|\le a_\lambda
        \end{equation}
for all positive entire solutions on all complete $n$-manifolds
with this Ricci lower bound.
        \begin{enumerate}
\item Fix $q<p^*-1$ and $L\ge0$. Let $b$ range over all reactions
satisfying \eqref{eq:simple} and \eqref{eq:logspace} with these
constants. Given $0\le\lambda_0\le(h/p)^p$, the bound holds for
every such $b$ and all $\lambda\in[0,\lambda_0]$ if and only if
            \begin{equation}\label{eq:harmonic-if}
                L+\max\{(q-d)a_{\lambda_0},(q-d)a_0\}\le2 .
            \end{equation}
For a single $\lambda$, suppose that $a_\lambda\ge a_0/2$ or
$q\le d$. Then the bound holds for every such $b$ if and only if
            \begin{equation}\label{eq:one-root}
                L+(q-d)a_\lambda\le2 .
            \end{equation}
            The root restriction is automatic for $p\ge2$.
            \item More generally, \eqref{eq:harmonic} holds if, with
            $\xi_\lambda=\max(a_\lambda,a_0/2)$,
            \begin{equation}\label{eq:transport}
                b(x,se^{\xi r})\le e^{(2+d\xi)r}b(y,s)
                \quad(r\ge\operatorname{dist}(x,y),\ s>0,\ \xi=a_\lambda,\xi_\lambda).
            \end{equation}
        \end{enumerate}
    \end{theorem}

    The bound is strict under \eqref{eq:transport} if, locally
    uniformly in $(x,s)$,
    \begin{equation}\label{eq:third}
        |b(x,s)-b(y,s)|=o(\operatorname{dist}(x,y)^{1/3})
        \quad\text{as } y\to x .
    \end{equation}
The exponent in \eqref{eq:third} cannot be lowered. For each $\lambda$
we give a locally $1/3$-H\"older continuous $b$ for which equality
occurs, even when \eqref{eq:transport} holds with $2$ replaced by zero.

    For $C^1$ reactions \eqref{eq:transport} says that
    $|\nabla_x b|+\xi s b_s\le(2+d\xi)b$ at the indicated slopes.
    Condition \eqref{eq:third} holds under \eqref{eq:logspace}.
    It also follows from the corresponding little H\"older
    condition in $s$ by \eqref{eq:transport} at $\xi=a_\lambda$.

    At $\lambda=0$ the criterion is $L+qh/d\le n+1$. For $L=0$
    see He, Ma and Youde Wang \cite[Theorem~1.4 of the preprint]{HeMaWang}
    for powers, and He, Sun and Youde Wang \cite[Theorem~2.5]{HSW}
    with $\delta_0=0$, $\kappa=1$ for positive
    $b\in C([0,\infty))\cap C^1((0,\infty))$.
    When \eqref{eq:one-root} fails we construct a counterexample with
    $b(x,s)=c(\cosh r)^{-L}s^q$ on hyperbolic space.
    Proposition~\ref{prop:bubble} treats the double root when
    $p<2n/(n+1)$ and \eqref{eq:one-root} holds strictly.

    Sharpness under \eqref{eq:transport} follows below the double
    root from the Busemann solutions with $b=\epsilon s^d$ as
    $\epsilon\downarrow0$. At the double root take $b=s^{d+\gamma}$
    with $0<\gamma<2/a_0$. Proposition~\ref{prop:pole-rate} ensures
    existence of a positive radial solution, whose logarithmic slope
    tends to $h/p$ by the radial equation.

We prove the upper bound with both errors present. Let $b\ge0$
be continuous and satisfy \eqref{eq:transport}. In
\eqref{eq:stability-data} we take
$E=(f(x,u)-\lambda u^d-b(x,u))/u^d$, allowing $\lambda=0$.
For $k+\varepsilon$ sufficiently small we have
    \begin{equation}\label{eq:harm-k}
        t=|\nabla\log u|>a_\lambda
        \quad\Longrightarrow\quad dt+\lambda t^{-d}\le h+C(n,p,t_0)(k+\varepsilon).
    \end{equation}
    See \eqref{eq:rate} for the corresponding change in the larger root.

    The counterexample also applies to the bound at a given height.
    Fix a sum \eqref{eq:mix} with
    $\lambda=\lim_{s\downarrow0} f_0(s)/s^d\le(h/p)^p$.
    If $\gamma\in\mathbb R$, $L\ge0$ and
    \begin{equation}\label{eq:obstruction}
        L+(\gamma-d)a_\lambda>2 ,
    \end{equation}
    then for every $\delta>0$ there are $c>0$ and a positive
    entire solution on $\mathbb H^n$ for
    $f(x,s)=f_0(s)+c(\cosh r)^{-L}s^\gamma$ violating
    $|\nabla u|\le W_1(u)$ at a height below $\delta$.
    When all $q_i>d$ the condition coincides with failure
    of the criterion for $\lambda_0=0$.

    \begin{proof}[Proof of Theorem~\ref{thm:harmonic}]
        With $x=y$, $\xi=\xi_\lambda$, \eqref{eq:transport} implies
        \eqref{eq:simple} for $b$ with exponent $d+4d/h$. This exponent is
        subcritical since $hp^2-4d(n-p)=h(p-2)^2+4d^2>0$.
        Lemma~\ref{lem:flux} therefore applies also under \eqref{eq:stability-data}.

        \medskip\noindent\emph{A differential inequality.}
To prove \eqref{eq:harm-k} we work at a scale $\theta\in(0,1]$
to be chosen below. Replace $g$ by $\theta^{-2}g$, and $b,E$
by $\theta^p b,\theta^p E$. In these units write
$v=\log u$, $t=|\nabla v|$, $Y=t^p$, $e=\nabla v/t$ where $t>0$,
and $D=b(x,u)/u^d$. Put
        \[
        H_\theta(t)=dt+\theta^p\lambda t^{-d},\qquad
        X_\theta(t)=H_\theta(t)^2-\theta^2h^2,\qquad
        K_\theta(t)=2\max(\theta,t/\xi_\lambda).
        \]
        For $t\ge\theta a_\lambda$ we have
        \begin{equation}\label{eq:root-square}
            H_\theta(t)+\sqrt{X_\theta(t)}\ge hK_\theta(t)/2 .
        \end{equation}
It suffices to prove this for $\theta=1$, since
$H_\theta(t)=\theta H_1(t/\theta)$. Here $H_1$ increases from $h$
on $[a_\lambda,\infty)$. Set $\gamma=da_\lambda/h$.
If $\gamma\ge1/2$, put $x=t/a_\lambda$. Since $x\ge1$,
\eqref{eq:root-square} is equivalent to
$$H_1(t)/h=\gamma x+(1-\gamma)x^{-d}\ge(x+x^{-1})/2.$$
This follows since $(2\gamma-1)x^2+2(1-\gamma)x^{1-d}$ is nondecreasing for $x\ge1$, by $\gamma\ge d/p$. If $\gamma<1/2$, then $d<1$ and $\lambda\ge(h/2)(a_0/2)^d$. For $a_\lambda\le t\le a_0/2$ we have $K_1(t)=2$. For $t\ge a_0/2$ use $4d\lambda t^{1-d}\ge h^2$ in the same inequality with $x=2t/a_0$.

On $\{t>\theta a_\lambda\}$ we claim that
        \begin{equation}\label{eq:log-transport}
            R=K_\theta(t)D-\partial_eD\ge0,\qquad
            \partial_eD=\operatorname{div}(De)-D\operatorname{div}e .
        \end{equation}
Indeed $B(x,z)=e^{-dz}b(x,e^z)$ satisfies $B(x,z+\beta r)\le e^{2\theta r}B(y,z)$ for $r$ at least the rescaled distance and $\theta a_\lambda\le\beta\le\theta\xi_\lambda$. For an intermediate slope, write $\beta$ as a convex combination of the two endpoints and divide both a minimizing segment and $r$ in the same proportions. Applying the two inequalities in succession gives the assertion. Convolution in $z$ preserves these inequalities. The resulting $B_i$ are also locally Lipschitz in $x$. Indeed, for $r$ equal to the rescaled distance the difference between
$B_i(x,z+\beta r)$ and $B_i(x,z)$ is at most $C_i r$ on compact sets. We then interchange $x$ and $y$. For $D_i=B_i(x,v)$ and unit $X$ with $\partial_Xv\ge\theta a_\lambda$,
        \[
        \partial_XD_i\le 2\max\{\theta,\partial_Xv/\xi_\lambda\}D_i
        \quad\text{a.e.}
        \]
In fact for a step $\delta X$ along a geodesic choose $r=\delta\max\{1,\partial_Xv/(\theta\xi_\lambda)\}$, $\beta=\delta\partial_Xv/r$. The remaining height error is $o(\delta)$. In particular $R_i=K_\theta D_i-\partial_eD_i\ge0$ and $R_i\to R$ weakly as measures by local uniform convergence. Moreover, $R\in W^{-1,2}_{\rm loc}$ there by \eqref{eq:log-transport}, since $D$ is continuous and $e\in W^{1,2}_{\rm loc}$.

Use \eqref{eq:spliterror} with $\psi=0$, $V=\theta^p\lambda$, $E_0=D+E$ and separate $D_i$ before passing to the limit. Continuous multipliers converging locally uniformly are admissible in the measure terms. All identities hold for compactly supported continuous $W^{1,2}$ tests by local mollification in both norms. Since $S=t^dH_\theta$,
        \begin{equation}\label{eq:harm-diff}
            \frac{(H_\theta+D/t^d)^2}h-\theta^2 h-\frac{\partial_eD}{t^d}
            \ge \frac1h\left(\sqrt{X_\theta}-D/t^d\right)^2+\frac R{t^d}.
        \end{equation}
Indeed the difference is $(2(H_\theta+\sqrt{X_\theta})/h-K_\theta)D/t^d\ge0$ by \eqref{eq:root-square}.

\medskip\noindent\emph{Normalization near a maximum.}
If \eqref{eq:harm-k} were false, we could take $k+\varepsilon\to0$
with positive excess $dt+\lambda t^{-d}-h$ at points where $t>a_\lambda$ and
$k+\varepsilon=o(dt+\lambda t^{-d}-h)$ there. This includes zero
error. If the slopes are uniformly bounded, we take $\theta=1$,
$T=\sup_M t$ and choose $o$ with $t(o)$ arbitrarily close to $T$.
        Otherwise pass to a subsequence with $t(x)\to\infty$ and maximize
        $(1-\operatorname{dist}(x,\cdot))t$ on $\overline B_1(x)$ at $o$.
In the original metric put $\theta=1/t(o)$ and
$b_*=1-\operatorname{dist}_g(x,o)$. Maximality gives
$b_*/\theta\ge t(x)$. On $B_\theta^g(o)$ the maximizing weight
is at least $b_*-\theta$ by the triangle inequality. Thus in
the new units $t(o)=1$ and
$1\le T=\sup_{B_1(o)}t\le b_*/(b_*-\theta)=1+o(1)$.
In either case, taking the centers sufficiently close to the
supremum in the bounded case, we have
        \[
        T\asymp1,\qquad T>\theta a_\lambda,\qquad
        0<s=X_\theta(T)\le C,\qquad
        k+\varepsilon+T^p-t(o)^p=o(\tau),\quad \tau=o(s)
        \]
        for a suitable $\tau>0$. Indeed $s\to d^2$ in the unbounded case, while for bounded
        suprema $s=(H_1(T)+h)(H_1(T)-h)$ and $H_1$ increases above $a_\lambda$.
        On a fixed small ball at $o$, the Kato bound for $\rho_{\theta^2}$
        up to time $t_0$ is at most $k$, and
        $\|E\|_{L^{n,1}}\le C\theta^{p-1}\varepsilon$ by \eqref{eq:vol}.

        Set $w=(T^p-Y)/\tau$. On $\{w<5\}$, $t\asymp1$,
        $X_\theta(t)\asymp s$ and $t-\theta a_\lambda\ge cs$, by the
        uniform Lipschitz bound for $X_\theta$ near $T$ and its zero
        at $\theta a_\lambda$. Write
        \[
        \mathcal L=\operatorname{div}\left(\frac{\mathbf A_e}{pY}
        \nabla\,\cdot\,\right),\qquad
        P=(\sqrt{X_\theta}-D/t^d)^2 .
        \]
        On $\{w<4\}$ we claim, with bounded drift,
        \begin{equation}\label{eq:harmstrip}
            \mathcal Lw+\mathbf b\cdot\nabla w
            \le Q+\operatorname{div}\mathbf F+\gamma|\nabla w|^2
            -\frac c\tau(P+R).
        \end{equation}
        For $n>2$ use
        \[
        Q=C(\rho_{\theta^2}+|E|+E^2)/\tau,\qquad
        \mathbf F=Ee/(\tau t^d),\qquad \gamma=C .
        \]
In the drift term of \eqref{eq:normal} we replace $D$ by
$t^d\sqrt{X_\theta}$ to obtain a bounded coefficient.
Since $|D-t^d\sqrt{X_\theta}|=t^d\sqrt P$, the resulting error,
the terms involving $E$ outside the divergence and the negative
square in \eqref{eq:normal} are bounded in absolute value,
before division by $\tau$, by
        \[
        C\sqrt P(|\nabla Y|+|E|)+C(|\nabla Y|^2+E^2+|E|)
        \le P/(2h)+C'(\tau^2|\nabla w|^2+E^2+|E|).
        \]
        Thus half the square in \eqref{eq:harm-diff} suffices.

        \medskip\noindent\emph{The planar case.}
Here $h=1$. We need $\gamma=0$ and a scalar source with no $E^2$
term. Fix a sufficiently large $M$ and put $P=0$ on
$\{M<D\le2|E|\}$, leaving it unchanged elsewhere. We have
        \[
        (S+D)(S+D+E)-t^d\partial_eD-\theta^2t^{2d}
        \ge c(P+R)-C|E|.
        \]
        For $D\le M$ use \eqref{eq:harm-diff}. For $D>M$ the product
        dominates $D^2/2$ if $D>2|E|$, and is nonnegative otherwise since
        $S+D+E\ge dY$. To bound the drift, take a smooth function $\eta$
        vanishing on $[0,M]$, with $0\le\eta'\le1$ and $\eta'=1$ above $2M$.
        Put $\mathbf B=\eta(D)t^de$, $\Psi(4)=0$ and
        $\Psi'(w)=2\alpha/(Yt^{2d})$. The part of the drift containing
        $\eta(D)$, moved to the right, is
        \begin{align*}
            \mathbf B\cdot\nabla\Psi(w)
            &=\operatorname{div}(\Psi(w)\mathbf B)-\Psi(w)\operatorname{div}\mathbf B,\\
            \operatorname{div}\mathbf B
            &=t^d\eta'(D)(K_\theta D-R)-\eta(D)(S+D+E)\le C(P+|E|).
        \end{align*}
To justify the chain rule we first use $D_i$ and then pass to the
limit, since $\eta'(D_i)$ converges locally uniformly and
$R_i\rightharpoonup R$. As $\Psi\le0$ is bounded, the term
$CP$ is absorbed by $cP/\tau$ for small $\tau$.
        Thus \eqref{eq:harmstrip} holds with
        $Q=C(\rho_{\theta^2}+|E|)/\tau$ and
        $\mathbf F=Ee/(\tau t^d)+\Psi(w)\mathbf B$.

        We show that $\|\mathbf1_{\{w<3\}}\mathbf B\|_{L^{2,1}}=o(1)$
        on a smaller fixed ball. Use volume normalized on the initial ball
        also for measures. Test \eqref{eq:harmstrip} with
        $\zeta^2(4-w-\delta)_+$ for a fixed cutoff $\zeta$ and let
        $\delta\downarrow0$. With $W=(4-w)_+$, ellipticity and Young's
        inequality yield
        \[
        \int\zeta^2\left(|\nabla W|^2+\frac{cW}\tau(P+R)\right)
        \le C\left(1+\int_{\operatorname{supp}\zeta}Q+
        \int_{\{w<4\}}\zeta^2(E^2/\tau^2+W^2(P+E^2))\right).
        \]
        Indeed $|\mathbf B|^2\le C(P+E^2)$ and $|\Psi|\le CW$.
        The $P$ term is absorbed since $W\le4$, while $\int Q=o(1)$
        on the support by \eqref{form} with a larger cutoff and
        $\|E\|_2=o(\tau)$. Where $\zeta=1$ it follows that
        \[
        \int_{\{w<7/2\}}(|\nabla w|^2+(P+R)/\tau)\le C .
        \]
        Write $b_0=\theta a_\lambda/t$. For any unit $\nu\perp e$ the
        directions $b_0e\pm\sqrt{1-b_0^2}\nu$ give
        \[
        b_0(K_\theta D_i-R_i)\pm\sqrt{1-b_0^2}\,\partial_\nu D_i
        \le2\theta D_i,\qquad
        |\nabla D_i|\le C(D_i+R_i/\sqrt s),
        \]
where we used $2\theta-b_0K_\theta\le2\theta(1-b_0)$ and
$1-b_0\ge cs$. In particular the factor $s^{-1/2}$ multiplies
only $R_i$.
        Let $\chi(w)$ be a smooth cutoff equal to one up to $3$ and zero
        from $13/4$ on. With a further spatial cutoff $\zeta_1$ supported
        where $\zeta=1$, the preceding estimates imply
        \[
        \limsup_i\|\zeta_1\chi(w)\eta(D_i)\|_{W^{1,1}}
        \le C(\sqrt\tau+\tau/\sqrt s)=o(1).
        \]
        Indeed $D\mathbf1_{\{D>M\}}\le C(\sqrt P+|E|)$ controls the
        undifferentiated term and, by Cauchy--Schwarz, the derivative
        of $\chi$. For $\eta'$ use weak convergence of $R_i$ with the
        uniformly converging continuous multipliers.
        Finally \eqref{eq:smallset} applied to
        $v_j=\min((|v|-2^j)_+,2^j)$ on $S_j=B\cap\{|v|\ge2^{j+1}\}$ yields
        \[
        \|v\|_{L^{2,1}(B)}
        \le C\sum_j2^j\mu(S_j)^{1/2}
        \le C\int_{4B}(|v|+r|\nabla v|)\,\mathrm d\mu ,
        \qquad \mu=\mathrm{vol}_g/|B|,\quad B=B_r .
        \]
        Here we divided by $\mu(S_j)^{1/2}$ for nonnull sets and used
        $\sum_jv_j=|v|$, $\sum_j|\nabla v_j|=|\nabla v|$ a.e.
        This proves the claimed bound by passing to the limit on
        $4B\subset\{\zeta_1=1\}$.

\medskip\noindent\emph{A second test of \eqref{eq:log-transport}.}
        In every dimension normalize volume and measures on a fixed
        smaller ball. Extend the principal coefficient by the identity and
        the drift by zero off $\{w<3\}$. Let
        $G_{\Lambda_*}=(\Lambda_*-\mathcal L)^{-1}$ be the Dirichlet resolvent
        on this ball with $\Lambda_*$ chosen as in \eqref{eq:heat}. The data in
        \eqref{eq:harmstrip}, extended by zero off $\{w<3\}$, satisfy
        \[
        w(o)+\|G_{\Lambda_*} Q\|_\infty+\|\mathbf F\|_{L^{n,1}}=o(1)
        \]
        by \eqref{eq:heat}, \eqref{eq:scalar-lorentz} and the planar estimate.
        Lemma~\ref{lem:prop} with $\ell=1$ (including its quadratic
        gradient term for $n>2$) now yields, for $U=(1-w)_+$ and an
        interior cutoff $\zeta$ on the smaller ball of \eqref{eq:prop-est},
        \[
        \int (1-U+|\nabla U|^2)=o(1),\qquad
        \int\zeta^2U(P+R)=o(\tau).
        \]
        Take $\zeta=1$ on a smaller fixed ball. There
        $D_*=T^d\sqrt s\asymp\sqrt s$ and
        $\|\mathbf1_{\{w<1/2\}}(D-D_*)\|_2\le C\sqrt\tau$ because
        $|t^d\sqrt{X_\theta(t)}-D_*|^2\le C\tau$ on this set and
        $(\sqrt{X_\theta}-D/t^d)^2\le P+CE^2$ even in dimension two.
        Choose a spatial cutoff $\zeta_0$ inside this ball equal to one
        on its half ball and put $\phi=\zeta_0^2(U-1/2)_+$.
        Then $\int\phi\ge c>0$ by doubling, and
        $\|\operatorname{div}(\phi e)\|_2\le C$ since on its support
        \[
        \operatorname{div}e=-H_\theta-(D+E)/t^d-d\partial_e\log t,
        \qquad |\nabla\log t|\le C\tau|\nabla U|.
        \]
        Testing \eqref{eq:log-transport} with $\phi$ and using $K_\theta\asymp1$,
        we obtain
        \[
        c\sqrt s\le D_*\int\phi K_\theta
        =\int\phi\,\mathrm dR-\int(D-D_*)\big(\operatorname{div}(\phi e)
        +\phi K_\theta\big)
        \le C(\tau+\sqrt\tau).
        \]
        This contradicts $\tau=o(s)$ and proves \eqref{eq:harm-k}.

        We prove strictness under \eqref{eq:third}. Suppose $t(o)=a_\lambda$
        and work on $B_r(o)$ for small $r$, with the original metric.
Write $v=\log u$, $D=b(x,u)/u^d$. To use Lemma~\ref{lem:kvanish}
on this ball, we must approximate $D$ to within $o(r)$ while
keeping the spatial Lipschitz constant at fixed log height of
order $r^{-2}$. This is where the exponent $1/3$ enters.

        On a fixed compact product neighborhood of $(o,v(o))$ replace
        $B(x,z)=\log b(x,e^z)-dz$ by
        \[
        \sup_y\{B(y,z)-r^{-2}\operatorname{dist}(x,y)\}
        \]
        with $y$ in the spatial neighborhood. On a smaller neighborhood
a maximizing point lies at distance $\ell=O(r^2)$ from $x$, by
boundedness. If $\ell>0$, maximality and \eqref{eq:third} give
$r^{-2}\ell\le o(\ell^{1/3})$, hence $\ell=o(r^3)$.
The approximation error is therefore $o(r)$. The supremum preserves
        $B(x,z+a_\lambda \ell)\le B(y,z)+2\ell$ for
        $\ell\ge\operatorname{dist}(x,y)$ small. Indeed move a maximizing
        point for $x$ towards $y$ by at most $\ell$, until its distance
        to $y$ is no larger than its original distance to $x$. Smooth in $z$ with
        additional error $o(r)$ and denote the exponential of this
        approximation at $z=v(x)$ by $D_r$. Then $D_r$ is locally
Lipschitz. Along a short geodesic in the direction $e$, apply
the preceding inequality on a fraction $t/a_\lambda$ of the
segment and the spatial Lipschitz bound on the rest. This gives
        \[
        |D-D_r|=o(r),\qquad
        \partial_e D_r\le\big(2+r^{-2}(1-t/a_\lambda)\big)D_r .
        \]

        For small fixed $\delta>0$ put $w=(Y-a_\lambda^p+\delta r^2)_+$.
        On $\{w>0\}$ we have $1-t/a_\lambda\le C\delta r^2$. Hence
        \[
        \frac{(H_1(t)+D_r/t^d)^2}{h}-h-\frac{\partial_eD_r}{t^d}
        \ge \frac{D(o)^2}{h a_\lambda^{2d}}-C\delta-o(1).
        \]
        Apply \eqref{eq:normal} and \eqref{eq:spliterror} with $D_r$.
        The last display gives the inequality of Lemma~\ref{lem:kvanish}
        with fixed positive lower bound, $Q=0$ and
        $\mathbf F=(D-D_r)e/t^d$. Indeed the drift and the coefficient
        of $|\nabla w|^2$ are bounded, the latter zero in dimension
        two, and the remaining errors are $o(1)$. Take $\delta$ small
        enough for the lemma with $M_0=\delta r^2$. It gives
        $\delta r^2=w(o)\le Cr\|\mathbf F\|_\infty=o(r^2)$, a contradiction.

        For part (1), the two ratio bounds imply
        $b(x,se^{\xi r})\le e^{(L+q\xi)r}b(y,s)$ for $r\ge\operatorname{dist}(x,y)$.
        The affine function $L+(q-d)\xi$ is at most two throughout
        $[a_{\lambda_0},a_0]$ under \eqref{eq:harmonic-if}. For fixed
        $\lambda$, \eqref{eq:one-root} suffices at both required slopes
        if $\xi_\lambda=a_\lambda$ or $q\le d$. Thus part (2) applies.

        \medskip\noindent\emph{Necessity.}
        Failure of \eqref{eq:harmonic-if} violates \eqref{eq:one-root}
        at $\lambda=0$ or $\lambda_0$. We treat \eqref{eq:obstruction}
        at the same time. Use $f_0(s)=\lambda s^d$ or the prescribed sum
        respectively, with $V(0)=\lambda$. Write $q$ for the added exponent,
        so $L+(q-d)a_\lambda>2$.

        For $\mu,\epsilon\ge0$ solve on hyperbolic space
        \[
        ((-U')^d)'+h\coth r\,(-U')^d
        =V(\epsilon U)U^d+\mu(\cosh r)^{-L} U^q,\quad
        U(0)=1,\quad U'(0)=0 .
        \]
        Write $y=-U'/U$, $D=\mu(\cosh r)^{-L}U^{q-d}$. Then
        \begin{equation}\label{eq:shoot}
            (y^d)'= V(\epsilon U)+(dy-h\coth r)y^d+D,
            \qquad D'=-(L\tanh r+(q-d)y)D .
        \end{equation}
        Solutions depend continuously on the parameters while $U>0$.
        For positive initial source the inner quotient in \eqref{eq:polemap}
        is comparable to $r$ and $Cr$-Lipschitz in $U$ near $1$, so
        the integral map contracts on short intervals. At zero initial
        source, integrate up to $U=1/2$ to obtain convergence to the
        constant solution on fixed intervals.

With $\epsilon=0$, let $\mu_*$ be the largest coefficient for which
$U$ stays positive and $y\le a_\lambda$ on $[0,\infty)$.
For $\mu=0$ the constant $a_\lambda$ is an upper solution of
\eqref{eq:shoot}. The admissible set is closed since
$U\ge e^{-a_\lambda r}$ there. Integrating the radial equation
from zero to one gives $c\mu\le(-U'(1))^d\le a_\lambda^d$.
Thus $\mu_*$ exists.
We claim that $U$ stays positive for all $(\mu,\epsilon)$ close
to $(\mu_*,0)$, even when the bound on $y$ fails.

        If $\lambda<(h/p)^p$, fix $s<a_\lambda$ so close to
        $a_\lambda$ that
        \[
        L+(q-d)s>2,\qquad (h-ds)s^d>\lambda .
        \]
        At $(\mu_*,0)$ we have $D\to0$. For $q\le d$ use
        $U\ge e^{-a_\lambda r}$. For $q>d$ only $L=0$, $\mu_*>0$
needs comment. If $U$ had a positive limit, integration of the
radial equation over $[r-1,r]$ would give $-U'(r)\ge c>0$.
We can find arbitrarily large $r$ with $y(r)<s$. Otherwise
$D=o(e^{-2r})$ by the second equation in \eqref{eq:shoot}, since
$L+(q-d)y>2$ uniformly on $[s,a_\lambda]$. On this interval
$(h-dy)y^d\ge\lambda$ and $\coth r-1>2e^{-2r}$, so $y$ would
eventually decrease strictly. Its limit would lie in $[s,a_\lambda)$,
where $(h-dy)y^d>\lambda$, forcing $(y^d)'$ to remain bounded
away from zero on the negative side. At a large time $T$ with
$y(T)<s$ we
        still have $y(T)<s$, $V(\epsilon)+D(T)<(h-ds)s^d$ for nearby
        parameters. As long as $y\le s$, $D$ is nonincreasing after
        $T$. Thus $y$ cannot cross $s$ and $U$ stays positive.

        If $\lambda=(h/p)^p$, at $(\mu_*,0)$ we have $y\to a_\lambda$.
        Indeed $\lambda+(dy-h)y^d$ is strictly positive on every
        $[0,s]$ with $s<a_\lambda$. Fix $s$ close to $a_\lambda$ so
        that $L\tanh r+(q-d)y\ge 2+\eta$ for $s\le y\le a_\lambda$ and
        all large $r$, with $\eta>0$. Hence $D=o(e^{-2r})$ and at
        a large time $T$ we have $s<y(T)<a_\lambda$, by the strict
        sign at $a_\lambda$. The lower bound persists by
        \eqref{eq:shoot}. For the upper bound take
        $Y=a_\lambda-\delta/(1+r-T)$ on $r\ge T$. For small $\delta>0$
        we have $Y(T)>y(T)$ and
        \[
        (Y^d)'-(dY-h\coth r)Y^d-\lambda
        \ge c\delta(1+r-T)^{-2}+c e^{-2r}
        \]
Here $c$ can be chosen independently of small $\delta$ and large
$T$. Choose $T$ first so that $D(T)<c e^{-2T}/2$, then fix
$\delta$ and shrink the parameter neighborhood. Until a first
contact with $Y$, we have $D\le c e^{-2r}/2$ and, for some
$\nu>0$ depending on the powers,
$V(\epsilon U)-\lambda\le C\epsilon^\nu e^{-\nu s(r-T)}$.
The latter is smaller than $c\delta(1+r-T)^{-2}$ for small
$\epsilon$, so no contact occurs.

Now fix $\mu>\mu_*$ sufficiently close to $\mu_*$. At $\epsilon=0$ the slope exceeds $a_\lambda$ somewhere. This proves the converse for $f_0(s)=\lambda s^d$. For the given sum the excess persists at that point as $\epsilon\downarrow0$. Then $u=\epsilon U$ satisfies \eqref{main} with
 $$f(x,s)=f_0(s)+\mu\epsilon^{d-q}(\cosh r)^{-L}s^q.$$
The selected model exists by Proposition~\ref{prop:pole-rate} or \eqref{eq:roots}, and $\limsup_{s\downarrow0} W_1(s)/s\le a_\lambda$. Indeed a radial slope above $a_\lambda$ by a fixed amount at a sufficiently large radius must blow up in finite time by \eqref{eq:shoot} with $\mu=0$, $\epsilon=1$ and $V\ge\lambda$. This gives the asserted violation under \eqref{eq:obstruction}.

For equality at the endpoint in \eqref{eq:third} take $\epsilon=0$, $q=d$, $L=3$ and $\mu=\mu_*$. The preceding tail bounds give $y<a_\lambda$ after a fixed radius for all nearby coefficients. Thus $y$ touches $a_\lambda$ at a finite radius by compactness and maximality, and $\mu_*>0$ since at $\mu=0$ the inequality is strict. At $y=a_\lambda$ the sign of $(y^d)'$ is that of $Q-1$, where
        \[
        Q=\frac{\mu_*(\cosh r)^{-3}}{h a_\lambda^d(\coth r-1)},\qquad
        (\log Q)'=1+\coth r-3\tanh r .
        \]
Thus $(\log Q)'$ decreases from infinity to $-1$. If $\max Q\le1$,
the constant $a_\lambda$ would be an upper solution. Gronwall's inequality near a first contact
would then keep $y<a_\lambda$. Hence $\max Q>1$. At a contact
we have $Q=1$ and $Q'\le0$ since $y''\le0$. Only the descending
branch is possible, and there $Q'<0$. Thus contact is unique
and $y''<0$ there.

        Thus $P(r)=\log U(r)+a_\lambda r$ increases from zero to
        infinity, by the tail bounds, and $P'=a_\lambda-y$ has
        exactly one zero, of order two. Define
        \[
        \varphi(P(r))=\mu_*(\cosh r)^{-3},\qquad
        b(x,s)=s^d\varphi(\log s+a_\lambda r),\quad r=\operatorname{dist}(o,x),
        \]
        extending $\varphi$ constantly to negative arguments.
        The inverse of $P$ is locally $1/3$-H\"older, and the exponent
        is exact since the derivative of $(\cosh r)^{-3}$ is nonzero
        at contact. As $\varphi$ is nonincreasing, the triangle
        inequality gives \eqref{eq:transport} with zero in place of
        $2$ for every $\xi\ge a_\lambda$. The same $U$ solves
        \eqref{main} for $\lambda s^d+b(x,s)$ and attains equality
        in \eqref{eq:harmonic}.
    \end{proof}

    For any prescribed sum $\lambda s^d+\sum_i a_i s^{q_i}$ with
    $a_i>0$, $(q_i-d)a_\lambda>2$, the same proof applies to
    $\epsilon=L=0$, $D=\sum_i a_i(BU)^{q_i-d}$ in \eqref{eq:shoot},
varying the central value $B$ from zero. If $B>0$ and $U$ remains
positive, then $U(r)\to0$ as above. Hence $D\to0$ (for $B=0$, $D=0$), and
$D'\le-(2+\eta)D$ when $y$ is close to $a_\lambda$. Integration
of the radial equation on $[0,1]$ again bounds $B$ if
$y\le a_\lambda$. A slightly larger $B$ gives a counterexample $u=BU$.
    \begin{proposition}\label{prop:bubble}
        Let $1<p<n$, $0\le\lambda\le(h/p)^p$, $0<L\le1$ and
        $q_*=p^*-1$. For every $q<q_*$ sufficiently close to $q_*$ and every
        convex combination $g$ of powers $s^{q_i}$ with $q\le q_i<q_*$,
        there exist a positive radial $C^1$ coefficient $b_q$ on
        $\mathbb H^n$ and a positive entire radial solution of
        \[
        -\Delta_p u=\lambda u^d+b_q(x)g(u),\qquad
        \|\nabla\log b_q\|_\infty\le L,\qquad
        \|b_q-1\|_\infty\le C(q_*-q),
        \]
        with $\sup|\nabla\log u|>a_\lambda$. If $2p<n+1$ we can achieve
        \begin{equation}\label{eq:bubble-growth}
            \sup|\nabla\log u|\ge\frac{cL}{q_*-q}.
        \end{equation}
        Here $c,C>0$ depend only on $n,p$, and the neighborhood
        of $q_*$ is independent of the combination.
    \end{proposition}

    In particular \eqref{eq:one-root} can hold with a fixed strict
    margin while \eqref{eq:harmonic} fails. At the double root
    $(q_*-d)a_\lambda=hp/(n-p)<2$ if $p<2n/(n+1)$.
    Then \eqref{eq:one-root} holds even with $q$ replaced by
    $\max_i q_i$ for a fixed small $L>0$. By taking $L$
    to zero sufficiently slowly we can also have $b_q\to1$
    in $C^1$ and $\sup|\nabla\log u|\to\infty$.

    \begin{proof}
        For $2p\ge n+1$ we have $(q_*-d)a_\lambda\ge hp/(n-p)>2$.
        Thus the preceding argument applies to the given sum with
        $b_q\equiv1$.

        Suppose $2p<n+1$. Put $m=(n-p)/d>1$. We will choose
        $\epsilon$ to be a large fixed multiple of $(q_*-q)/L$.
        Choose the unique $B>0$ such that $g(B)/B^d=\epsilon^{-p}$.
        Then $\widetilde g(s)=g(Bs)/g(B)$ is another convex
        combination of the same powers. Set
        \[
        x=r/\epsilon,\quad
        u(r)=B U(x),\quad J(x)=(\sinh(\epsilon x)/\epsilon)^h .
        \]
Here $r$ is the distance from a point in hyperbolic space.
On the interval where $b_q=1$, the rescaled equation is
        \begin{equation}\label{eq:matching}
            (J(-U')^d)'=J(\epsilon^p\lambda U^d+\widetilde g(U)).
        \end{equation}
For $v=(1+x^{p/d}/(mn^{1/d}))^{-(n-p)/p}$ we have
$$(x^h(-v')^d)'=x^h v^{q_*},$$ 
as in the Euclidean extremals of Talenti \cite[(3)]{Talenti}. Thus $v\asymp x^{-m}$ and $-v'\asymp x^{-m-1}$ for $x\ge1$.

We first solve \eqref{eq:matching} on $[R,X]$ with prescribed derivative at $R$ and prescribed value at $X$. Fix $R$ large and put $A=R\log R$, $X=(R\epsilon)^{-1}$, $F(z)=\epsilon^p\lambda z^d+\widetilde g(z)$. On $[R,X]$ set
        \[
        Tz(x)=AX^{-m}+\int_x^X
        \left(\frac{J(R)|v'(R)|^d+\int_R^t JF(z)}{J(t)}\right)^{1/d}
        \mathrm dt .
        \]
This map contracts in the uniform norm on $cx^{-m}\le z(x)\le Kx^{-m}+AX^{-m}$, with $c$ small and $K$ large, both fixed before $R$. In fact $J\asymp x^h$, $md=n-p$, $mq_*=n+p/d$, and $z\le1$ for small $\epsilon$. Hence
        \[
        \int_R^X JF(z)\le C\big[(K^d+A^d)R^{-p}
        +K^qR^{n-mq}+A^qX^{n-mq}\big]\le1 .
        \]
Since $J(R)|v'(R)|^d\asymp1$ and $h/d=m+1$, $Tz-AX^{-m}\asymp x^{-m}-X^{-m}$, proving invariance. The numerator in the integrand is bounded above and away from zero. By Fubini and $\int_x^X J^{-1/d}\le Cx^{-m}$ we have
        \begin{align*}
            \operatorname{Lip}(T)&\le C\int_R^X t^{h-m}\sup_z F'(z(t))\,\mathrm dt\\
            &\le C(1+A^{(d-1)_+})R^{-p}
            +C\int_R^X t^{h-mq}(1+A(t/X)^m)^{(q_*-1)_+}\,\mathrm dt .
        \end{align*}
The lower bound $z\ge ct^{-m}$ controls the negative powers
in $F'$. For fixed $R$ choose $q_0<q_*$ with $mq_0>n$.
For $q\ge q_0$ the last integrand, extended by zero past $X$,
is bounded by $C_Rt^{h-mq_0}$. Thus the integral tends to
$\int_R^\infty t^{h-mq_*}\,\mathrm dt$ as $q\uparrow q_*$.
Choosing $R$ large and then $q$ close to $q_*$ gives
$\operatorname{Lip}(T)\le1/2$.

        The fixed point $U$ has $U(X)=AX^{-m}$, $U'(R)=v'(R)$ and solves \eqref{eq:matching}. Since $v$ lies
        in the same interval of functions,
        \begin{equation}\label{eq:core-match}
            \|U-v\|_\infty\le2\|Tv-v\|_\infty\le C_R(q_*-q)+o_R(\epsilon).
        \end{equation}
        Indeed the endpoint error is $O_R(\epsilon^m)$,
        $J(t)/t^h=1+O(\epsilon^2t^2)$ and
        $|\widetilde g(v)-v^{q_*}|\le(q_*-q)v^q|\log v|$. Comparing
        the integral formulas as above bounds the remaining errors by
        \[
        C\int_R^X\left(\epsilon^2t^{1-m}+
        \epsilon^pt^{p-1-m}+(q_*-q)t^{h-m-mq}\log t\right)\mathrm dt
        \le o_R(\epsilon)+C_R(q_*-q)
        \]
since $m,p>1$. On $[R,2R]$ the same estimate holds in $C^3$.
Indeed, we integrate \eqref{eq:matching} from $R$ and then
differentiate twice, using $v,-v'>0$ and convergence of the
power sums at the same rate in $C^1$ on compact subintervals
of $(0,\infty)$. Join $v$ to $U$ by a smooth cutoff there, retaining $v$
        on $[0,R]$. Define $b_q$ by the equation. Since
        $h(\epsilon\coth(\epsilon x)-1/x)(-v')^d=O_R(\epsilon^2)$ in
        $C^1([0,R])$ with derivative zero at zero, we obtain
        \[
        \|b_q-1\|_\infty+\epsilon\|\nabla b_q\|_\infty
        \le C_R(q_*-q)+o_R(\epsilon).
        \]
Write $\epsilon=A_0(q_*-q)/L$. Choose $A_0\ge2(C_R+1)$
after $R$. For fixed $L$, take $q$ close enough to $q_*$ that
the remainder is bounded by $q_*-q$. Then $b_q\ge1/2$ and
$\|\nabla b_q\|_\infty\le L/2$.
The value $|v'(1)|/(\epsilon v(1))$ gives \eqref{eq:bubble-growth}.

Continue with $b_q=1$ for $r\ge1/R$. Since $J(X)|U'(X)|^d\le C$
and $U(X)=AX^{-m}$, at $r=1/R$ we have $y=-u'/u\le C/\log R$ and
        $$g(u(1/R))/u(1/R)^d\le\epsilon^{-p}U(X)^{q-d}=o(1)$$
        since $m(q_*-d)>p$.
        While positive the solution decreases and
        \[
        (y^d)'=\lambda+g(u)/u^d+(dy-h\coth r)y^d .
        \]
For $\lambda<(h/p)^p$ the constant $h/p$ between the roots in
\eqref{eq:roots} bounds $y$ from above. At equality, integrating
the radial equation on $[r-1,r]$ gives $y\ge c>0$ for $r\ge2$,
        so $g(u)/u^d\le o(1)e^{-c' r}$ throughout the exterior since
        $g(s)/s^q$ is nondecreasing.
        Use $Y=a_\lambda-\delta/(1+r)$ with $\delta>0$ small.
        Then $(Y^d)'\ge c\delta/(1+r)^2$ whereas
        $\lambda+(dY-h)Y^d\le C\delta^2/(1+r)^2$. Thus $y<Y$ for
        small $\epsilon$. In either case $u$ stays positive.
    \end{proof}

    \subsection{Dependence on curvature and on the reaction}

We begin with two ways of treating variable coefficients. If
$b=\sum_j c_j(x)s^{\gamma_j}$, we can check \eqref{eq:powerb}
term by term. It suffices that each $\log c_j$ have Lipschitz
constant $L_j$ with
    \[
    L_j\le\inf_{\xi\ge0}(\mathcal B(\xi)-\gamma_j\xi)=
    \begin{cases}
        \sqrt3,&\gamma_j\le0,\\
        \sqrt3-(\sqrt3-\beta_p)\gamma_j/d,&0\le\gamma_j\le d,\\
        \beta_p-(n+1-\beta_p)(\gamma_j-d)/d,
        &d\le\gamma_j\le (n+1)d/(n+1-\beta_p).
    \end{cases}
    \]
    For larger exponents the infimum is $-\infty$.
    If $p\le2$ and $\gamma_j\ge d$ the test is $L_j+n(\gamma_j/d-1)\le1$.
If the coefficients themselves are close to constants, we need
no derivatives. For $f=\sum_i a_i(x)s^{q_i}$ with
$|a_i(x)-a_i|\le\eta a_i$ in \eqref{eq:mix}, take $b=0$.
Then $|E|\le\eta V(u)$. For small $\eta$ condition \eqref{eq:common}
holds with $(1-\eta)f_0$ and $\Lambda=(1+\eta)(Q+1)/(1-\eta)$.
Thus for small $k$, \eqref{entireest} at $t_0$ gives
$\varepsilon\le C\eta$.

    For a nonmonotone example in Theorem~\ref{thm:unified}(1), let
    \[
    f_0(s)=s^{d+\gamma}(1+\eta\sin(\omega\log s)),\qquad
    0<\eta<1,\quad \gamma>0,\quad \eta\omega>d+\gamma .
    \]
    Choose $\gamma,\eta$ so that $\Lambda=(p+\gamma)(1+\eta)/(1-\eta)<p^*$.
    Then \eqref{upper} holds, $H_*=0$ and $H_{f_0}=\infty$ by
    \eqref{eq:critbounds}--\eqref{eq:localquotient}, and $V(s)\to\infty$
    as $s\to\infty$. Thus for $b=0$ we have \eqref{eq:stable} without
    any bound on $\inf_M u$, although neither $f_0$ nor $V$ is monotone.

We now fix $f_0$ satisfying \eqref{eq:window} with $A_1>0$.
The linear order of the change in $\sigma$ is necessary for each
error separately. First take the selected solution on the space
form of curvature $-\sigma^2$, $\sigma>1$. Then
$k=ht_0(\sigma^2-1)$ and $\varepsilon=0$.
For $1\le\beta<\sigma$, apply Theorem~\ref{comparison} at curvature
$-\sigma^2$ to the extremal solution on the space form of
curvature $-\beta^2$. Equality, even at a common finite pole,
would force a Ricci eigenvalue $-h\sigma^2$ there. Hence
    \[
    W_\beta<W_\sigma\ \text{on the common range},\qquad
    A_\beta<A_\sigma\quad(0<A_\beta<\infty).
    \]
To isolate the reaction error, multiply the first metric by
$\sigma^2$. The source becomes $\sigma^{-p}f_0$, so $k=0$ and
$\varepsilon\le(1-\sigma^{-p})\sup_{s\le A_\sigma}V(s)
\le C(\sigma-1)$ by the model estimate. For $A_1<\infty$ the
unchanged pole exceeds $A_\beta$ when $1\le\beta<\sigma$ and
$\sigma$ is close to one. If $A_1=\infty$, the logarithmic
slope becomes $w_{h\sigma}/\sigma$. At each fixed log height
\eqref{eq:dampinc} gives
    \[
    w_{h\sigma}-\sigma w_{h\beta}
    \ge(\sigma-\beta)h/d-(\sigma-1)w_{h\beta}>0
    \quad\text{for }\beta=1+o(\sigma-1),\ \beta\ge1 ,
    \]
    since $w_{h\beta}\to w_h<h/d$ by \eqref{eq:phasebound} and $f_0>0$.
    For $f_0(s)=s^q$, $d<q<p^*-1$, we have
    $U_\sigma(t)=\sigma^{p/(q-d)}U_1(\sigma t)$, so
    $A_\sigma-A_1\asymp\sigma-1$ and
    $W_\sigma(A_1)\asymp(\sigma-1)^{1/p}$ by \eqref{eq:topexp}.

Under \eqref{eq:window}, the change in logarithmic slope can
be computed exactly when $A_1=\infty$. Put
$\lambda=\sup V\le(h/p)^p$ and let $y_H$ be the larger root of
$(H-dy)y^d=\lambda$. For $h<H\le h+1$,
    \begin{equation}\label{eq:rate}
        \sup_x(w_H(x)-w_h(x))=y_H-y_h
        \asymp_{n,p}\frac{H-h}{\sqrt{(h/p)^p-\lambda}+\sqrt{H-h}} .
    \end{equation}
    Indeed $w_H\ge y_H$ by Lemma~\ref{lem:subphase}. For $\delta=y_H-y_h$,
    $w_h+\delta$ is a supersolution at $H$, since
    \[
    H-h-d\delta+V\big(w_h^{-d}-(w_h+\delta)^{-d}\big)\le0
    \]
Here $x^{-d}-(x+\delta)^{-d}$ decreases for $x>0$.
The left hand side is therefore at most its value at
$w_h=y_h$, $V=\lambda$, which is zero by the two root identities.
Above
$y_H$ the derivative of the right hand side of the slope equation
with respect to the slope is at most $-1+\lambda/y_H^p<0$.
A positive excess of $w_H$ over $w_h+\delta$ would therefore
grow exponentially backwards. For either damping, translating
the slope by $x\mapsto x+b$, $b>0$, gives a subsolution since
$V$ is nondecreasing. By maximality the slope is nonincreasing,
and the equation and the lower bound by the larger root identify
its limit at $+\infty$. This proves the equality.
    For $R(y)=dy^p-hy^d+(h/p)^p$, $R(h/p)=0$ and
    $R'(y)\asymp y-h/p$ on $[h/p,(h+1)/d]$. Use
    $R(y_h)=(h/p)^p-\lambda$ and $R(y_H)-R(y_h)=(H-h)y_H^d$.
    For $f_0(s)=\lambda s^d$ the Busemann solution realizes this
    rate everywhere. At $\lambda=(h/p)^p$ a decrease of the
    coefficient by $\varepsilon$ likewise gives the square root
    rate at fixed curvature by \eqref{eq:roots}.

    Now fix a sum \eqref{eq:mix} with some $q_i>d$, so that
    $A=A_1<\infty$. Write
    \[
    V(s)=\lambda+\sum_i a_i s^{\gamma_i},\qquad
    \lambda\ge0,\quad a_i,\gamma_i>0,
    \qquad
    \nu=\begin{cases}1,&\lambda<(h/p)^p,\\1/2,&\lambda=(h/p)^p.\end{cases}
    \]
    \begin{proposition}\label{prop:pole-rate}
        We have $A>0$ exactly when $\lambda\le(h/p)^p$. In this
        case there is an integer $m\ge1$ such that, as $\tau\downarrow0$,
        \begin{align}
            A_{1+\tau}-A&\sim c\,\tau^{\nu/m},\qquad
            W_{1+\tau}(s)-W_1(s)\sim c_s\,\tau^{\nu/m}
            &&(0<s<A),\label{eq:pr-rate}\\
            \sup_{0<s\le A}(W_{1+\tau}(s)-W_1(s))
            &\asymp W_{1+\tau}(A)\asymp\tau^{\nu/(mp)} .\notag
        \end{align}
        All leading coefficients are positive. For a fixed sum, as
        we vary the reference curvature, $m=1$ except possibly at
        countably many curvatures with a positive pole.
    \end{proposition}

    \begin{proof}
        Necessity follows from Lemma~\ref{lem:firstzero} and
        \eqref{eq:localquotient}. Assume $\lambda\le(h/p)^p$.
        Parametrize the curvature by the larger root $b$ of
        $(h\sigma-db)b^d=\lambda$. Then $\sigma=(db+\lambda b^{-d})/h$
        and $b(1+\tau)-b_0\sim c_0\tau^\nu$, $b_0=b(1)$.

        \smallskip\noindent\textit{The condition at infinity.}
        For $y=(-U'/U)^d$ and $G=h\sigma\coth(\sigma r)$ the system is
        \[
        U'=-y^{1/d}U,\qquad y'=V(U)-Gy+d y^{p/d}.
        \]
For $r$ large and $s=U(r)$ small, we seek a graph
$y=\mathcal Y_b(r,s)$ along which $y-b^d$ decays exponentially.
The construction must also work when the two roots coalesce.
Put
\[
\Delta=pb-h\sigma\ge0,\qquad z(t)=y(r+t)-b^d,\qquad
U(r+t)=s\exp(-\int_0^t(b^d+z)^{1/d}).
\]
        The equation is
        \[
        z(t)=-\int_t^\infty e^{-\Delta(v-t)}
        \left[N_b(z)+\sum_i a_i U^{\gamma_i}
        -(G-h\sigma)(b^d+z)\right]\,\mathrm dv ,
        \]
        where $N_b(z)=d((b^d+z)^{p/d}-b^p)-pbz$, $z=z(v)$, and $U,G$
        are evaluated at $r+v$.
        In the norm $\sup_{t\ge0}e^{ct}|z(t)|$, $c>0$ small, the map
        is an analytic contraction on a small ball. In fact let
        $b,s^{\gamma_i},\eta=e^{-2\sigma r}$ vary independently near
        $b_0,0,0$ in $\mathbb C$. We may impose
        $\Re\Delta>-c/2$, $\Re(2\sigma),\Re(\gamma_i(b^d+z)^{1/d})>2c$.
Choose the analytic branches at $b_0>0$.
Then $N_b=O(z^2)$, and the remaining terms and their Lipschitz
bounds in the weighted norm are
$O(e^{-2cv}(\sum_i|s^{\gamma_i}|+|\eta|))$ pointwise at $v$, since
\[
\int_0^\infty|z|\le\|z\|/c \qquad\text{and}\qquad
G-h\sigma=2h\sigma\eta e^{-2\sigma v}/(1-\eta e^{-2\sigma v}).
\]
        Thus $\mathcal Y_b=b^d+z(0)$ is analytic in these variables,
        invariant by uniqueness, and
        \[
        |\mathcal Y_b-b^d|+|s\partial_s\mathcal Y_b|+|\partial_r\mathcal Y_b|
        \le C\left(\sum_i s^{\gamma_i}+e^{-2\sigma r}\right).
        \]

For a radial solution entering this region, set
$D=y-\mathcal Y_b(r,U)$. We claim that the solution stays
positive precisely when $D\le0$ at entry. By uniqueness it cannot
cross the graph, and a bounded $y$ excludes a finite zero.
If $D>0$ and the solution were entire, then
$b/2\le y^{1/d}\le G/d$ by the graph estimate and \eqref{eq:minheight}.
Writing $\mathcal Y=\mathcal Y_b(r,U)$, we subtract the
equation on the graph from that along the solution and obtain
\[
D'=d(y^{p/d}-\mathcal Y^{p/d})-GD
    +U(\partial_s\mathcal Y_b)(r,U)(y^{1/d}-\mathcal Y^{1/d}).
\]
The last term is $O(D\sum_i U^{\gamma_i}+De^{-2\sigma r})$.
Uniform convexity of $d y^{p/d}$ on this compact range gives
        \[
        D'/D\ge\Delta+c_1 D-C\left(\sum_i U^{\gamma_i}+e^{-2\sigma r}\right).
        \]
The error is integrable, so $D$ stays bounded below by a positive constant and then grows without bound.

For $\lambda<(h/p)^p$ small poles are admissible by \eqref{eq:localquotient}. At equality the integral equation yields
$$\mathcal Y_{b_0}(R,0)=b_0^d+h b_0^d e^{-2R}+O(e^{-4R}).$$
The homogeneous solution for $\lambda s^d$ has $y(R)<b_0^d$ since $y'<0$ at $y=b_0^d$. After division by the initial height $B$, the solutions converge on $[0,R]$ to this homogeneous solution from one as $B\downarrow0$. Hence $D(R)<0$ for small $B$.

\smallskip\noindent\textit{Dependence on the pole.}
Fix $R$ large and define 
$$P(B,b)=y(R)-\mathcal Y_b(R,U(R))$$ 
for the solution from $B$. This is analytic near $(A,b_0)$. Indeed the map \eqref{eq:polemap} with $J=\sinh^h(\sigma r)$ is an analytic contraction on a short interval even for complex $B,\sigma$ nearby. After factoring $t$ out of the inner ratio the remaining factor is close to $f_0(A)/n>0$ and uniformly Lipschitz in the function. Thereafter the system is analytic for $U,y>0$. Maximality implies
        \[
        P(A_\sigma,b(\sigma))=0,\qquad
        P(B,b_0)\sim c_1(B-A)^m\quad (B\downarrow A)
        \]
for some $m\ge1$, $c_1>0$, since $P(B,b_0)>0$ for $B>A$ nearby.

At $(A,1)$ set
        \[
        z=-\partial_B U/U',\quad v=-\partial_\sigma U/U',\quad
        D=\sinh^h r\,|U'|^p,\quad \chi=h/\sinh^2 r,\quad T=\sinh r\cosh r-r .
        \]
The speed variations at fixed height are $U'z',U'v'$. Since $G_r=-\chi$ and $\partial_\sigma G=\chi T$, differentiation gives
        \begin{equation}\label{eq:rad-var}
            d(Dz')'=-\chi Dz,\qquad d(Dv')'=\chi D(T-v).
        \end{equation}
Factoring out $t$ in \eqref{eq:polemap} as above, we obtain $z\sim C r^{-1/d}$, $z'\sim-z/(dr)$, $v=O(r)$ and $v'=O(1)$ as $r\downarrow0$. Thus the Wronskian has no initial term and
        \begin{equation}\label{eq:wronskian}
            dD(zv'-z'v)=\int_0^r\chi DTz
            =d\int_0^r T'Dz'-dT(r)D(r)z'(r).
        \end{equation}
Near zero $(v/z)'>0$ by the first integral. Since $v/z\to0$, $v>0$ there and $v'>0$ somewhere. At this fixed height the inequality $W_{1+\tau}\ge W_1$ forces $A_{1+\tau}-A\ge c\tau$ by Taylor expansion. If $z'$ first vanished at $r_0$ then $z(r_0)<0$ and $z''(r_0)>0$ by \eqref{eq:rad-var} and uniqueness. The last integral in \eqref{eq:wronskian} is negative there, so $v'(r_0)>0$. Just beyond $r_0$ both speed variations would be negative, contrary to the same comparison. Thus $z'<0$.

We claim that $P_b(A,b_0)<0$. At a double root $\sigma'(b_0)=0$, so the finite-interval solution has zero $b$-derivative. The partial derivative $\partial_b\mathcal Y_b(R,U(R))$, with the height held fixed in the differentiation, tends to $d b_0^{d-1}>0$ as $R\to\infty$. At a simple root with $m=1$, differentiating the zero set with $P_B>0$ gives $P_b<0$ since $A_{1+\tau}-A\ge c\tau$ and $b'(1)>0$.
If the root is simple and $m>1$, suppose $P_b=P_B=0$. Both variations then agree at $R$ and hence thereafter with those on the analytic graph initialized at the varying height $U(R)$. The contraction bounds give bounded variations of $y$ and $O(1+r)$ variations of $\log U$. Consequently $z,z',v,v'=O(1+r)$ while $D\asymp e^{-\Delta r}$ with $\Delta>0$. By \eqref{eq:rad-var} integrated from infinity, $Dz'=O((1+r)e^{-(2+\Delta)r})$. In \eqref{eq:wronskian} both boundary terms now vanish at infinity, contradicting $T'>0>z'$. Thus $P_b\ne0$ and the nearby extremal zeros force the negative sign.

The zeros therefore form an analytic arc $b(B)-b_0\sim c(B-A)^m$. This proves the pole asymptotic. The parameter pairs $(A_\sigma,b(\sigma))$ with $0<A_\sigma<\infty$ are covered by countably many such neighborhoods in the plane. In each one, $m>1$ requires a critical point of the nonconstant
analytic function $b(B)$, and these points are isolated. This proves countability. For fixed interior heights $z'<0$ gives \eqref{eq:pr-rate} if $\nu/m<1$. Otherwise $Z=v+cz$, $c=\lim(A_{1+\tau}-A)/\tau$, satisfies $Z'\le0$ by comparison. At a zero of $Z'$ we would have $Z''=0$, $Z=T$ by \eqref{eq:rad-var}, then $dZ'''=\chi T'>0$, impossible.

Along this arc the derivative of $|U'|^p$ at fixed height is uniformly bounded. Near the pole this follows from the same factorization in \eqref{eq:polemap} and $\partial_r|U'|^p=O(|U'|)$. On the tail $-U'=U y^{1/d}$, $y\asymp1$, and the derivative of $\log U$ at fixed radius is $O(1+r)$ as above, giving $O(s^p(1+|\log s|))$ at fixed height. Integration in $B$ and $|a-b|^p\le|a^p-b^p|$ give the upper bound. At the old pole \eqref{eq:topexp} gives $W_\sigma(A)^p\sim f_0(A)(A_\sigma-A)/(n\alpha)$.
\end{proof}

\begin{proposition}\label{prop:jump}
Let $n=3$, $p=2$ and $2<a<3$. For each $q<5$ sufficiently close to five there are $c_1,c_2>0$ such that for $f_0(s)=c_1s^a+c_2s^q$,
        \[
        0<\lim_{\sigma\uparrow1} A_\sigma<A_1,\qquad
        A_{1+\tau}-A_1\asymp\tau^{1/2},\qquad
        W_{1+\tau}(A_1)\asymp\tau^{1/4}.
        \]
We can choose the coefficients so that $A_{1-}/A_1\to0$ as $q\uparrow5$, where $A_{1-}$ denotes this left limit.
\end{proposition}

\begin{proof}
We first vary the curvature, and rescale the reaction at the end so that the jump occurs at $\sigma=1$. Put 
$$\delta=5-q\qquad\mbox{and}\qquad f_0(s)=s^q+\delta^{-(3-a)/2}s^a.$$ 
Write the pole as $B=t/\sqrt\delta$ and set
$$\epsilon=B^{-(q-1)/2},\quad \theta=\delta^{-(3-a)/2}B^{a-q}\quad \mbox{and}\quad \mu=\sigma\epsilon.$$ 
With $S_b(x)=\sinh(bx)/b$, $S_0(x)=x$, $S=S_\mu$ and $y(x)=S(x)U(\epsilon x)/B$ we have
        \[
        y''=\mu^2y-\sum_{i=a,q} c_i S^{1-i}y^i,\qquad c_q=1,\quad c_a=\theta,\quad y(0)=0,\quad y'(0)=1.
        \]
Uniformly for $t\ge c>0$, $0<\sigma\le C$, $\epsilon/\delta=t^{-2}+o(1)$ and $\theta/\delta=t^{a-5}+o(1)$. All estimates on finite intervals below hold also in small fixe complex neighborhoods of compact positive parameter sets where the limiting profile stays positive, using the local branches of the powers. Analyticity at zero follows from the integral equation for $y/x$.

Let $Q=(1+x^2/3)^{-1/2}$, $y_0=xQ$ and $X=\delta^{-1/2}$. For $e=y-y_0$ with $|e|\le y_0/2$ up to $X$, $S/x=1+O(\delta^2x^2)$ implies
        \[
        |e''|\le C Q^{q-1}|e|+
        C\delta x(Q^q|\log Q|+Q^a)+C\delta^2 .
        \]
Since $|e|\le x\sup_{[0,x]}|e'|$ and $x(Q^{q-1}+Q^a)$ is uniformly integrable, Gronwall's inequality gives $|e'|\le C\delta$ and $|e|/y_0\le C\sqrt\delta$. For small $\delta$ this improves the assumed bound, so the estimates hold up to $X$. To compute $y'(X)$, put $F_i=c_i S^{1-i}y^{i+1}/(i+1)$. The Pohozaev identity reads
        \[
        \left[x\left(\tfrac12(y'^2-\mu^2 y^2)+\sum_i F_i\right)
        -\tfrac12 yy'\right]'
        =-\mu^2y^2+\sum_i\left(\tfrac{5-i}2+
        (1-i)(xS'/S-1)\right)F_i .
        \]
At $X$, $y'=O(\delta)$ and $XF_i=O(c_i X^{2-i})=o(\delta)$. The curvature terms integrate to $O(\delta^2 X)$ since $x^2 F_i=O(1)$ on $[0,X]$. Thus by dominated convergence
        \[
        y(X)=\sqrt3+o(1),\qquad
        y'(X)/\delta=-(I_5+I_a t^{a-5})/\sqrt3+o(1),
        \]
where
\[
I_5=\tfrac16\int_0^\infty x^2 Q^6\,\mathrm dx
\quad\text{and}\quad
I_a=\tfrac{5-a}{a+1}\int_0^\infty x^2 Q^{a+1}\,\mathrm dx.
\]
Positivity on the rest of the ray requires 
$$y'(X)+\mu y(X)\ge0,$$ 
since $e^{-\mu x}(y'+\mu y)$ is nonincreasing while $y>0$. Thus admissible $t\ge c$ stay bounded, and every limit point satisfies
        \[
        \sigma\ge g(t)=(I_5t^2+I_at^{a-3})/3 .
        \]
The function $g$ tends to infinity at both ends and has a unique nondegenerate minimum at $t_*$.

Near $(t_*,g(t_*))$ let $R=\delta x$, $Y(R)=y(R/\delta)$, $\ell=\mu/\delta$, $b=\sigma/t^2$. Then
        \[
        Y''=\ell^2 Y-\sum_i c_i\delta^{i-3}S_\ell^{1-i}Y^i.
        \]
On $[\sqrt\delta,R_0]$, $R_0$ large and fixed, the nonlinear coefficients have $L^1$ norms $O(\delta^{(q-4)/2})$ and $O(\delta^{(a-2)/2})$. By variation of constants $Y$ differs by $o(1)$ in $C^1$ from
        \[
        Y_*=\sqrt3\cosh(bR)-(I_5+I_a t^{a-5})S_b(R)/\sqrt3 .
        \]
Indeed $Y_*=\sqrt3 e^{-bR}$ at the minimum, so the estimate continues while $|Y-Y_*|\le\frac12\min|Y_*|$, also for complex parameters nearby. Cauchy's estimates give convergence with two parameter derivatives at $R_0$.

There $r=\epsilon R_0/\delta$, $U=B\delta Y/S_\ell=O(\sqrt\delta)$. The graph in Proposition~\ref{prop:pole-rate} applies uniformly. Indeed, its contraction argument uses the coefficients only through $a_i U^{\gamma_i}$. Here $U^{q-1}$ and $\delta^{-(3-a)/2}U^{a-1}=O(\delta^{a-2})$ both tend to zero. When these two parameters vanish, the logarithmic slope is $\sigma(1+\coth(\sigma r))$ from the decaying harmonic function $e^{-\sigma r}/S_\sigma(r)$. Thus $-U'/U\le\mathcal Y_{2\sigma}(r,U)$ is equivalent to
        \[
        0\le Y'(R_0)+\ell Y(R_0)+o(1)
        =\sqrt3 e^{bR_0}(\sigma-g(t))/t^2+o(1)
        \]
        with errors in $C^2$ by the same analytic bounds.
At $\sigma=g(t)$ the limiting expression has positive
$\sigma$-derivative. Thus near $(t_*,g(t_*))$ admissibility is
equivalent to $\sigma\ge g_\delta(t)$, where $g_\delta\to g$ in $C^2$.
Write $t_\delta$ for its local minimum point and
$\sigma_\delta=g_\delta(t_\delta)$. For any fixed $0<c<t_*$
the necessary limit inequality excludes all $t\ge c$ outside
this neighborhood when $\sigma\le\sigma_\delta$ and $\delta$ is
small. Hence at $\sigma_\delta$ the largest pole is
$t_\delta/\sqrt\delta$, while just below $\sigma_\delta$ all
admissible poles are less than $c/\sqrt\delta$. Small poles
are admissible there. Dividing the reaction by $\sigma_\delta^2$
moves the jump to one. Since $c$ is arbitrary, $A_{1-}/A_1\to0$.
The minimum is nondegenerate, so $m=2$ and
Proposition~\ref{prop:pole-rate} gives both rates.
    \end{proof}

For this sum take $\sigma_j\uparrow1$ and reference sources $\sigma_j^{-2}f_0$. At curvature $-1$ their poles tend to $A_{1-}$ and their speeds at $0<s<A_{1-}$ tend to those of the solution from $A_{1-}$ for $f_0$, strictly less than $W_1(s)$ by rigidity. The solution from $A_1$ for $f_0$ has $k=0$ and $\varepsilon\to0$ relative to these reference sources, since $V$ is bounded on $(0,A_1]$. Multiplying its metric by $\sigma_j^2$ gives $\varepsilon=0$ and $k\to0$ with the same limiting excess. Thus even at a fixed interior height neither error admits an additive bound in \eqref{eq:sharp} tending to zero uniformly in the coefficients of these two powers.

\medskip\noindent\textit{Optimality of the Lorentz index.}

For the role of $L^{n,1}$ in local gradient continuity, see
Kuusi and Mingione \cite{KM}. We show that replacing $L^{n,1}$
by $L^{n,q}$ with $q>1$ in Theorem~\ref{stability} can destroy
the comparison even when the error is nonnegative. Fix a mixture with all $q_i>d$ and the selected radial solution $U$ on $\mathbb H^n$. In normal coordinates at a regular point $o$ let $\partial_1$ point along $\nabla U(o)$. For $r=|x|$ put
    \[
    z=(r^2+R^2e^{-2j})^{1/2},\quad L=\log(R/z),\quad
    a_j=2\eta/j,\qquad \phi_j=a_j\chi(x)(x_1 L-C_0 z),
    \]
where $\chi$ is supported in $B_{R/2}$ and equals one on $B_{R/4}$. For $v=\log U+\phi_j$, $A_v=-\Delta_p v-d|\nabla v|^p$, we claim
\begin{align}
c a_j/z\le A_v-V(U)&\le C a_j/z &&(r<R/4),\label{sign}\\
|A_v-V(U)|&\le C_R a_j &&(R/4\le r<R/2).\notag
\end{align}
Indeed $|\nabla\phi_j|\le C\eta$ for large $j$, so for small $\eta$ the gradients stay in a fixed annulus. In the inner ball $|D^2(x_1 L)|\le C/z$ and $D^2z=z^{-1}(I-x\otimes x/z^2)$ is nonnegative with $n-1$ eigenvalues $1/z$. Its trace against $I+(p-2)e\otimes e$ is bounded below by $c/z$ for every unit $e$. Choose $C_0$ large. The errors from normal coordinates and from varying the gradient in the coefficients are bounded by $C(C_0)a_j(1+L)$. We absorb them by taking $R$ small, since $z(1+L)\le R$. On the cutoff annulus all derivatives through order two are $O_R(a_j)$.

Since $\|\phi_j\|_\infty\le C_Ra_j$, choose $M$ large and set $u_j=\exp(v-Ma_j)\le U$. On the cutoff annulus $sV'(s)$ is bounded below by a positive constant between these heights, so, for sufficiently large $M$
$$V(U)-V(u_j)\ge C_R a_j.$$ 
Since $sV'(s)$ is bounded on $(0,A]$,
    \[
    b_j=-\Delta_p u_j-f_0(u_j),\qquad
    c a_j\mathbf1_{B_{R/4}}/z\le b_j/u_j^d=A_v-V(u_j)
    \le C_Ra_j(1+\mathbf1_{B_{R/2}}/z).
    \]
The function $b_j$ is continuous. We take the actual reaction to be $f_j(x,s)=f_0(s)+b_j(x)$ and put $b=0$ in \eqref{eq:stability-data}. On each ball of fixed radius the normalized decreasing rearrangement of $\mathbf1_{B_{R/2}}/z$ is bounded by $C_R\min(e^j,s^{-1/n})$, $0<s<1$, by volume comparison in normal coordinates. The reverse bound holds on $B_{R/4}(o)$. Splitting the Lorentz integral at $s=e^{-nj}$ gives, uniformly in the center for the upper estimate,
    \[
    \|b_j/u_j^d\|_{L^{n,q}}\le C_q a_j j^{1/q}\to0\quad(1<q\le\infty), \qquad \|b_j/u_j^d\|_{L^{n,1}(B_{R/4}(o))}\ge c_R\eta.
    \]
Yet $u_j(o)\to U(o)$ and $|\nabla\log u_j|(o)=|\nabla\log U|(o)+2\eta$. Choose $\sigma>1$ close enough to one by right continuity at
$U(o)$. Continuity in height then gives $|\nabla u_j|(o)>W_\sigma(u_j(o))$ for all large $j$.

For $q<d$ even nonexistence is unstable under a small signed error measured along the solution. Take $f_0(s)=s^q$ and let $v$ solve $-\Delta_p v=\lambda v^d$ radially from one on hyperbolic space, where $0<\lambda<(h/p)^p$. For $j>1$ put
    \[
    u=j+v,\qquad f(x,s)=\lambda v(x)^d(s/(j+v(x)))^q .
    \]
Then $-\Delta_p u=f(x,u)$, $k=0$ and for $b=0$, $\varepsilon\le j^{q-d}+\lambda j^{-d}\to0$, although $A_\sigma=0$ for every $\sigma>0$ by Lemma~\ref{lem:overlap} on each space form.

Even when $H_*=0$, the bound on $\inf_M u$ in Theorem~\ref{thm:unified}(1) cannot in general be dropped. Keep $v$ and $u=j+v$ as above and put
    \[
    f_0(s)=a\min(s^q,1),\quad d<q<p^*-1,\quad
    \frac{d^dpa}{q+1}>(2h)^p,\qquad f(x,s)=\lambda v(x)^d .
    \]
Here \eqref{upper} holds with $\Lambda=q+1$. By \eqref{eq:critbounds}--\eqref{eq:localquotient}, $H_*=0$ and $H_{f_0}>2h$, so $0<A_2<\infty$ by Proposition~\ref{prop:models} after scaling. Yet $\varepsilon\le(a+\lambda)j^{-d}\to0$ and $\inf_M u=j>A_2$ for large $j$.

\section{Almost rigidity and strict comparison}\label{sec:almost}

We prove Theorem~\ref{thm:near} and \eqref{eq:fixed}. Away from
a model maximum we propagate the gradient deficit from one point.
At a radial maximum the speed vanishes, and we use the volume
of concentric balls instead.

\subsection{Propagation of near equality and volume estimates}

For a decreasing profile $U$ with damping $G$, put $w=-U'/U$, $\omega=(-U')^d$, $z=U^{-1}(u)$ and $y=|\nabla z|^p$.
Whenever the gradient comparison holds, $z$ is $1$-Lipschitz by
the truncation argument in Section~\ref{sec:exact}.
At heights where $U'\ne0$ we have
$|\nabla u|^{p-2}\nabla u=-\omega(z)|\nabla z|^{p-2}\nabla z$.
Taking the divergence, we obtain
    \begin{equation}\label{eq:z-lap}
        \Delta_p z=G(z)y+\frac{f_0(u)(1-y)+b(x,u)+u^d E}{\omega(z)} .
    \end{equation}

\begin{proposition}\label{prop:quant-regular}
Let $u$ and $U=U_\sigma$ be as in Theorem~\ref{stability}. Fix $R,r_0>0$. In the radial case assume $z\ge r_0$ on $B_R(o)$. Then for some $\eta>0$,
        \begin{equation}\label{eq:propagated}
            \fint_{B_R(o)}\left(1-y+\mathbf1_{\{y>1-\eta\}}|\nabla y|
            +|\Delta_p z-G(z)|+\frac{b(x,u)}{u^d}\right)
            \le C\big(1-y(o)+k+\varepsilon\big) .
        \end{equation}
The constants depend only on $n,p,Q,R,r_0$.
\end{proposition}

\begin{proof}
We first record how to use \eqref{eq:stripmean} for any profile with $w\asymp1$ and bounded $G,G',w'$ on a fixed neighborhood of the ball. Write $P=w^p(y-1)$ and suppose \eqref{eq:stripweak} holds with exponent $i=1$ or $2$ and error $\delta$. Then
        \[
        \fint_{B_R(o)}
        \left(1-y+\mathbf1_{\{y>1-\eta\}}|\nabla y|+(b(x,u)/u^d)^i\right)
        \le C(1-y(o)+k+\varepsilon+\delta).
        \]
Choose $\eta$ so small that $P>-m'$ wherever $y>1-\eta$.
There $|\nabla y|\le C(|\nabla P|+1-y)$, so \eqref{eq:stripmean}
gives the estimate on a smaller ball. Along a minimizing segment
from $o$, advance by less than a quarter of this smaller radius.
The ball of a quarter of that radius about the next point lies
in the preceding ball and by doubling has a fixed fraction of its
volume. We choose the new center in this smaller ball where $1-y$
is at most a fixed multiple of its previous mean. The covering
argument of Lemma~\ref{lem:minflux} bounds the number of steps and
balls. For $i=1$ we recover the estimate for $|\Delta_p z-G(z)|$
from \eqref{eq:z-lap}, \eqref{eq:boundV} and the mean bound for $|E|$.

For the selected profile we verify \eqref{eq:stripweak} with $i=1$, $\delta=0$. By \eqref{sc:algebra} and $G'+G^2/h=h\sigma^2$ it
suffices to bound the coefficient of $D$ in \eqref{eq:gain} away
from zero at $t=w$. For constant damping this follows from $G/p\le w\le G/d$, \eqref{eq:speed} and the constant damping calculation following \eqref{eq:monocrit}. In the radial case put $c=\sigma\coth(\sigma r)$ and $T=V(U)/w^d$. On $r\ge r_0/2$, Theorem~\ref{local} on the model bounds $w,V(U)$ from above. We also have $w\ge c_0>0$ by the argument of \eqref{eq:away-pole} for poles decreasing to $A_\sigma$. Indeed $V(A_\sigma)\ge(h\sigma/p)^p$ and \eqref{eq:topexp} separates these radii from the top height. The slope equation now bounds $w'$.

For the entry $\sqrt3$ in $\mathcal B$,
\[
(h+2)c-T\ge 2c-\sigma/\sinh(\sigma r)\ge\sqrt3
\]
by \eqref{eq:speed}. At infinity $2c-\sigma/\sinh(\sigma r)$ is bounded away from $\sqrt3$. On compact subintervals of $r>0$
the first inequality is strict by a uniform amount. Indeed, on $[r/4,r/2]$ we have
$$f_0(U(v))/f_0(U(r))\ge (U(r/2)/U(r))^d\ge1+c_1$$
by \eqref{eq:window} and the lower bound on $w$.

Under \eqref{eq:powerb}, Lemma~\ref{lem:no-return} gives 
$$Z=T+dw-(h+\theta)c\le0\qquad\mbox{and}\qquad \theta=2-\beta_p.$$ 
The gaps for the last two entries are $\beta_p(c-1)-Z$ and $\beta_p(T-Z)/(h+\theta)-Z$, respectively. In fact $dw\le hc$, since otherwise
$$(w^d)'=V(U)+(dw-hc)w^d$$ 
forces blow-up at finite radius. Thus $T-Z\ge\theta c$. For the first gap we claim 
$$\limsup_{r\to\infty}(w^d)'(r)\le0\quad \mbox{uniformly}.$$ 
The logarithmic derivative $\gamma$ of $V$ in Lemma~\ref{lem:no-return} satisfies
        \[
        -(V(U))'=w\gamma V(U),\qquad
        \gamma V(U)\ \text{nonincreasing},\qquad \gamma V(U)\le C/r
        \quad(r\ge2).
        \]
Indeed, integrate on $[r/2,r]$ and use $w\ge c_0$ there. Thus $V(U)$ has oscillation tending to zero on translates of each fixed interval. By the slope equation, from any sequence of translates to infinity we can extract a subsequence for which $w^d$ converges in $C^1_{\rm loc}$ to a bounded positive entire solution of
        \[
        Y'=a+dY^{1+1/d}-h\sigma_*Y ,
        \]
where $a,\sigma_*$ are limits of $V(U)$ and $\sigma$. If $Y'>0$ at one point, uniqueness makes $Y$ increasing on the
whole line. Its two limits must be distinct zeros of the right
hand side, which by convexity is nonpositive between them.
This proves the claim. Since $(w^d)'/w^d=Z+\theta c$ and $w\ge c_0$,
we have $Z\le-\theta/2$ for all sufficiently large radii.
\end{proof}

For Theorem~\ref{thm:near} take $\sigma_j=1+C(k_j+\varepsilon_j)$
and $z_j=U_{\sigma_j}^{-1}(u_j)$, with $U_{\sigma_j}(0)=s$
in the Busemann case. By Section~\ref{sec:exact} the profiles
eventually have the same type and converge locally in $C^1$ to $U$.
Thus $z_j(o_j)\to U^{-1}(s)$ and $\operatorname{Lip}(z_j)\le1$.
For centers in a bounded set the measures $\mu_j=\mathrm{vol}_{g_j}/|B_1(o_j)|$ assign to balls of any fixed
positive radius masses bounded above and away from zero, by the
covering argument of Lemma~\ref{lem:minflux}. Hence we have uniform
packing bounds and pointed measured precompactness. On each
convergent subsequence we pass to a further subsequence on which
$z_j$ and $u_j$ converge locally uniformly. The limiting space is
proper and the limiting measure has full support.

We use the following consequence of near equality on $B_R(o_j)$.
Suppose $|\nabla z_j|\le1$, the weak $p$-Laplacian of $z_j$ has a
locally integrable density, and
\[
 \int_{B_R(o_j)}\big(1-|\nabla z_j|^p+(|\Delta_p z_j|-C)_+\big)
 \,\mathrm d\mu_j\longrightarrow0 .
\]
Then, for each choice of sign,
    \begin{equation}\label{eq:both}
        \sup_{B_R(o_j)} \big(\pm(z_j-z_j(o_j))\big)\longrightarrow R .
    \end{equation}
Otherwise, for one sign the supremum is at most $(1-2\eta)R$ on a subsequence. Test $\Delta_p(\pm z_j)$ with $(e^{Lv}-1)_+$, where $$v=\pm(z_j-z_j(o_j))-(1-\eta)\operatorname{dist}(o_j,\cdot)+\eta R/2.$$
The test vanishes near the boundary. On $\{v>0\}$ the gradient term divided by $Le^{Lv}$ is at least 
$$|\nabla z_j|^p-(1-\eta)|\nabla z_j|^{p-1} \ge\eta-(1-|\nabla z_j|^p).$$
Thus for fixed $L>0$ the hypotheses give
    \[
    (L\eta-C)\int_{v>0} e^{Lv}\,\mathrm d\mu_j\le o(1).
    \]
This fails for $L>C/\eta$ since $\{v>0\}$ contains a fixed small ball.

If $W(s)>0$, then $y_j(o_j)\to1$ by \eqref{eq:onepoint}. In the radial case put $a=U^{-1}(s)$. There are points $p_j$ with
\begin{equation}\label{eq:polefind}
z_j(p_j)\to0,\qquad \operatorname{dist}(p_j,o_j)\to a.
\end{equation}
For $a=0$ take $p_j=o_j$. If $a>0$, fix $R>a$. A uniform lower bound for $z_j$ on $B_R(o_j)$ along any subsequence would give \eqref{eq:both} by \eqref{eq:propagated}. The negative sign is
impossible since $z_j\ge0$ and $z_j(o_j)\to a$. Thus the infima tend to zero. Let $R\downarrow a$ diagonally and use $\operatorname{dist}(p_j,o_j)\ge z_j(o_j)-z_j(p_j)$.

\begin{proposition}\label{prop:quant-pole}
In Theorem~\ref{stability} suppose $A_\sigma<\infty$ and $a=z(o)\le1$. Write $\mathcal V(t)=\int_0^t\sinh^h r\,\mathrm dr$ and $D_R(o)=\sup_{0<t<R}\big||B_t(o)|/|B_R(o)|-\mathcal V(t)/\mathcal V(R)\big|$. Then $a\asymp(1-u(o)/A_\sigma)^\alpha$ and for each $R>0$,
\begin{equation}\label{eq:quant-pole}
D_R(o)+\fint_{B_R(o)}\left(|z-\operatorname{dist}(o,\cdot)|+\frac{b(x,u)}{A_\sigma^d}\right)\le C(a+k+\varepsilon),\qquad C=C(n,p,Q,R).
\end{equation}
\end{proposition}
    
\begin{proof}
Normalize $A_\sigma=1$ and use the notation of \eqref{eq:sep-flux}.
By \eqref{eq:localquotient}, Proposition~\ref{prop:models}
and Theorem~\ref{local}, $(h\sigma/p)^p\le V(1)\le C$. The bound on $w$ keeps $U$ uniformly
positive on bounded intervals. Integrating
$\omega'+h\sigma\coth(\sigma t)\omega=f_0(U)$ from the pole, we obtain
$\omega(t)\asymp t$ and $|\omega'|\le C_R$ on $[0,2R+3]$.
Integrating $-U'=\omega^{1/d}$ yields $1-U(a)\asymp a^{p/d}$.
Fix $r_0<1/4$ with $\omega'\ge c>0$ up to $3r_0$.

We prove for any $R\ge1$, with $e=a+k+\varepsilon$,
        \begin{equation}\label{eq:radialnear}
            \mathcal D(\widetilde B_R)+\int_{\widetilde B_R}
            (|z-r|+b(x,u))\,\mathrm d\mu\le C_R e .
        \end{equation}
Here \eqref{eq:sep-flux} holds up to $2R$ by the same integration, using $G\ge h\coth r$ and omitting the $\tau$ term. For $a\ge r_0$ average it over $(R,2R)$, since the boundary integrand is bounded. Otherwise put $L(t)=\int_{r=t}(t+a-z)\,\mathrm dS\ge0$. Up to $2r_0$ the boundary integrand is at least $c(t+a-z)-Ca$, so $\int_0^{2r_0}L\le Ce$ by coarea. On $[r_0,2R]$, $S(t)\le C_R$ by \eqref{eq:area-near}, and
        \[
        \mathcal D(\widetilde B_t)+\int_{\widetilde B_t}b\,\mathrm d\mu
        +c_R\int_{r=t}(1-\partial_r z)\,\mathrm dS\le C_R(L(t)+e).
        \]
Indeed $|\omega(z)-\omega(t)|\le C_R(t+a-z+a)$ and $1-|\xi|^{p-2}\xi_1\ge c_p(1-\xi_1)$ for $|\xi|\le1$, by $|\xi|^{p-2}\xi_1\le\xi_1^{\min(d,1)}$ if $\xi_1\ge0$. Polar comparison gives $L'\le H_k L+\int_{r=t}(1-\partial_r z)\,\mathrm dS$ as measures, since a cut time contributes a nonpositive jump. Thus $L'\le C_R(L+e)$ on $[r_0,2R]$. Start at a Lebesgue point in $(r_0,2r_0)$ with $L\le Ce$. Gronwall's inequality bounds $L$ thereafter by $C_R e$. Integrating in $t$ and using $|z-t|\le t+a-z+a$ gives \eqref{eq:radialnear}.

Write $S=J_km$, $J_k=(\sinh t)^{h+C_0 k}$ and $\mathcal V_k(t)=\int_0^tJ_k$. The radial image of $\mathcal D$ is $\omega J_k(-\mathrm dm)$ and $m$ is nonincreasing. For $0<t\le R$,
\[
0\le\widetilde\mu(\widetilde B_t)-m(R-)\mathcal V_k(t) \le\int_{(0,R)}\mathcal V_k\,(-\mathrm dm) \le C_R\mathcal D(\widetilde B_R)
\]
since $\mathcal V_k(s)\le sJ_k(s)$. By integration, $\mathcal V_k(t)/\mathcal V_k(R)$ differs from $\mathcal V(t)/\mathcal V(R)$ by at most $C_Rk$ for $0<t\le R$. For $R<1$ we use \eqref{eq:radialnear} at radius one. Finally, 
$$S(t)/\widetilde\mu(\widetilde B_t) \le J_k(t)/\mathcal V_k(t)\le C_R/t\qquad \mbox{and} \qquad 0\le\vartheta\le Ck.$$ 
Thus returning to the original balls and measures changes the ratios by at most $C_Rk$. For the integral use \eqref{eq:radialnear} on a larger ball.
\end{proof}

\subsection{The limiting metric and measure}

\begin{proof}[Completion of the proof of Theorem~\ref{thm:near}]
Pass to a convergent subsequence. Apply \eqref{eq:ricone} on balls
whose radii tend to infinity. Since $\|\vartheta_j\|_\infty\to0$,
the conformal metrics and measures
$\widetilde\mu_j=e^{2\vartheta_j}\mu_j$ give the same limit.
In the radial case take $t_j$ to be the conformal distance from
$p_j$ in \eqref{eq:polefind}. The centers $p_j$ stay at bounded
distance from $o_j$, so the two unit ball normalizations are
uniformly comparable. Thus \eqref{eq:radialnear} gives
$z_j-t_j\to0$ locally in $L^1$. The Lipschitz bounds and the
lower volume bounds on balls of fixed radius make the convergence
locally uniform. In the Busemann case put $t_j=z_j$. Put $F_j=\phi(t_j)$, where $(\phi,\eta)=(\cosh,1)$ or $(\exp,0)$, respectively. In the original metric we have locally
\begin{equation}\label{eq:almost-linear}
            |\nabla F_j|^2-F_j^2+\eta\to0\ \text{in }L^1,\qquad
            (\Delta-n)F_j=\operatorname{div}Z_j+\xi_j,\qquad
            \|Z_j\|_2+|\xi_j|(B)\to0 .
\end{equation}
Here measures are relative to $\mu_j$. Indeed in the radial case
$|\nabla t_j|=e^{\vartheta_j}$ almost everywhere and \eqref{eq:area-near}
gives, with $\mathcal D$ normalized by $\mu_j$,
        \[
        ((\Delta-n)F_j)\,\mathrm d\mu_j
        =((n+C_0k_j)e^{2\vartheta_j}-n)F_j\,\mathrm d\mu_j
        -\frac{\sinh t_j}{\omega(t_j)}\,\mathrm d\mathcal D .
        \]
Since $\omega(t)\asymp t$ near zero, the ratio is locally bounded and \eqref{eq:radialnear} applies. In the Busemann case we set
$$Z_j=F_j(\nabla z_j-|\nabla z_j|^{p-2}\nabla z_j).$$ 
Then
\[
 \operatorname{div}(\nabla F_j-Z_j)=F_j(\Delta_p z_j+y_j).
\]
Here $0\le y_j\le1$ and \eqref{eq:propagated} gives $y_j\to1$ and $\Delta_p z_j\to h$ locally in $L^1$. Thus $Z_j\to0$ locally in $L^2$ and $h+1=n$ gives \eqref{eq:almost-linear}.

On a larger ball $B$ we solve $\Delta q_j=nq_j$ with
$q_j-F_j\in W^{1,2}_0(B)$. Testing with $(q_j)_-$ and
$(q_j-\sup_B F_j)_+$ gives $0\le q_j\le\sup_B F_j$.
Indeed both tests belong to $W^{1,2}_0(B)$, as is seen by
approximating $q_j-F_j$ by compactly supported functions
before truncation.
We approximate $q_j-F_j$ in $W^{1,2}_0(B)$ by smooth compactly
supported functions, composing them with a smooth bounded function
equal to the identity on $[-2\sup_B F_j,2\sup_B F_j]$. Using these
as tests in the difference equation, we bound the measure term
by $C|\xi_j|(B)$ before passing to the limit and obtain
\[
 \int_B\big(|\nabla(q_j-F_j)|^2+n|q_j-F_j|^2\big)\,\mathrm d\mu_j
 \le\|Z_j\|_2\|\nabla(q_j-F_j)\|_2+C|\xi_j|(B).
\]
Absorbing half the gradient term proves $\|q_j-F_j\|_{W^{1,2}}=o(1)$.
With $S=|\nabla q|^2-q^2+\eta$, $D=\nabla^2q-qg$, suppressing $j$,
we obtain $S\to0$ in $L^1$ and, by Bochner's formula,
        \begin{equation}\label{eq:bochnear}
            \tfrac12\Delta S\ge |D|^2-\rho_1|\nabla q|^2 .
        \end{equation}

On a small fixed ball $B_r$ take as in \eqref{eq:heat} $$\psi=1+4(\lambda-\Delta)^{-1}\rho_1,$$ 
so $1\le\psi\le1+Ck\le2$. For $M=1+\sup_{B_r}q^2$ and $W=(S+M)/\psi$,
        \[
        \operatorname{div}(\psi^2\nabla W)=\psi\Delta S-(S+M)\Delta\psi \ge 2\psi|D|^2-Cr^{-2}kW ,
        \]
since $4-2\psi\ge0$ and $S+M\ge|\nabla q|^2$. Thus $\Phi=(W-M)_++k$ satisfies 
$$\operatorname{div}(\psi^2\nabla\Phi)\ge-Cr^{-2}\Phi.$$
Since $(W-M)_+\le S_+$ and $S_+\le C\Phi$ with $M$ bounded on the fixed ball, \eqref{eq:kmean} gives
        \[
        m:=\sup_{B_{3r/4}} S_+\le C\sup_{B_{3r/4}}\Phi
        \le C\fint_{B_r}\Phi\le C\left(k+\fint_{B_r}|S|\right)=o(1).
        \]
In particular $|\nabla q_j|$ is locally bounded. The lower bounds for ball volumes now give $q_j-F_j\to0$ locally uniformly.

On $B_{3r/4}$ let $P=M+m+k-W$. Then $P\ge k$, $\fint_{B_{3r/4}}P=o(1)$, and
        \[
        \operatorname{div}(\psi^2\nabla P)\le Cr^{-2}P-2\psi|D|^2.
        \]
By \eqref{eq:absorption-powers} with exponent two and $s=r/8$, we have
\[
r^2\fint_{B_s}|D|^2\le C\inf_{B_{3s}}P=o(1).
\]
Since $q$ and $|\nabla q|$ are locally bounded, the formula for the Hessian under a conformal change gives
\[
 |(\widetilde\nabla^2q-q\widetilde g)-D|\le C(|\nabla\vartheta|+k)
\]
on each fixed ball. Testing $-\Delta\vartheta\ge-O(k)$ from the construction of \eqref{eq:ricone} with $(\sup\vartheta-\vartheta)$ times a squared cutoff gives $\int|\nabla\vartheta|^2=o(1)$ locally. Hence
\begin{equation}\label{eq:hessnear}
\int|\widetilde\nabla^2 q_j-q_j\widetilde g_j|^2\,
\mathrm d\widetilde\mu_j\to0\qquad\text{locally}.
\end{equation}
A diagonal choice of the Dirichlet balls ensures all these convergences and local bounds on every fixed ball.

Write $(X,\mu,t)$ for the limit space, measure and coordinate, $I=(0,\infty)$ or $\mathbb R$ respectively. Locally on $t\in I$ the fields $\mathcal X_j=\widetilde\nabla q_j/\phi'(t_j)$ satisfy
        \begin{equation}\label{eq:vnear}
            \mathcal X_j t_j\to1,\qquad
            \operatorname{div}_{\widetilde\mu_j}\mathcal X_j-
            h\,\frac{\phi(t_j)}{\phi'(t_j)}\to0\quad\text{in }L^1 ,
        \end{equation}
Indeed the first limit follows from \eqref{eq:almost-linear} and
$\nabla(q_j-F_j)\to0$ locally in $L^2$. For the second, use
$\widetilde\Delta_\varphi q_j=e^{-2\vartheta_j}nq_j$ to write
\[
 \operatorname{div}_{\widetilde\mu_j}\mathcal X_j
 =\frac{e^{-2\vartheta_j}nq_j-\phi''(t_j)\mathcal X_jt_j}
        {\phi'(t_j)}
\]
and recall that $\phi''=\phi$.

For any $a\in X$ with $t(a)\in I$ we may choose $a_j\to a$ such that, writing $\ell_j$ for conformal distance to $a_j$,
        \begin{equation}\label{eq:cosheqn}
            \langle\widetilde\nabla q_j,\widetilde\nabla\cosh \ell_j\rangle
            -q_j\cosh \ell_j+q_j(a_j)\to0\quad\text{in }L^1_{\rm loc}.
        \end{equation}
Along a unit speed minimizing segment from $x$ to $a_j$ the
expression on the left is
\[
 \int_0^{\ell_j}\sinh(\ell_j-s)(q_j''-q_j)\,\mathrm ds .
\]
Its mean absolute value over pairs of endpoints in any fixed ball
tends to zero by \eqref{eq:hessnear}. We follow Cheeger and Colding
\cite[proof of Theorem~2.11, pp.~199--200]{CheegerColding}
and integrate over the second half
of the segment in polar coordinates from $x$. For
$\ell_j/2\le s\le\ell_j$ we have
$J_\varphi(\ell_j,\xi)\le C J_\varphi(s,\xi)$ by \eqref{eq:ray-lap}.
Interchange the endpoints for the first half. To choose $a_j$,
restrict the second endpoint to a ball about an approximation to
$a$. Its measure is bounded below for each fixed radius. Let this
radius tend to zero diagonally as the first ball increases.

With $v=t(a)$, $\ell=\operatorname{dist}(x,a)$ put
        \begin{equation}\label{eq:angles}
            C(x,a)=
            \begin{cases}
                (\cosh t\cosh v-\cosh\ell)/(\sinh t\sinh v),&\phi=\cosh,\\
                2e^{-t-v}(\cosh\ell-\cosh(t-v)),&\phi=\exp .
            \end{cases}
        \end{equation}
For any finite list of such points $a^1,\ldots,a^m$ write $C^k=C(\cdot,a^k)$ and form $C_j^k$ on $M_j$ with the preceding choices. Since
        \[
        \mathcal X_j\cosh\ell_j=
        \frac{\phi(t_j)\cosh\ell_j-\phi(t_j(a_j))}{\phi'(t_j)}
        +o_{L^1}(1),
        \]
differentiation in \eqref{eq:angles} gives $\mathcal X_j C_j^k\to0$ locally in $L^1$. For $\chi\in C^1_c(I)$ and $P\in C^1_c(\mathbb R^m)$, test \eqref{eq:vnear} with $\chi(t_j)\phi'(t_j)^{-h}P(C_j^1,\ldots,C_j^m)$. Bounds on $t_j$ in a compact subinterval of $I$ and on $C_j^1$ bound the distance to $a_j^1$, so these tests have uniformly bounded support. Since 
$$(\phi'^{-h})'=-h(\phi/\phi')\phi'^{-h},$$ 
the zeroth order terms cancel in the limit. We obtain
        \[
        \int\chi'(t)P(C^1,\ldots,C^m)\phi'(t)^{-h}\,\mathrm d\mu=0 .
        \]
For each $P$ the resulting measure in the height variable has zero distributional derivative on $I$, hence is a constant multiple of Lebesgue measure. Thus $(t,C^1,\ldots,C^m)$ sends $\phi'(t)^{-h}\mu$ on $\{t\in I\}$ to a product of $\mathrm dt$ with a measure on $\mathbb R^m$. The map is proper by the same distance bound and therefore has closed image. By full support this image is the support of the product. Every list of values occurring at one height consequently occurs at every height in $I$.

Write $x\sim y$ if $\operatorname{dist}(x,y)=|t(x)-t(y)|$, equivalently $C(x,y)=1$ or $0$ in the respective cases. The list $(x)$ produces a point equivalent to $x$ at any height. If $x\sim y$, transfer the values at $x$ for the pair $(y,a)$ to height $t(y)$. The first value forces the new point to be $y$, so $C(x,a)=C(y,a)$ for every $a$ of positive radial height, or every $a$ in the exponential case. This proves transitivity.
Two equivalent points at the same height have distance zero, which gives uniqueness. Properness and uniqueness give continuous
dependence on $(x,v)$ of the point equivalent to $x$ at height $v$.
We thus identify $\{t\in I\}$ with $I\times Y$, where $Y=\{t=1\}$.

By symmetry $C$ depends only on the two projections to $Y$. The functions $C(\cdot,a)$ for a countable dense set in $Y$ generate its Borel sets since they determine distances there. The product identities give $\mu=\phi'(t)^h\,\mathrm dt\,\mathrm d\nu$, where $\nu$ is the projection of $\phi'(t)^{-h}\mu$ from a compact unit interval, locally finite and of full support. In the radial case $t$ is distance from the limiting vertex, which has zero mass by \eqref{eq:quant-pole}.

Define $d_Y=\arccos C$ or $\sqrt C$, respectively. The triangle
inequalities through the vertex give $|C|\le1$ in the first case,
and $|t-v|\le\ell$ gives $C\ge0$ in the second. On a fixed slice
these formulas separate points and preserve the topology, giving compactness or properness as asserted. In the exponential case $e^{-t}\ell$ on the slice at $t$ tends to $d_Y$ as $t\to-\infty$. In the radial case, rescale heights to $\delta r,\delta s$ and distances by $\delta^{-1}$. The limiting squared distance is $r^2+s^2-2rs\cos d_Y$. For successive angles of sum less than $\pi$, draw three rays in the plane at those angles. Apply the limiting triangle inequality to the unit points on the extreme rays and the intersection of their chord with the middle ray. The third angle is therefore at most the sum. Larger sums are automatic. This proves the triangle inequalities and \eqref{eq:warplaw}, and $u=U(t)$ follows from $u_j=U_{\sigma_j}(z_j)$.
\end{proof}

\begin{example}\label{ex:link}
For every $f_0$ in Theorem~\ref{thm:near} with $0<A<\infty$, a round sphere of any radius $0<a<1$, or a point, occurs as link even for $f=f_0$.

Fix $\sigma>1$ and a smooth increasing cutoff $\chi$ from zero to one on $[0,1]$, constant elsewhere. Take a nonnegative $\zeta\in C_c^\infty((0,1))$ of integral one. For $R>1>\delta>0$ use $\mathrm dr^2+\psi^2g_{\mathbb S^h}$, where
        \[
        \psi(0)=0,\quad\psi'(0)=1,\qquad
        \psi''=(1+(\sigma^2-1)\chi(r-R))\psi
        -(1-a)\delta^{-1}\zeta(r/\delta).
        \]
Up to $R$ we have 
$$\psi=\sinh r-(1-a)\int_0^{r/\delta}\sinh(r-\delta v)\zeta(v)\,\mathrm dv,$$ 
so $\psi'\ge a\cosh r$ and $\psi\to a\sinh r$ locally with error $O_R(\delta)$. Since $\psi'>0$ everywhere and $\psi''\le\sigma^2\psi$, also $(\psi')^2\le1+\sigma^2\psi^2$. Thus sectional curvature is at least $-\sigma^2$.

The radial solution $U_\delta$ from $A$ converges to $U$ in $C^1([0,R])$. Indeed until $U_\delta$ reaches $U(R)/2$,
        \[
        (-U_\delta'(r))^d=\int_0^r(\psi(v)/\psi(r))^h f_0(U_\delta(v))\,\mathrm dv
        \le Cr .
        \]
Dominated convergence away from zero, this bound near zero and uniqueness at the pole identify every limit and exclude early exit.

To obtain positivity globally, put $\lambda=V(0+)$ and $y=-U'/U$. Since $y$ is bounded and 
$$(y^d)'=V(U)+(dy-h\coth r)y^d,$$
we have $\lambda\le(h/p)^p$ and $\limsup y\le a_\lambda$ as in \eqref{eq:roots}. Otherwise $(y^d)'$ is uniformly positive at large radii, either everywhere or above $a_\lambda$ by a fixed amount. For small $\delta$, $c=\psi'/\psi>1$ at $R$ and $c'=1+(\sigma^2-1)\chi-c^2$ thereafter. Thus $c\ge1$ and $c\ge\tau>1$ beyond $R+2$ by comparison from $c(R)=1$. Choose $b>a_\lambda$ with $(h\tau-db)b^d>\lambda$. For large $R$ then small $\delta$, $w=-U_\delta'/U_\delta$ satisfies
        \[
        w(R)\le a_\lambda+\eta,\qquad (w^d)'\le\lambda+\eta+(dw-hc)w^d
        \]
for arbitrarily small $\eta>0$, by monotonicity of $V$. Comparison with the constant solution $a_\lambda$ at $\eta=0$, $c=1$, and continuous dependence keep $w<b$ for two units of radius. Afterwards the right side is negative at $b$. Thus $U_\delta$ has no finite zero.

Let $\sigma\downarrow1$ and $R\to\infty$, then take $\delta$ sufficiently small at each step. We have $k\le ht_0(\sigma^2-1)$ and pole value $A$. Convergence on annuli and the diameter bound $2r$ on the inner ball give the cone. For fixed $a$ the polar density tends to $a^h\sinh^h r$. If $a\downarrow0$, choose $\delta=o(a)$. Then $\psi/a\to\sinh r$ uniformly on bounded
intervals, including at zero. The spherical slices collapse and
the normalized measures converge to $\sinh^h r\,\mathrm dr/\mathcal V(1)$
on the ray. Multiplication of the metric by $\sigma^2$ restores $\operatorname{Ric}\ge-hg$ with source $\sigma^{-p}f_0(u)$, $\varepsilon\to0$ since $V(u)\le V(A)$. For a pure power $q>d$ the change $u\mapsto\sigma^{-p/(q-d)}u$ restores the equation.

This construction also proves optimality of the height exponent $\alpha$ for $D_R$ in Proposition~\ref{prop:quant-pole}. On the cone with fixed $a\in(0,1)$ take $o_t=(t,x)$. For fixed $s>t$, \eqref{eq:warplaw} gives the outer radius of $B_s(o_t)$ on the ray through $y$ as $s+t\cos d_Y(x,y)+O_s(t^2)$. Hence, up to a common factor, the volume is
        \[
        \mathcal V(s)+t\mathcal V'(s)\fint_Y\cos d_Y(x,y)\,\mathrm d\nu(y)
        +O_s(t^2).
        \]
The mean is positive since $\cos(a\theta)>\cos\theta$ for
$0<\theta\le\pi$ and the mean of $\cos\theta$ on the unit sphere
is zero. Also, we have
$$\mathcal V'(s)=\int_0^s h\coth v\,\mathcal V'(v)\,\mathrm dv
>h\coth s\,\mathcal V(s),$$ 
so $\mathcal V'/\mathcal V$ is strictly decreasing. Taking $s=R/2,R$ gives
        \begin{equation}\label{eq:cap-volume}
            D_R(o_t)\ge c_Rt
        \end{equation}
for small $t$. On the smooth examples we may first take $K=ht_0(\sigma^2-1)\le t^2$ so small that $A_{1+CK}-A\le t^{1+p/d}$ by right continuity. Then choose $R$ in the construction sufficiently large and $\delta$ sufficiently small for the height and volume errors to be at most $t^{1+p/d}$ and $t^2$, respectively (the limiting spheres are null). Thus \eqref{eq:cap-volume} persists with half its constant while $1-u(o_t)/A_{1+Ck}\asymp t^{p/d}$ by \eqref{eq:topexp}.

If $A_{1-}=A$, we can take $k=0$ as well. For $\beta\uparrow1$ use $\beta^{-p}f_0$ with pole $A_\beta$, $\sigma=\beta^{-1}$, and multiply the metric by $\beta^{-2}$. This restores $f_0$ and gives sectional curvature at least $-1$. For each $t$ choose $\beta$ first by continuous dependence and then smooth as above. This applies to every pure power $d<q<p^*-1$ by scaling.
\end{example}

    \subsection{Strict comparison and the possible suprema of solutions}

    \begin{corollary}\label{thm:gap}
Suppose that $\operatorname{Ric}\ge-hg$ and the isometry group
of $M$ acts cocompactly. If $M$ is not isometric to $\mathbb H^n$,
then for each $d\le Q<p^*-1$ we can choose $0<\sigma<1$ and
$\delta>0$, depending only on $M,p,Q$, so that \eqref{eq:fixed}
holds for every solution in Theorem~\ref{stability}. On
$\mathbb H^n$ no such improvement is possible.
    \end{corollary}

    Suppose $0<A=A_1<\infty$ and write $A_{1-}=\lim_{\sigma\uparrow1}A_\sigma$.
    Whenever comparison holds at some $0<\sigma<1$ we have
    \begin{equation}\label{eq:gap}
        \sup_M u<A_{1-},\qquad |\nabla u|^p<\Psi_{A_{1-}}(u)
    \end{equation}
    if $A_{1-}>0$, with nonexistence if $A_{1-}=0$. Both bounds are
    optimal over the nonhyperbolic manifolds in Corollary~\ref{thm:gap}.
    By Proposition~\ref{prop:jump}, $A_{1-}/A$ can be arbitrarily small.

    \begin{proposition}\label{prop:long}
        Let $u_j$ be as in Theorem~\ref{stability} with fixed $n,p,Q$
        and $k_j+\varepsilon_j\to0$. Suppose that for some $\sigma_j\uparrow1$
        the height or gradient bound in \eqref{eq:fixed} fails at $\sigma_j$
        for each $j$, including the case $A_{\sigma_j}=0$. After passage
        to a subsequence, for every $R>0$ there are balls $B_R(y_j)$
        and $1$-Lipschitz $C^1$ functions $z_j$ on them such that, for
        $Y_j=|\nabla z_j|^p$ and some $\eta>0$,
        \begin{equation}\label{eq:longball}
            \fint_{B_R(y_j)}\big(1-Y_j+\mathbf1_{\{Y_j>1-\eta\}}|\nabla Y_j|
            +|\Delta_p z_j-h|\big)\to0 .
        \end{equation}
        Here $Y_j$ has a weak derivative on $\{Y_j>0\}$.
    \end{proposition}

\begin{proof}
We first find a profile for which the gradient comparison is
nearly an equality at one point. We then move the point away
from the pole and show that the comparison is nearly an equality
on arbitrarily large balls. For the first step we seek profiles
$U_j$ and points $o_j$ such that
        \begin{equation}\label{eq:trial}
            P_j=|\nabla\log u_j|^p-w_j(\log u_j)^p\le0,\qquad P_j(o_j)\to0 ,
        \end{equation}
where $w_j$ is the logarithmic slope as a function of log height.
Suppress the index and write $M_0=\sup u$.

If $H_{f_0}\le h\sigma$, decrease the constant damping $H$ from a fixed large value to $h\sigma$. At the start $w_H\ge H/p$ ensures comparison by \eqref{eq:global-log}. At the end comparison fails, hence also for some $H>h\sigma$ by right continuity. At the first boundary value $\sup P=0$ by uniform continuity above $H_{f_0}$ as proved after \eqref{eq:dampinc}.

If $H_{f_0}>h\sigma$ and $M_0<\infty$, decrease the trial pole $B>\max(A_\sigma,M_0)$ as in Section~\ref{sec:exact}, using \eqref{eq:adjust} when required and the actual slopes. Comparison holds for large $B$. At any first boundary value $\sup P=0$ since the slopes diverge at zero height locally uniformly in $B$. If comparison persists, $M_0\ge A_\sigma$ by passage to the endpoint. Let $B\downarrow M_0$ and take heights approaching $M_0$ in \eqref{eq:topexp}. The estimates there and in \eqref{eq:away-pole} apply on both sides of $\sigma=1$ close to one, using $h/(4d)$ as the level that cannot be crossed.

If $H_{f_0}>h\sigma$ and $M_0=\infty$, Theorem~\ref{stability} supplies a constant damping profile with $H=h(1+C(k+\varepsilon))$. By \eqref{eq:monocrit},
        \[
        (h\sigma/p)^p<\sup V\le(H/p)^p .
        \]
At sufficiently large heights $V\ge(h\sigma/p)^p$ and $w_H=h/p+o(1)$ as $j\to\infty$, since $w_H\ge H/p$ and the right side of \eqref{eq:slopemodel} is uniformly negative above $h/p$ by any fixed amount there. By \eqref{eq:global-log} this region contains arbitrarily large balls.
If we cannot choose the points in \eqref{eq:trial}, then along a subsequence $t=|\nabla\log u|\le h/p-c$ throughout this region. The function $(h/p)^p+dt^p-ht^d$ has a positive minimum on $[0,h/p-c]$. Thus we can fix $a>h$ and $c'>0$ such that for all large $j$,
\[
-\Delta_p\log u\ge V+dt^p+E\ge at^d+c'+E.
\]
In a ball of radius $T>2$ in this region, let $r$ be the
distance to its center and test with $\zeta=(e^{-ar}-e^{-aT})_+$.
Since $|\nabla\zeta|=a(\zeta+e^{-aT})$ almost everywhere in the
ball, the term $a\int t^d\zeta$ cancels. By \eqref{eq:volume-speed}
and the covering estimate following it,
\[
c' \int\zeta\le C e^{-aT}|B_T|+C_a\varepsilon |B_1|.
\]
For all sufficiently large $j$ the volume growth bound has
exponent less than $a$. Divide by $|B_1|$ and let $T\to\infty$,
then $j\to\infty$. This contradicts $\zeta\ge e^{-a}-e^{-2a}$
on $B_1$.

Put $z_j=U_j^{-1}(u_j)$, so $\operatorname{Lip}(z_j)\le1$. For radial profiles we may assume $\liminf z_j(o_j)>0$. Indeed if $z_j(o_j)\to0$, then $u_j(o_j)/B_j\to1$ by \eqref{eq:trial}, \eqref{eq:global-log} and \eqref{eq:away-pole}. Normalize $B_j=1$. On a fixed small annulus about $o_j$ use
\eqref{eq:sep-flux} with the $\tau$ term replaced by an error $O(1-\sigma_j)$, since $G-h\coth r\ge-C(1-\sigma_j)r$. The boundary integrand is at least
        \[
        c|r-z_j|+c\omega_j(z_j)(1-|\nabla z_j|^d)-Cz_j(o_j)
        \]
by \eqref{eq:topexp} and $\vartheta_j\ge0$. The annulus
contains a ball of fixed radius, so doubling bounds its volume
from below by a fixed fraction of the enclosing ball's volume.
By coarea the average of the two nonnegative terms tends to
zero. Choose new centers there at which both terms tend to zero.
Then $z_j$ is bounded above and away from zero, $Y_j\to1$,
and \eqref{eq:trial} still holds.

On each fixed ball about these centers, assuming $z_j\ge r_0>0$ there in the radial case, we have
        \begin{equation}\label{eq:reglift}
            \fint\big(1-Y_j+\mathbf1_{\{Y_j>1-\eta\}}|\nabla Y_j|
            +|\Delta_p z_j-G_j(z_j)|\big)\to0 .
        \end{equation}
Indeed we use the first estimate in the proof of Proposition~\ref{prop:quant-regular} with exponent two. For constant damping $H/p\le w_H\le H/d$, $h\sigma_j\le H\le C$. For radial profiles rescale $u_j$ and $U_j$ so that $u_j=1$ at the center of the ball. By \eqref{eq:global-log} the heights lie in a compact positive interval. At one the slope is bounded by \eqref{eq:trial}. Below one the energy inequality bounds $(-U')^p$ by its value at height one plus $F_0(1)/\alpha$, bounded by \eqref{eq:boundV}. Above one use $d\,\mathrm d(-U')/\mathrm ds\le G$ up to the change of damping.
On the adjusted part $w$ increases with radius by Lemma~\ref{lem:no-return}, so the same upper bound holds as we move to higher levels. For the lower bound use \eqref{eq:topexp} and \eqref{eq:away-pole}. The profile equations now bound $G$, $G'$ and $w'$ on the ball, since on the adjusted part
$(h+\theta)c\le T+dw$.

Here $\sigma_j$ approaches one from below. Put $\kappa=1-\sigma_j$ and $X=D/w^d$. At $t=w$ in the adjusted radial case, \eqref{sc:algebra} and \eqref{eq:adjust-sign} imply
        \begin{align*}
            t^{-2d}\widehat{\mathcal R}
            &\ge h\sigma_j^2+h\Gamma^2-(\Gamma+\sqrt3\kappa)X+X^2/h\\
            &\ge h\sigma_j^2+h\Gamma^2/2+X^2/(4h)-3h\kappa^2 .
        \end{align*}
For the unmodified radial equation under \eqref{eq:b} the same
bound with $\Gamma=0$ follows from \eqref{eq:speed} after scaling. In the
constant damping case under \eqref{eq:powerb}, $V$ is constant.
Indeed $\log V$ is convex as a function of log height and bounded
above on the whole line by \eqref{eq:monocrit}. Since $dw\le H$
and $H\ge h\sigma_j$, all three entries of $\mathcal B(w)$
are below $2H/h+dw$ for large $j$. In each case $t^{-2d}\widehat{\mathcal R}\ge h+c_1D^2-O(\kappa)$. Hence \eqref{eq:stripweak} holds with vanishing error by \eqref{sc:algebra} and \eqref{eq:gain}. The asserted estimate now follows from \eqref{eq:z-lap} by Cauchy--Schwarz.

For constant damping, integration of $\Delta_p z_j$ and $|\nabla z_j|\le1$ imply for ball volumes $\mathcal V_j$
        \[
        \mathcal V_j'(r)\ge H_j\mathcal V_j(r)-o(\mathcal V_j(1))
        \quad\text{a.e. on each fixed }[1,T].
        \]
Integrating after multiplication by $e^{-H_jr}$ gives
$\mathcal V_j(T)/\mathcal V_j(1)\ge e^{H_j(T-1)}-o(1)$ for
each fixed $T$. By \eqref{eq:volume-speed} the upper limit of
this ratio is at most $Ce^{hT}$. Letting $T\to\infty$ and
using $H_j\ge h\sigma_j$ gives $H_j\to h$.

For radial profiles start with $z_j(o_j)\ge2a>0$. Equations \eqref{eq:reglift} and \eqref{eq:both} on radius $a$ give new centers with $z_j$ increased by at least $a/2$ and $Y_j\to1$. Indeed the increase holds on a ball of fixed radius by the Lipschitz bound, so we may use the mean estimate there. The slope bounds give \eqref{eq:trial} at these centers. We can repeat this construction any fixed number of times. After the first change of damping, the remaining radius is at most $L=(h+\theta)/(\theta c_0\inf_j\sigma_j)$, since $w\ge c_0\sigma_j$ and $w'\ge\theta w^2/(h+\theta)$. Fix $R$ and take $m$ with $ma/2>R+1$. From the $m$th center
continue for $\ell$ more steps with $\ell a/2>L+R$. The
last center has $z_j$ at least $L+R$ greater than at the
$m$th. Since the adjusted part has length at most $L$, the
equation is unmodified throughout the $R$-ball about the $m$th
center. There $z_j\ge ma/2-R$. Choosing $m\to\infty$ diagonally
in \eqref{eq:reglift} gives
$G_j=h\sigma_j\coth(\sigma_j z_j)\to h$ uniformly on these balls.
\end{proof}

\begin{proof}[Proof of Corollary~\ref{thm:gap} and \eqref{eq:gap}]

Suppose that the improvement fails. For each integer $R$ apply
Proposition~\ref{prop:long} and choose an index so large that
the integral in \eqref{eq:longball}, without normalization, is
less than $1/R$. This is possible by volume comparison. Move
the centers into a fixed compact set by isometries and subtract
the central values. A subsequence converges locally uniformly
to a $1$-Lipschitz function $z$. By \eqref{eq:longball},
$|\nabla z_j|^{p-2}\nabla z_j-\nabla z_j\to0$ in $L^1_{\rm loc}$.
Since $\nabla z_j\to\nabla z$ in distributions, we obtain
$\Delta z=h$. In particular $z$ is smooth.
Testing $\Delta_p z_j$ against $(z_j-z)\phi$ with
$\phi\in C_c^\infty(M)$ gives
\[
\int\phi\big(Y_j-|\nabla z_j|^{p-2}
\langle\nabla z_j,\nabla z\rangle\big)\longrightarrow0 .
\]
As $Y_j\to1$ in $L^1_{\rm loc}$, the distributional convergence
just proved gives $|\nabla z|=1$.

We now have the two identities $|\nabla z|=1$ and $\Delta z=h$
that occur in the proof of entropy rigidity
\cite{LedrappierWang,LiuEntropy}. By Section~\ref{sec:exact}
the metric is $\mathrm dz^2+e^{2z}g_N$. Cocompactness gives
bounded sectional curvature and a positive injectivity radius.
As in the proof of Theorem~6 of the preprint \cite{LedrappierWang},
the warped curvature formula forces $N$ to be flat. Here we
also need to exclude a flat quotient. Any noncontractible loop
in $N$ would give arbitrarily short noncontractible loops in $M$
by translation towards $z=-\infty$. Hence $N$ is Euclidean.
On $\mathbb H^n$ the Busemann solution for $(h/p)^p s^d$ precludes improvement.

For $0<A_\sigma\le A_1<\infty$ and $\sigma<\beta<1$, Theorem~\ref{comparison} at parameter $\beta$ on the space form of curvature $-\sigma^2$ and rigidity give $A_\sigma<A_\beta$ and $W_\sigma<W_\beta$ on $(0,A_\sigma]$. Keep $\beta$ fixed
and let a larger parameter tend to one from below. Monotonicity
and continuous dependence give
$A_\beta\le A_{1-}$ and $W_\beta^p\le\Psi_{A_{1-}}$ on
$(0,A_\sigma]$, proving both strict inequalities in \eqref{eq:gap}.
The same space forms as $\sigma\uparrow1$ show optimality at
each height below $A_{1-}$.
\end{proof}

\begin{proposition}\label{prop:lowerpole}
Assume $\operatorname{Ric}\ge-hg$ and let $u$ be as in Theorem~\ref{stability} with $\varepsilon=0$ and $0<A_{1-}\le A_1<\infty$. For a sum \eqref{eq:mix} the possible suprema strictly above $A_{1-}$ form a finite set. If $u$ attains such a supremum, it is a radial model on $\mathbb H^n$.

More generally, for $f_0$ as in \eqref{eq:window}, $B=\max\{A_{1-},\sup_M u\}$ is admissible and
        \[
        |\nabla u|^p\le\Psi_B(u).
        \]
Equality at one point holds precisely on $\mathbb H^n$ with $b=0$ and $u=U(\cdot;B)$ up to isometry.
\end{proposition}

\begin{proof}
By \eqref{eq:localquotient} and Lemma~\ref{lem:firstzero}, $A_{1-}>0$ exactly when $\lambda=V(0+)<(h/p)^p$. Indeed small poles are then admissible below curvature parameter one. By continuity $A_{1-}$ is admissible at one.

Write $a=\sup_M u$. At $\sigma=1$ we use the unmodified radial equation under \eqref{eq:b} and \eqref{eq:adjust} under \eqref{eq:powerb}. For each trial pole $C\in[\max(a,A_{1-}),A]$ consider the comparison
\begin{equation}\label{eq:lowerpole}
t:=|\nabla\log u|\le w_C:=w(\log u;C).
\end{equation}
The set of $C$ for which \eqref{eq:lowerpole} holds is closed
by continuous dependence. It contains $A$ by
Theorem~\ref{stability} and Lemma~\ref{lem:no-return}. We show
that its least element $B$ is $\max(a,A_{1-})$.

Suppose $B>\max(a,A_{1-})$. On each $\{u\ge s_0\}$, $s_0>0$,
the gap at $B$ is uniformly positive. Otherwise at points approaching
equality the inverse coordinates $z$ stay bounded and $\inf_M z>0$.
On each fixed ball around these points \eqref{eq:global-log} keeps
the heights in a compact regular interval, even for a profile with
finite zero. Thus \eqref{eq:reglift} applies, contradicting \eqref{eq:both} on a sufficiently large ball.
If $B$ has a finite zero, the slopes diverge at zero height
uniformly for $C$ near $B$ by Section~\ref{sec:exact}, so $B$ could be decreased.

Suppose $B$ is admissible. For $y<a_\lambda$ close to $a_\lambda>h/p$ choose $s_0<A_{1-}$ with $V(s_0)<(h-dy)y^d$.
For every $C>A_{1-}$ the slope of the unmodified radial solution
exceeds $y$ at all heights $s\le s_0$. Indeed, at $w=y$ its radial derivative
is negative since $V(s)<(h-dy)y^d$ and $G\ge h$. If the
slope ever reached or fell below $y$ on this tail, it would
be strictly below $y$ at a later radius. This persists for
a slightly smaller curvature parameter $\sigma$, chosen with
$V(s_0)<(h\sigma-dy)y^d$. Monotonicity of $V$ then prevents
any upward crossing of $y$. Bounded logarithmic slope rules
out a finite zero, contradicting $C>A_{1-}$.

For $C$ near $B$ the same lower bound holds after adjustment.
It suffices to rule out a change of damping before the profile
reaches $s_0$, since afterwards the adjusted slope increases.
By this lower bound for the unmodified equation and
Example~\ref{ex:link}, the slopes at $B$ and $A$ tend to
$a_\lambda$ at zero height.
In particular $Z\to-\theta$ at $B$. For small $s_0$ and $C$
near $B$ we have $Z<0$ at $s_0$, as required by
Lemma~\ref{lem:no-return}.

Now $P=t^p-w_C^p>0$ requires $u<s_0$ and $y<w_C<t\le w_A$. Thus on this set the slopes are arbitrarily close to $a_\lambda$ as $y\uparrow a_\lambda$, $s_0\downarrow0$, $C\to B$ in that order. There $Z<0$ since $c\ge1$ and $\lambda/a_\lambda^d+da_\lambda=h$,
so $G=h\coth r$. As the radius at $s_0$ is large, $(G,G_r)$
is close to $(h,0)$. With $\xi=P/w_C^p$, the right side of \eqref{sc:algebra} minus $h(1+\xi)^{2\alpha}$ vanishes at zero and its derivative there tends to $2d(a_\lambda-h/p)>0$. After division by $w_C^d$, the coefficient of $D$ in
\eqref{eq:gain} tends to $2+da_\lambda-\mathcal B(a_\lambda)>0$,
where we take $\mathcal B=\sqrt3$ under \eqref{eq:b}. Hence
$t^{-2d}\widehat{\mathcal R}-h\ge c_1P$ on $P>0$. If $P_*=\sup P>0$, Lemma~\ref{lem:stripbound} with $q=1$, fixed small $R$, $\ell=R^2c_1P_*/2$ and sufficiently small $m<P_*/2$ gives $P\le P_*-m$ since $k=\varepsilon=0$. This contradiction allows us to decrease $B$ again.

Thus $B=\max(a,A_{1-})$. If $B=a$, take a limiting minimum about points with heights tending to $a$ as in Lemma~\ref{lem:minflux}. Its inverse coordinate is $1$-Lipschitz by \eqref{eq:lowerpole}. Lemma~\ref{lem:polecontact} applies since even the adjusted damping is at least $h\coth r$. Hence the profile is entire and unchanged by Lemma~\ref{lem:no-return}. The equality argument of Section~\ref{sec:exact} applies at this pole.

For \eqref{eq:mix}, every admissible $C>A_{1-}$ has slope tending to $a_\lambda$, and lies on the graph at infinity in the proof of
Proposition~\ref{prop:pole-rate}. Otherwise the logarithmic derivative of the absolute difference from that graph tends to
$pa_\lambda-h>0$ by subtraction, contrary to convergence of both slopes. If there were infinitely many such poles, they would accumulate at some $C_0\in[A_{1-},A]$, admissible by continuity. Fix a large radius at which the height for $C_0$ is in the domain of the graph. This remains true for nearby poles. The analytic function $P(C,a_\lambda)$ in the proof of Proposition~\ref{prop:pole-rate} has zeros accumulating at $C_0$, so it vanishes in a neighborhood of $C_0$. All these poles are admissible. At a finite right endpoint of the resulting interval we could repeat the argument, choosing a new radius if necessary. This contradicts $A<\infty$. Every such pole occurs on hyperbolic space.
\end{proof}

\section*{AI use declaration}
\addcontentsline{toc}{section}{AI use declaration}
This paper continues the work of Youde Wang and his group on gradient estimates and Liouville theorems for nonlinear elliptic equations \cite{HeWangWei,HeMaWang,HSW,SW,WangZhangGradient2026}. We build in particular on Linlin Sun's semilinear comparison and rigidity theorem \cite{SunComparison}.

We used ChatGPT and Codex (OpenAI) extensively in the mathematical research and in preparing the manuscript, checking arguments and references, and drafting and revising the manuscript. We take full responsibility for its contents.

    \bigskip
    \noindent\begin{minipage}{\linewidth}
        \raggedright
        \textsc{Yongheng Han}\quad
        \href{mailto:hyh98@amss.ac.cn}{\texttt{hyh98@amss.ac.cn}}\\
        Institute of Mathematics, Academy of Mathematics and Systems Science,
        Chinese Academy of Sciences,
        
        Beijing~100190,~China\par

        \bigskip
        \textsc{Linlin Sun}\quad
        \href{mailto:sunll@xtu.edu.cn}{\texttt{sunll@xtu.edu.cn}}\\
        School of Mathematics and Computational Science, Xiangtan University,
        Xiangtan~411105,~China\par

        \bigskip
        \textsc{Youde Wang}\quad
        \href{mailto:wyd@math.ac.cn}{\texttt{wyd@math.ac.cn}}\\
        School of Mathematics and Information Sciences, Guangzhou University,
        Guangzhou~510006,~China\\[3pt]
        State Key Laboratory of Mathematical Sciences (SKLMS), Academy of
        Mathematics and Systems Science, Chinese Academy of Sciences,
        Beijing~100190,~China\\[3pt]
        School of Mathematical Sciences, University of Chinese Academy of
        Sciences, Beijing~100049,~China\par

        \bigskip
\textsc{Liqin Zhang}\quad
\href{mailto:liqin-zhang@mail.tsinghua.edu.cn}{\texttt{liqin-zhang@mail.tsinghua.edu.cn}}\\
School of Mathematics Sciences, Tsinghua University, 

Beijing 100084, China\par
\end{minipage}\par

\end{document}